\documentclass[11pt,rgb,reqno]{amsart}

\usepackage[utf8]{inputenc}
\usepackage[T1]{fontenc}
\usepackage[english]{babel}

\usepackage{amsmath, amssymb, amsthm}
\usepackage{ytableau}        
\ytableausetup{boxsize=2.5ex,aligntableaux=center}
\usepackage{float}
\usepackage{caption}
\usepackage{subcaption}
\usepackage{hyperref}
\usepackage{stmaryrd}
\usepackage{cleveref}
\usepackage{comment}
\usepackage{mathdots}

 \usepackage{xcolor}
\usepackage{soul}            
\usepackage{tikz}

\newcommand{\B}{\mathcal{B} }
\usetikzlibrary{matrix,calc,decorations.pathreplacing}
\usetikzlibrary{
  arrows.meta,
  arrows,
  calc,
  decorations.pathmorphing,
  decorations.pathreplacing,
  positioning,
  shapes
}
\usetikzlibrary{arrows.meta,shapes,positioning}

\usepackage{enumitem}

\usepackage[backend=biber, style=alphabetic,maxnames=99]{biblatex}
\usepackage{csquotes}

\usepackage{todonotes}

\usepackage{mathtools} 
\mathtoolsset{showonlyrefs,showmanualtags} 
\allowdisplaybreaks

\usepackage{geometry}
\theoremstyle{definition}
\newtheorem{theorem}{Theorem}[section]
\newtheorem*{theorem-non}{Theorem}
\newtheorem{lemma}[theorem]{Lemma}

\newtheorem{corollary}[theorem]{Corollary}
\newtheorem{definition}[theorem]{Definition}
\theoremstyle{remark}

\newtheorem{example}[theorem]{Example}
\newtheorem{remark}[theorem]{Remark}

\theoremstyle{definition}
\newtheorem*{theorem*}{Theorem}
\usepackage{etoolbox}
\AtEndEnvironment{example}{\hfill$\lozenge$}
\AtEndEnvironment{remark}{\hfill$\lozenge$}

\newcommand{\Z}{\mathbb{Z}}

\newcommand{\C}{\mathbb{C}}
\newcommand{\N}{\mathbb{N}}
\newcommand{\gf}{\mathfrak g}

\newcommand{\coloneq}{\mathrel{\mathop:}=}
\definecolor{turkoise}{RGB}{64,224,208} 
\definecolor{darkgreen}{RGB}{0,100,0}

\definecolor{darkblue}{rgb}{0.0,0,0.7}
\renewcommand\emph[1]{\textcolor{darkblue}{\it #1}}

\title[Grounded partitions of type $A_n^{(1)}$ at level $\ell$]{Grounded partitions of type $A_n^{(1)}$ at level $\ell$, Andrews--Gordon type identities and cylindric partitions}

\author[Benedek Dombos]{Benedek Dombos$^{*}$}
\thanks{\makebox[0pt][r]{$^{*}$}\href{mailto:benedek.dombos@unige.ch}{benedek.dombos@unige.ch}, Section de mathématiques,\\Université de Genève, 7--9, rue Conseil Général, 1205 Genève, Switzerland\nopunct}

\author[Jehanne Dousse]{Jehanne Dousse$^{**}$}
\thanks{\makebox[0pt][r]{$^{**}$}\href{mailto:jehanne.dousse@unige.ch}{jehanne.dousse@unige.ch}, Section de mathématiques,\\Université de Genève, 7--9, rue Conseil Général, 1205 Genève, Switzerland\nopunct}

\author[Jihyeug Jang]{Jihyeug Jang$^{***}$}
\thanks{\makebox[0pt][r]{$^{***}$}\href{mailto:jihyeugjang@pusan.ac.kr}{jihyeugjang@pusan.ac.kr}, Department of Mathematics and Institute of Mathematical Sciences,\\College of Natural Sciences, Pusan National University, Busan, Republic of Korea\nopunct}

\makeatletter
\def\author@andify{\nxandlist{\unskip ,\penalty-1 \space\ignorespaces}{\unskip ,\penalty-2 \space}{\unskip ,\penalty-2 \space}}

\makeatother

\begin{document}

\maketitle

\let\oldclearpage\clearpage
\renewcommand{\clearpage}{}

\ytableausetup{boxsize=1.15em, smalltableaux}

\begin{abstract}
We generalise two results from type $A_1^{(1)}$ to type $A_n^{(1)}$ at arbitrary level: the Andrews--Gordon type identities of Dousse--Hardiman--Konan for grounded partitions, and the bijection of Kanade--Russell between tight cylindric partitions and grounded partitions. The parts of our grounded partitions are coloured by the vertices of a perfect crystal of level $\ell$, and consecutive parts differ by the directed distance between their colours in the crystal graph. We prove that their size generating functions are infinite products, namely the principally specialised characters of the corresponding level $\ell$ standard modules of $A_n^{(1)}$. We then construct size-preserving bijections from two types of grounded partitions to cylindric partitions and tight cylindric partitions of arbitrary profile, respectively.
\end{abstract}

\section{Introduction and statement of results}
\label{sec:intro}
A \emph{partition} of a positive integer $n$ is a non-increasing sequence of positive integers, called \emph{parts},  whose sum is $n$. For example, the partitions of $4$ are $(4), (3,1), (2,2), (2,1,1)$ and $(1,1,1,1)$. In this paper, we will often slightly modify this definition of partitions by allowing $0$ parts or having coloured integers as parts. It will always be made explicit when these new types of partitions are defined.

A \emph{weak composition} of a positive integer $\ell$ is a sequence \( \xi = (\xi_0, \dots, \xi_n) \) of non-negative integers, also called \emph{parts}, such that $\xi_0 + \cdots + \xi_n= \ell$. For example, $(2,1,0,1)$ is a weak composition of $4$.

The celebrated Rogers--Ramanujan identities \cite{RR19} can be stated as follows, both as $q$-series identities and partition identities.
\begin{theorem}[The Rogers--Ramanujan identities]
  \label{th:RR}
  Let $i=0$ or $1$. Then
\begin{equation}
\label{eq:RR}
  \sum_{n \geq 0} \frac{q^{n^2+ (1-i)n}}{(q;q)_n} = \frac{1}{(q^{2-i},q^{3+i} ;q^5)_{\infty}}.
\end{equation}

Or equivalently, in combinatorial form: for every natural number $n$, the number of partitions of $n$ such that the difference between two consecutive parts is at least $2$ and the part $1$ appears at most $i$ times is equal to the number of partitions of $n$ into parts congruent to $\pm (2-i) \mod 5.$  
\end{theorem}
Here and throughout the paper, we use the usual $q$-series notations: for $n \in \mathbb{N} \cup \{\infty\}$ and $j \in \mathbb{N}$,
\begin{align*}
  (a;q)_n &\coloneq \prod_{k=0}^{n-1} (1-aq^k),\\
  (a_1, \dots, a_j ; q)_n &\coloneq (a_1;q)_n \cdots (a_j;q)_n,\\
  \theta(a;q)_{\infty} &\coloneq (a;q)_{\infty}(a^{-1}q;q)_{\infty}.
\end{align*}
The Rogers--Ramanujan identities appear naturally in representation theory \cite{LW84,LW85}, algebraic geometry \cite{Mourtada}, group theory \cite{Cohen}, mathematical physics \cite{Baxter}, knot theory \cite{RRknot}, and this list is far from being exhaustive. For a thorough survey of these identities and their interactions, see the book \cite{Sills2018}.

It was Lepowsky, Milne and Wilson who first revealed the connection between the Rogers--Ramanujan identities and the representation theory of affine Kac--Moody Lie algebras.
All the relevant notions will be recalled in Section \ref{sec:KacMoody}, but let us briefly fix some notation.
Let $\gf$ be an affine Kac--Moody algebra, with simple roots $\alpha_0, \dots, \alpha_n$ and fundamental weights $\Lambda_0, \dots, \Lambda_n$. Let $P$ (resp.\ $P^{+}$) be the corresponding set of integral (resp. dominant integral) weights. For $\Lambda \in P^+$, let $L(\Lambda)$ denote the irreducible highest weight $\gf$-module of highest weight $\Lambda$.
The \emph{character} of $L(\Lambda)$ is defined as
$$
\operatorname{ch} L(\Lambda) = \sum_{\beta\in P} \dim L(\Lambda)_{\beta} \cdot  e^{\beta},
$$
where $e$ is a formal exponential and $L(\Lambda)_{\beta}$ is the weight space corresponding to $\beta$.

Let $n, \ell \geq 1$. In the affine Kac--Moody Lie algebra $A_n^{(1)}$, the \emph{dominant integral weights} of level $\ell$ are exactly those of the form
$$\Lambda_{(\xi_0, \xi_1,  \dots, \xi_n)}:= \xi_0 \Lambda_0 + \xi_1 \Lambda_1 + \cdots + \xi_n \Lambda_n,$$
where $(\xi_0, \xi_1,  \dots, \xi_n)$ is a weak composition of $\ell$.

For any dominant integral weight $\Lambda$, the \emph{normalised character} ${\rm e}^{-\Lambda}\operatorname{ch}L(\Lambda)$ is a formal power series with non-negative coefficients in $\Z[[{\rm e}^{-\alpha_0},{\rm e}^{-\alpha_1},\ldots,{\rm e}^{-\alpha_n}]]$. The \emph{principal specialisation}, denoted $\mathrm{F}_1$, consists in mapping all the ${\rm e}^{-\alpha_i}$'s to a single variable $q$.

Lepowsky and Milne \cite{LM78} noticed that, when multiplied by a factor $(-q;q)_{\infty}$, the product side of \eqref{eq:RR} equals $\mathrm{F}_1\left({\rm e}^{-\Lambda}\operatorname{ch}L(\Lambda)\right)$, for all standard modules $\Lambda$ of level $3$ in $A_1^{(1)}$. Soon after, Lepowsky and Wilson \cite{LW84,LW85} also found an interpretation of the sum side (or equivalently, difference conditions side) in terms of vertex operators and reproved the Rogers--Ramanujan identities algebraically.

This method and its subsequent improvements led to the discovery and/or proof of many other partition identities, known and new \cite{Butorac,Capparelli,CMPP,MP1,MP2,Nandi,PrimcSikic,PrimcSikic2,Siladic} (while long, this list is not exhaustive either).

Among these, some particularly important identities are the Andrews--Gordon--Bressoud identities, which were first discovered and proved combinatorially \cite{Gordon61,AndrewsGordon,BressoudRR} and then interpreted and proved using vertex operators and standard modules of $A_1^{(1)}$ at any level by Meurman--Primc \cite{MP1}.

\begin{theorem}[The Andrews--Gordon identities]
  \label{th:AGseries}
  Let $r$ and $i$ be integers such that $r\geq 2$ and $1\leq i \leq r.$ Let $G_{i,r}(n)$ be the number of partitions $\lambda=(\lambda_1,\lambda_2,\dots,\lambda_s)$ of $n$ such that $\lambda_{j}-\lambda_{j+r-1} \geq 2$ for all $j$, and the part $1$ appears at most $i-1$ times. Then
  $$
  \sum_{n\geq0} G_{i,r}(n) q^n=\frac{(q^{2r+1},q^{i},q^{2r-i+1};q^{2r+1})_\infty}{(q;q)_\infty}.
  $$
\end{theorem}
The Rogers--Ramanujan identities correspond to the case $r=2$ in Theorem \ref{th:AGseries}.

\begin{theorem}[The Bressoud identities]
  \label{th:Bressoud}
  Let $r$ and $i$ be integers such that $r\geq 1$ and $1\leq i \leq r.$ Let $B_{i,r}(n)$ be the number of partitions $\lambda=(\lambda_1,\lambda_2,\dots,\lambda_s)$ of $n$ such that $\lambda_{j}-\lambda_{j+r-1} \geq 2$ for all $j$, if $\lambda_j \leq \lambda_{j+r-2} +1$ then $\lambda_j + \cdots + \lambda_{j+r-2} \equiv i-1 \mod 2$, and the part $1$ appears at most $i-1$ times. Then
  $$
  \sum_{n\geq0} B_{i,r}(n) q^n=\frac{(q^{2r},q^{i},q^{2r-i};q^{2r})_\infty}{(q;q)_\infty}.
  $$
\end{theorem}

Developing their vertex-algebraic techniques further, Meurman and Primc \cite{MP2}, still studying higher level modules of $A_{1}^{(1)}$, discovered and proved a new partition identity. Here the partitions will be described in terms of frequencies, i.e. by a sequence $(f_1,f_2,f_3,\dots)$ where $f_k$ denotes the number of parts $k$ in the partition.
\begin{theorem}[Meurman--Primc]
  \label{th:MP}
  Let $\ell$ and $j$ be non-negative integers such that $0 \leq j \leq \ell$.
  Let $M_{j,\ell}(n)$ denote the number of partitions of $n$ in two colours, plain and underlined, such that their frequencies satisfy, for all $k \geq 1$: $$f_{\underline{2k}} = 0,$$
  \begin{align*}
    f_{2k+1}+f_{2k}+f_{2k-1} &\leq \ell,\\
    f_{2k}+f_{\underline{2k-1}}+f_{2k-1} &\leq \ell,\\
    f_{\underline{2k+1}}+f_{2k+1}+f_{2k}&\leq \ell,\\
    f_{\underline{2k+1}}+f_{2k}+f_{\underline{2k-1}}&\leq \ell,
  \end{align*}
  and 
  $$
  f_{\underline{1}} \leq j, \qquad f_1 \leq \ell-j.
  $$
  Then
  \begin{equation}    
    \label{eq:MP1}
    \sum_{n\geq 0} M_{j,\ell}(n)q^n = \frac{(q^{j+1},q^{\ell-j+1},q^{\ell+2};q^{\ell+2})_\infty}{(q;q^2)_\infty(q;q)_\infty}.
  \end{equation}
\end{theorem}
The product side in \eqref{eq:MP1} is the principal specialisation $\mathrm{F}_1\left({\rm e}^{-\Lambda}\operatorname{ch}L(\Lambda)\right)$ where $\Lambda=(\ell-j)\Lambda_0+j\Lambda_1$, that is for all dominant integral weights of level $\ell$ in $A_1^{(1)}$. Moreover, up to the factor $1/(q;q^2)_{\infty}$, it is the product side of the Andrews--Gordon--Bressoud identities.

\medskip
For any dominant integral weight $\Lambda$ of any affine Kac--Moody algebra and any level, the principal specialisation $\mathrm{F}_1\left({\rm e}^{-\Lambda}\operatorname{ch}L(\Lambda)\right)$ is always a quotient of $q$-Pochhammer symbols, thanks to the Lepowsky product formula \cite{Lepowskyproduct} (more about this in Section~\ref{sec:prod_char}). However this product does not always have manifestly positive coefficients, as it should by definition of the character. Without performing the principal specialisation, when using the Weyl--Kac character formula \cite{Kac90} for example, the positivity of the coefficients is even less clear.

Kang--Kashiwara--Misra--Miwa--Nakashima--Nakayashiki \cite{KMN2a,KMN92} (often called (KMN)$^2$) developed the theory of \emph{perfect crystals}, which provided a character formula with manifestly positive coefficients. Again, more detail will be provided in Section \ref{sec:crystals}, but roughly a crystal is a directed graph $\B$ endowed with a weight function $\operatorname{wt}: \B\to P$ satisfying certain conditions and encoding representation theoretic information. In particular, if $\B$ is a crystal associated to a weight $\Lambda$,
\begin{align}
\label{eq:KMN2intro}
\mathrm{ch}\,L(\Lambda) 
&= \sum_{p \in \mathcal{P}(\Lambda)} e^{\mathrm{wt}(p)},
\end{align}
where $\mathcal{P}(\Lambda)$ denotes a particular set of paths (called $\Lambda$-paths) in the crystal $\B$, depending on $\Lambda$.

The connection between this approach and partition identities was first made by Primc~\cite{Prim99} for the dominant integral weights of level $1$ in $A_{1}^{(1)}$ and $A_{2}^{(1)}$. On the one hand, he performed the principal specialisation in \eqref{eq:KMN2intro}, which showed that $\mathrm{F}_1\left({\rm e}^{-\Lambda}\operatorname{ch}L(\Lambda)\right)$ was the generating function for partitions with difference conditions. On the other hand, he used the Lepowsky product formula to show that the same principally specialised character was an infinite product which is the generating function of partitions with congruence conditions. Combining these two results led to Rogers--Ramanujan type identities, which were later refined combinatorially by the second author and Lovejoy \cite{DL18} and the second author \cite{DousseCapaPrimc}. They were subsequently generalised to level $1$ modules in $A_{n}^{(1)}$ by the second author and Konan~\cite{DK19,DK19b}.

The second author and Konan \cite{DK19b,DK22} found a bijection between the $\Lambda$-paths of (KMN)$^2$ and certain partitions, which they called \emph{grounded partitions}, where the parts have colours corresponding to vertices of the crystal and satisfy some difference conditions related to the energy of the crystal. Again, a precise definition can be found in Section \ref{sec:grounded}. Thus they were able to rewrite the normalised character ${\rm e}^{-\Lambda}\operatorname{ch}L(\Lambda)$ as a generating function for grounded partitions, which will be stated precisely in Theorem \ref{thm:multi-grounded}, and to which we refer as the Dousse--Konan character formula. This was used to obtain explicit non-specialised character formulas with manifestly positive coefficients at level $1$ in all non-exceptional affine types \cite{DK19b,DK22,DKCn}. Note that in all types except $C_n^{(1)}$, it provided formulas which were either infinite products or sums of infinite products.

Another approach using grounded partitions and perfect crystals was to obtain new partition identities, using the principal specialisation of the Dousse--Konan character formula on the one hand and the Lepowsky product formula on the other hand. This was done by the second author, Hardiman and Konan \cite{DHK25} for type $A_{1}^{(1)}$ at any level $\ell$, by the first author \cite{Dom26} for $D_4^{(3)}$ at level $1$, and by Han \cite{Han} for all exceptional types at level $1$.

The result of \cite{DHK25} is of interest here, as it gives a \emph{companion} (that is, a partition identity with the same product side/congruence conditions, but with different sum side/difference conditions) to Theorem \ref{th:MP}.

The perfect crystal they studied is the following (with a slight relabelling of the vertices, where green arrows are labelled $0$ and blue arrows are labelled $1$).

\begin{figure}[ht]
  \centering
\begin{tikzpicture}[scale=1.2, every node/.style={font=\small,inner sep=2pt}, >=Stealth]
    \def\s{1.6}
    \tikzset{arrow style/.style={->,shorten <=2pt,shorten >=2pt,line width=0.8pt}}
    \node (v0) at (0*\s,0) {$(0)$};
    \node (v1) at (1*\s,0) {$(1)$};
    \node (v2) at (2*\s,0) {$(2)$};
    \node (dots) at (3*\s,0) {$\cdots$};
    \node (vl1) at (4*\s,0) {$(\ell-1)$};
    \node (vl) at (5*\s,0) {$(\ell)$};
    \foreach \a/\b in {v0/v1,v1/v2,v2/dots,dots/vl1,vl1/vl}{
      \draw[arrow style,blue,transform canvas={yshift=3pt}] (\a) -- (\b);
      \draw[arrow style,darkgreen,transform canvas={yshift=-3pt}] (\b) -- (\a);
    }
  \end{tikzpicture}
  \caption{An $A_1^{(1)}$ perfect crystal of level $\ell$}
  \label{fig:graph_B1l_partition_intro}
\end{figure}
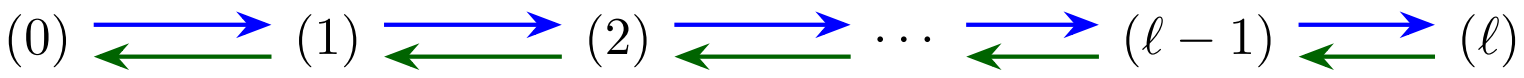
Their theorem can be stated as follows (again, slightly reformulated).
\begin{theorem}[Dousse--Hardiman--Konan]
\label{th:DHK}
Let $j \in \{0, 1, \dots, \ell \}$.
Let $\mathcal{P}^{=}_{(j)}$ (resp. $\mathcal{P}^{\geq}_{(j)}$) be the set of partitions where the parts are coloured integers in $\{k_{(i)} : k \in \N_{\geq 0},\ i \in \{0, 1, \dots, \ell \} \}$, the smallest part is $0_{(j)}$, the second smallest part is different from $0_{(j)}$, and if $k_{(i)}$, $k'_{(i')}$ are consecutive parts, then $k-k'=|i-i'|$ (resp. $k-k' \geq |i-i'|$). Then
\begin{align}
    \label{eq:agcompanion}
 \sum_{\pi\in \mathcal{P}^{=}_{(j)}}q^{|\pi|}  &= \frac{(q^{j+1},q^{\ell-j+1},q^{\ell+2};q^{\ell+2})_\infty}{(q;q^2)_\infty(q;q)_\infty},\\
    \label{eq:agcompanionbis}
     \sum_{\pi\in \mathcal{P}^{\geq}_{(j)}}q^{|\pi|} &= \frac{(q^{j+1},q^{\ell-j+1},q^{\ell+2};q^{\ell+2})_\infty}{(q;q^2)_\infty(q;q)^2_\infty}.
  \end{align}
  Here $|\pi|$ denotes the size of $\pi$, that is the sum of its parts (ignoring the colours).
\end{theorem}
Note that the right-hand side of \eqref{eq:agcompanion} is exactly the product side of \eqref{eq:MP1}, and up to the factor $1/(q;q^2)_{\infty}$, it is exactly the product side of the Andrews--Gordon--Bressoud identities. Note also that for $j \neq \ell/2$, it is easy to see through cancellations that the product has manifestly positive coefficients. Finally, remark that $|i-i'|$ is the directed distance between $i'$ and $i$ in the crystal, which will be useful later.

\medskip A natural question is the following: can this method be generalised to obtain Andrews--Gordon type partition identities corresponding to $A_n^{(1)}$ at level $\ell$ for all $\ell$ and all $n$? In this paper, we reply in the affirmative and give a broad family of identities generalising Theorem \ref{th:DHK} to any level and any rank.

To do that, we need to consider a generalisation of the crystal in Figure \ref{fig:graph_B1l_partition_intro}.

For $n,\ell\geq1$, let $\mathcal{V}_{n,\ell}$ denote the set of partitions into exactly $n$ parts all between $0$ and $\ell$, namely
\begin{align}
\mathcal{V}_{n,\ell}
\coloneq
\left\{
(\lambda_1,\ldots,\lambda_n)\in\Z^n:
\ell\geq\lambda_1\geq\cdots\geq\lambda_n\geq0
\right\}.
\end{align}
For example, $\mathcal{V}_{2,2}=\{(0,0),(1,0),(1,1),(2,0),(2,1),(2,2)\}$.

Note that the set of weak compositions of $\ell$ into $n+1$ parts is exactly the set
$$\{(\ell-\lambda_1,\lambda_1-\lambda_2,\ldots,
\lambda_{n-1}-\lambda_n,\lambda_n): \lambda \in \mathcal{V}_{n,\ell}\}.$$
Thus from now on, we will often write weak compositions in that form.

We reformulate a crystal of Kang--Kashiwara--Misra--Miwa--Nakashima--Nakayashiki~\cite{KMN92} and Nakayashiki--Yamada~\cite{NY97} to obtain a perfect $A_n^{(1)}$ crystal of level $\ell$, denoted $\mathcal{B}_{n,\ell}^P$, whose vertex set is exactly $\mathcal{V}_{n,\ell}$. The $0$-arrows decrease all parts of the partition by $1$ and the $i$-arrows for $i \in \{1, \dots, n\}$ increase the $i$-th part by $1$. 

A precise description of the perfect crystal is given in Corollary~\ref{cor:partition model}, but we already present another example, $A_2^{(1)}$ at level $2$, which will be running throughout the paper together with $A_1^{(1)}$ at any level $\ell$. Here the
$0$-arrows are drawn in green,
the $1$-arrows in blue, and the $2$-arrows in red. 
\begin{figure}[ht]
  \centering
  \begin{tikzpicture}[scale=1.2, every node/.style={font=\small}]
    \def\s{1.2}
    \def\h{0.866*\s}

    \node (a) at (0*\s,0)        {\scalebox{0.8}{$(0,0)$}};
    \node (b) at (1*\s,0)        {\scalebox{0.8}{$(1,0)$}};
    \node (d) at (2*\s,0)        {\scalebox{0.8}{$(2,0)$}};
    \node (c) at (0.5*\s,\h)     {\scalebox{0.8}{$(1,1)$}};
    \node (e) at (1.5*\s,\h)     {\scalebox{0.8}{$(2,1)$}};
    \node (f) at (1*\s,2*\h)     {\scalebox{0.8}{$(2,2)$}};

    \draw[->, line width=0.9pt, blue] (a)--(b);
    \draw[->, line width=0.9pt, blue] (b)--(d);
    \draw[->, line width=0.9pt, blue] (c)--(e);

    \draw[->, line width=0.9pt, darkgreen] (c)--(a);
    \draw[->, line width=0.9pt, darkgreen] (f)--(c);
    \draw[->, line width=0.9pt, darkgreen] (e)--(b);

    \draw[->, line width=0.9pt, red] (b)--(c);
    \draw[->, line width=0.9pt, red] (d)--(e);
    \draw[->, line width=0.9pt, red] (e)--(f);
  \end{tikzpicture}
  \caption{An $A_2^{(1)}$ perfect crystal of level $2$}
  \label{fig:graph_B22_partition_intro}
\end{figure}
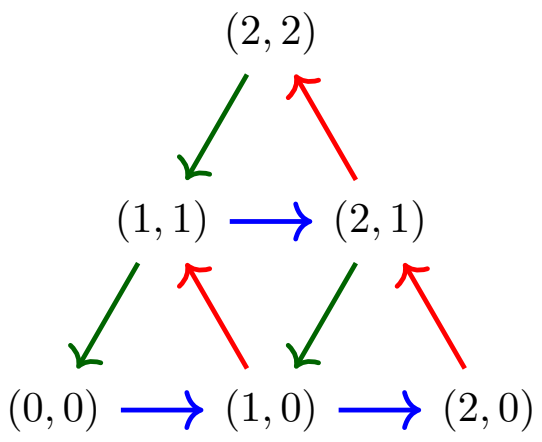

The first step is to give a simple explicit formula for the energy of this crystal.
\begin{theorem}\label{lem:energy}
Let $\lambda=(\lambda_1,\ldots,\lambda_n)$ and
$\mu=(\mu_1,\ldots,\mu_n)$ be vertices of $\mathcal{B}_{n,\ell}^P$.
Set $\lambda_0 = \ell $ and $\mu_{n+1}=0$. Then
\[
  H(\lambda \otimes \mu) = \max_{0 \leq i \leq n}(\lambda_i - \mu_{i+1}).
\]
\end{theorem}

Then we give an explicit formula for the directed distance between any two vertices of $\mathcal{B}_{n,\ell}^P$.
\begin{lemma}\label{lem:distance}
Let $\lambda=(\lambda_1,\ldots,\lambda_n)$ and
$\mu=(\mu_1,\ldots,\mu_n)$ be two vertices of
$\mathcal{B}_{n,\ell}^P$. Set $\lambda_{n+1} = \mu_{n+1} = 0$. Then the directed distance from $\lambda$ to
$\mu$ in $\mathcal{B}_{n,\ell}^P$ is
\begin{align}\label{eq:distance}
d(\lambda,\mu) = |\mu|-|\lambda| +(n+1) \max_{1 \leq i \leq n+1} (\lambda_i-\mu_i).
\end{align}
\end{lemma}

Let $\Delta = (\Delta_{\mu,\lambda})_{\mu, \lambda \in \mathcal{V}_{n,\ell}}$ denote the matrix whose entry in row $\mu$ and column
$\lambda$ is $\Delta_{\mu,\lambda} = d(\lambda,\mu)$.

For example, in $\B_{2,2}^P$, the perfect crystal of Figure \ref{fig:graph_B22_partition_intro}, the directed distances are given by
\begin{align}
\label{eq:distmatrix22}
\Delta\,=\,\,\scalebox{0.8}{$
\renewcommand{\arraystretch}{1.15}
\setlength{\tabcolsep}{6.5pt}
\begin{array}{@{}c|cccccc@{}}
 & \scalebox{1}{$(0,0)$} & \scalebox{1}{$(1,0)$} & \scalebox{1}{$(1,1)$} & \scalebox{1}{$(2,0)$} & \scalebox{1}{$(2,1)$} & \scalebox{1}{$(2,2)$} \\ \hline
\scalebox{1}{$(0,0)$} & 0 & 2 & 1 & 4 & 3 & 2 \\
\scalebox{1}{$(1,0)$} & 1 & 0 & 2 & 2 & 1 & 3 \\
\scalebox{1}{$(1,1)$} & 2 & 1 & 0 & 3 & 2 & 1 \\
\scalebox{1}{$(2,0)$} & 2 & 1 & 3 & 0 & 2 & 4 \\
\scalebox{1}{$(2,1)$} & 3 & 2 & 1 & 1 & 0 & 2 \\
\scalebox{1}{$(2,2)$} & 4 & 3 & 2 & 2 & 1 & 0 \\
\end{array}
$},
\end{align} 
while in $\B_{1,\ell}^P$, the perfect crystal of Figure \ref{fig:graph_B1l_partition_intro}, the directed distances are given by
\begin{align}
\Delta_{(m),(i)}=d((i),(m))=|m-i|
\qquad \text{for all }0\leq m,i\leq\ell.
\end{align}

Using Lemma \ref{lem:distance}, we then relate the energy to the distance.
Using the Dousse--Konan character formula, this allows us to express the character of any standard module of level $\ell$ in $A_n^{(1)}$ as a generating function for grounded partitions (see Theorem \ref{th:DK_for_An1}).

When doing the principal specialisation, this character formula can be expressed in a simple form.

For $\lambda \in \mathcal{V}_{n,\ell}$, let $\mathcal{P}^{\Delta,=}_{(\lambda)}$ (resp. $\mathcal{P}^{\Delta,\geq}_{(\lambda)}$) be the set of partitions where the parts are coloured integers in $\{k_{\nu} : k \in \N_{\geq 0},\ \nu \in \mathcal{V}_{n,\ell}\}$, the smallest part is $0_{\lambda}$, the second smallest part is different from $0_{\lambda}$, and the difference between consecutive parts $k_\nu$ and $k'_\mu$ satisfies $k-k'=d(\mu, \nu)$ (resp. $k-k' \geq d(\mu, \nu)$). Moreover, let $^{(n+1)}\mathcal{P}^{\Delta,\geq}_{(\lambda)}$ be the subset of $\mathcal{P}^{\Delta,\geq}_{(\lambda)}$ such that the difference  between any consecutive parts $k_\nu$ and $k'_\mu$ is $k-k'=d(\mu, \nu)+m(n+1)$ for some non-negative integer $m$. These are three particular types of grounded partitions. The size $|\pi|$ of a grounded partition $\pi$ is the sum of its parts (ignoring the colours).

To avoid confusion between grounded partitions and the other types of partitions used in this paper, and because it is natural to construct them starting from the smallest part, we will always write grounded partitions in non-decreasing order.
For example, with the difference matrix in~\eqref{eq:distmatrix22}, an element of $\mathcal{P}^{\Delta,=}_{((1,0))}$ is
\begin{align*}
(0_{(1,0)},3_{(2,2)},7_{(2,0)},7_{(2,0)},11_{(0,0)},13_{(1,1)},14_{(2,1)},15_{(1,0)},16_{(2,0)},17_{(2,1)},18_{(2,2)},19_{(1,1)},20_{(0,0)}).
\end{align*}

\begin{theorem}\label{th:summary_char}
Let $n,\ell\geq1$ and $\lambda \in \mathcal{V}_{n,\ell}$. Let $\xi =(\ell-\lambda_1,\lambda_1-\lambda_2,\ldots,
\lambda_{n-1}-\lambda_n,\lambda_n)$.
Then
\begin{align}
\mathrm{F}_1\left(
e^{-\Lambda_{\xi}}
\operatorname{ch}L\left(
\Lambda_{\xi}
\right)
\right) &= \sum_{\pi\in\mathcal{P}^{\Delta,=}_{(\lambda)}}q^{|\pi|} \label{eq:char1} \\
&= (q;q)_{\infty} \sum_{\pi\in\mathcal{P}^{\Delta,\geq}_{(\lambda)}}q^{|\pi|}  \label{eq:char2} \\
&= (q^{n+1};q^{n+1})_{\infty} \sum_{\pi\in ^{(n+1)}\mathcal{P}^{\Delta,\geq}_{(\lambda)}}q^{|\pi|}. \label{eq:char3}
\end{align}
\end{theorem}

Combining this with the Lepowsky product formula yields a general family of partition identities generalising Theorem \ref{th:DHK} to $A_n^{(1)}$ level $\ell$ for all $n$ and $\ell$.

\begin{theorem}
\label{th:mainidentity1}
Let $n,\ell\geq 1$ and $\lambda \in \mathcal{V}_{n,\ell}$. Let $M =\ell+n+1$ and $\xi =(\ell-\lambda_1,\lambda_1-\lambda_2,\ldots,
\lambda_{n-1}-\lambda_n,\lambda_n)$. For all $r \in \{1, \dots , M-1\}$, let
\begin{equation}
m_{\xi}(r) = \# \{ (i,j) : 1 \leq i < j \leq n+1,\  \lambda_i-\lambda_j+j-i =r \} + \# \{ (i,j) : 1 \leq i < j \leq n+1, \ \lambda_j-\lambda_i+M-j+i =r \}.
\end{equation}

Then
\begin{align}
\sum_{\pi\in\mathcal{P}^{\Delta,=}_{(\lambda)}}q^{|\pi|} &= \mathrm{F}_1\left({\rm e}^{-\Lambda_{\xi}}\operatorname{ch}L(\Lambda_{\xi})\right) \label{eq:grounded-char}\\
&=\frac{(q^{n+1};q^{n+1})_{\infty}}{(q^M;q^M)_{\infty} \prod_{r=1}^{M-1}(q^r;q^M)_{\infty}^{n+1-m_{\xi}(r)}}\\[2ex]
&=\frac{(q^{n+1};q^{n+1})_{\infty}(q^M;q^M)^n_{\infty}}{ (q;q)^{n+1}_{\infty}} \prod_{1 \leq i <j \leq n+1} \theta(q^{\lambda_i-\lambda_j+j-i};q^M)_{\infty}.
\end{align}
\end{theorem}

\begin{remark}
It is not true in general that the generating function for grounded partitions with difference conditions given by the directed distance in a perfect crystal, is an infinite product. For example it is not the case for the level $1$ perfect crystal of type $D_4^{(3)}$ constructed by Kashiwara, Misra, Okado and Yamada~\cite{KMOY07}.
\end{remark}

As we shall prove in Lemma \ref{lem:cyclic_intervals}, $n+1-m_{\xi}(r)$ is non-negative for all $r \in \{1, \dots , M-1\}$. Hence the two following theorems give partition identities whose product side has \textbf{manifestly positive coefficients} and is the generating function for coloured partitions with congruence conditions.

\begin{theorem}
\label{th:mainidentity2}
Let $\xi=(\ell-\lambda_1,\lambda_1-\lambda_2,\ldots,
\lambda_{n-1}-\lambda_n,\lambda_n)$. Then
\begin{align}
\sum_{\pi\in\mathcal{P}^{\Delta,\geq}_{(\lambda)}}q^{|\pi|} &=\frac{\mathrm{F}_1\left({\rm e}^{-\Lambda_{\xi}}\operatorname{ch}L(\Lambda_{\xi})\right)}{(q;q)_{\infty}}\\
 &=\frac{1}{(q^M;q^M)_{\infty} \prod_{k=1}^{n}(q^k; q^{n+1})_{\infty} \prod_{r=1}^{M-1}(q^r;q^M)_{\infty}^{n+1-m_{\xi}(r)}}\\[2ex]
&=\frac{(q^{n+1};q^{n+1})_{\infty}(q^M;q^M)^n_{\infty}}{(q;q)^{n+2}_{\infty}} \prod_{1 \leq i <j \leq n+1} \theta(q^{\lambda_i-\lambda_j+j-i};q^M)_{\infty},
\end{align}
where $\lambda_{n+1}$ should be read as $0$.

Equivalently, in combinatorial form: the grounded partitions of $\mathcal{P}^{\Delta,\geq}_{(\lambda)}$ are equinumerous with pairs $(\mu, \nu)$ where
\begin{itemize}
\item $\mu$ is a partition whose parts are not divisible by $n+1$,
\item $\nu$ is a partition with parts coloured $c_1, \dots, c_{n+1}$ such that parts divisible by $M$ may only appear in colour $c_1$, and  for all $r \in \{1, \dots, M-1\}$, parts congruent to $r \pmod M$ may appear in colours $c_0, c_1, \dots, c_{n+1-m_{\xi}(r)}$.
\end{itemize}
\end{theorem}

\begin{theorem}
\label{th:mainidentity3}
Let $\xi=(\ell-\lambda_1,\lambda_1-\lambda_2,\ldots,
\lambda_{n-1}-\lambda_n,\lambda_n)$. Then
\begin{align}
\sum_{\pi\in ^{(n+1)}\mathcal{P}^{\Delta,\geq}_{(\lambda)}}q^{|\pi|}&=\frac{\mathrm{F}_1\left({\rm e}^{-\Lambda_{\xi}}\operatorname{ch}L(\Lambda_{\xi})\right)}{(q^{n+1};q^{n+1})_{\infty}} \label{eq:grounded-char-n+1}\\
&=\frac{1}{(q^M;q^M)_{\infty} \prod_{r=1}^{M-1}(q^r;q^M)_{\infty}^{n+1-m_{\xi}(r)}}\\[2ex]
&=\frac{(q^M;q^M)^n_{\infty}}{ (q;q)^{n+1}_{\infty}} \prod_{1 \leq i <j \leq n+1} \theta(q^{\lambda_i-\lambda_j+j-i};q^M)_{\infty},
\end{align}
where $\lambda_{n+1}$ should be read as $0$.

Equivalently, in combinatorial form: the grounded partitions of $\mathcal{P}^{\Delta,\geq}_{(\lambda)}$ are equinumerous with coloured partitions $\nu$ with parts coloured $c_1, \dots, c_{n+1}$, such that parts divisible by $M$ may only appear in colour $c_1$, and  for all $r \in \{1, \dots, M-1\}$, parts congruent to $r \pmod M$ may appear in colours $c_0, c_1, \dots, c_{n+1-m_{\xi}(r)}$.
\end{theorem}

For $n=1$, Theorems \ref{th:mainidentity1} and \ref{th:mainidentity2} recover Theorem \ref{th:DHK}.

For $n=2$ and $\ell=2$, these theorems can be stated as follows.

\begin{corollary}
\label{cor:gfgrounded22}
For $\lambda \in \mathcal{V}_{2,2}$, let $\mathcal{P}^{\Delta,=}_{(\lambda)}$ (resp. $\mathcal{P}^{\Delta,\geq}_{(\lambda)}$, $^{3}\mathcal{P}^{\Delta,\geq}_{(\lambda)}$) be the set of partitions where the parts are coloured integers in $\{k_{\nu} : k \in \Z_{\geq 0}, \nu \in \mathcal{V}_{2,2}\}$, the smallest part is $0_{\lambda}$, the second smallest part is different from $0_{\lambda}$, and the difference between consecutive parts $k_\nu$ and $k'_\mu$ satisfies $k-k'=\Delta_{\nu, \mu}$ (resp. $k-k' \geq \Delta_{\nu, \mu}$, $k-k'=\Delta_{\nu, \mu}+3m$ for some non-negative integer $m$), where $\Delta$ is given in \eqref{eq:distmatrix22}.

If $\lambda \in \{(0,0),\, (2,0), \, (2,2)\}$, then
\begin{align}
\sum_{\pi\in\mathcal{P}^{\Delta,=}_{(\lambda)}}q^{|\pi|} &= \frac{1}{
(q^2;q^5)_\infty
(q^3;q^5)_\infty
(q;q^3)_\infty
(q^2;q^3)_\infty
}, \label{eq:ex_prod_22}\\
\sum_{\pi\in\mathcal{P}^{\Delta,\geq}_{(\lambda)}}q^{|\pi|} &= \frac{1}{
(q^2;q^5)_\infty
(q^3;q^5)_\infty
(q;q^3)_\infty
(q^2;q^3)_\infty
(q;q)_{\infty}},\\
\sum_{\pi\in ^{3}\mathcal{P}^{\Delta,\geq}_{(\lambda)}}q^{|\pi|} &= \frac{1}{
(q^2;q^5)_\infty
(q^3;q^5)_\infty
(q;q)_{\infty}
}.
\end{align}

If $\lambda \in \{(1,0),\, (1,1), \, (2,1)\}$, then
\begin{align}
\sum_{\pi\in\mathcal{P}^{\Delta,=}_{(\lambda)}}q^{|\pi|} &= \frac{1}{
(q;q^5)_\infty
(q^4;q^5)_\infty
(q;q^3)_\infty
(q^2;q^3)_\infty
},\\
\sum_{\pi\in\mathcal{P}^{\Delta,\geq}_{(\lambda)}}q^{|\pi|} &= \frac{1}{
(q;q^5)_\infty
(q^4;q^5)_\infty
(q;q^3)_\infty
(q^2;q^3)_\infty
(q;q)_{\infty}},\\
\sum_{\pi\in ^{3}\mathcal{P}^{\Delta,\geq}_{(\lambda)}}q^{|\pi|} &= \frac{1}{
(q;q^5)_\infty
(q^4;q^5)_\infty
(q;q)_{\infty}
}.
\end{align}
\end{corollary}
Note that up to some additional factors, the product sides of these identities are the same as those of the Rogers--Ramanujan identities. Moreover, all these infinite products have manifestly positive coefficients and can be easily seen as generating functions for partitions with difference conditions. For example, the product in \eqref{eq:ex_prod_22} can be seen as the generating function for pairs $(\mu, \nu)$ of partitions where $\mu$ only has parts congruent to $2$ or $3$ modulo $5$ and $\nu$ only has parts congruent to $1$ or $2$ modulo $3$.

\medskip
One of the most powerful tools to prove the Andrews--Gordon--Bressoud identities is the machinery of Bailey pairs, first introduced by Bailey \cite{Bailey}, further developed by Andrews \cite{AndrewsBailey} and generalised to a lattice by Agrawal--Andrews--Bressoud \cite{Agrawal}. As discussed before, the product sides of the Andrews--Gordon--Bressoud identities are related to characters of $A_1^{(1)}$, so the Bailey lattice of Agrawal--Andrews--Bressoud can be seen as an $A_1$ Bailey lattice. Milne and Lilly \cite{MilneLilly1,MilneLilly2} extended the Bailey lemma to $A_{n}$ and $C_n$ for all $n$; however, while their work led to many $q$-series identities, it did not produce Andrews--Gordon type identities. A few years later, Andrews--Schilling--Warnaar \cite{AndrewsSchillingWarnaar} discovered an $A_2$ Bailey lattice and used it to prove $A_2$ Andrews--Gordon type identities, whose product side is $\mathrm{F}_1\left({\rm e}^{-\Lambda}\operatorname{ch}L(\Lambda)\right)/(q^3;q^3)_{\infty}$ for all standard modules $\Lambda$ in $A_2^{(1)}$. One of these identities is the following:
\begin{theorem}[Andrews--Schilling--Warnaar]
\label{th:ASW}
Let $k \geq 2$ and $i \in \{1, \dots, k \}$. Let $C$ denote the Cartan matrix of $A_2$. Writing, for any $r=(r_1,r_2) \in \mathbb{Z}^2$, $|r|:=r_1+r_2$ and $(a;q)_r:=(a;q)_{r_1}(a;q)_{r_2}$, 
\begin{align}
\label{eq:ASW}
&\sum_{r^{(j)} \in \Z^2} \frac{q^{\frac{1}{2}\sum_{j=1}^{k-1}r^{(j)}Cr^{(j)} + \sum_{j=1}^{k-1} |r^{(j)}|}(1-q^{|r^{(i-1)}|+1})}{(q;q)_{r^{(1)}-r^{(2)}} \cdots (q;q)_{r^{(k-2)}-r^{(k-1)}}(q;q)_{r^{(k-1)}}(q;q)_{|r^{(k-1)}|+1}}\\
& = \frac{(q^i,q^i,q^{2i},q^{3k-2i+1},q^{3k-i+1},q^{3k-i+1},q^{3k+1},q^{3k+1};q^{3k+1})_{\infty}}{(q;q)^3_{\infty}}.
\end{align}
\end{theorem}

\begin{remark}
Note that the product side in the case $n=2$ of Theorem \ref{th:mainidentity3} is exactly the same as the one in Andrews--Schilling--Warnaar's results, so $^{(3)}\mathcal{P}^{\Delta,\geq}_{(\lambda)}$ corresponding to $A_2^{(1)}$ at level $\ell$ gives a combinatorial interpretation of the sum-sides of \cite[Theorems 5.5, 5.7 and 5.8]{AndrewsSchillingWarnaar}. For example, the left-hand side of \eqref{eq:ASW} can be seen as the generating function for grounded partitions in $^{(3)}\mathcal{P}^{\Delta,\geq}_{((2i-2,i-1))}$ for $A_2^{(1)}$ at level $3k-2$. More generally, Theorem \ref{th:mainidentity3} can be seen as a combinatorial generalisation of Andrews--Schilling--Warnaar's results for higher rank.
\end{remark}

In the same paper, they were able to obtain $q$-series identities whose product sides are $\mathrm{F}_1\left({\rm e}^{-\Lambda}\operatorname{ch}L(\Lambda)\right) \times (q;q)_{\infty}/(q^3;q^3)_{\infty}$ for a few particular $\Lambda$'s. These identities could be seen as $A_2$ versions of the Rogers--Ramanujan identities, as indeed the product side of the Rogers--Ramanujan identities is $\mathrm{F}_1\left({\rm e}^{-\Lambda}\operatorname{ch}L(\Lambda)\right) \times (q;q)_{\infty}/(q^2;q^2)_{\infty}$ for $\Lambda$ standard modules of level $3$ in $A_1^{(1)}$. It was then an open question to find identities whose product side is $\mathrm{F}_1\left({\rm e}^{-\Lambda}\operatorname{ch}L(\Lambda)\right) \times (q;q)_{\infty}/(q^{3};q^{3})_{\infty}$ for $\Lambda$ standard modules in $A_2^{(1)}$, and whose sum side has manifestly positive coefficients. Level $2$ gives the Rogers--Ramanujan identities, while Andrews--Schilling--Warnaar \cite{AndrewsSchillingWarnaar} were able to find and prove four identities for level $4$. These identities and a fifth similar one conjectured by Feigin--Foda--Welsh \cite{FeiginFodaWelsh} were (re)proved by Corteel--Welsh \cite{CorteelWelsh}. A few more identities of this type were proved by Corteel, the second author and Uncu \cite{Doussecyl}, and later Warnaar \cite{Warnaar23} proved identities for all the standard modules whose level is not divisible by $3$.
These three proofs were all based on cylindric partitions, which we will introduce shortly.
Soon after, Warnaar \cite{W25} managed to find the whole family of $A_2^{(1)}$ Rogers--Ramanujan identities by generalising the Bailey chain of \cite{AndrewsSchillingWarnaar} to a Bailey tree, which also proved a conjecture of Kanade--Russell \cite{KRconj}.
\begin{remark}
Note that the goal of this paper is not, contrarily to \cite{Doussecyl} and \cite{Warnaar23}, to find identities whose product side is $\mathrm{F}_1\left({\rm e}^{-\Lambda}\operatorname{ch}L(\Lambda)\right) \times (q;q)_{\infty}/(q^{n+1};q^{n+1})_{\infty}$, and which would directly generalise the Andrews--Gordon identities. It is to find identities whose product side is $\mathrm{F}_1\left({\rm e}^{-\Lambda}\operatorname{ch}L(\Lambda)\right)$ (Theorem \ref{th:mainidentity1}), $\mathrm{F}_1\left({\rm e}^{-\Lambda}\operatorname{ch}L(\Lambda)\right)/(q;q)_{\infty}$ (Theorem \ref{th:mainidentity2}), or $\mathrm{F}_1\left({\rm e}^{-\Lambda}\operatorname{ch}L(\Lambda)\right)/(q^{n+1};q^{n+1})_{\infty}$ (Theorem \ref{th:mainidentity3}), generalising Theorem \ref{th:DHK}.
\end{remark}

\medskip
Cylindric partitions, which were introduced by Gessel and Krattenthaler~\cite{GK97}, are defined as follows.

Let \( n,\ell \geq 1 \) and let \( \xi = (\xi_0, \dots, \xi_n) \) be a weak composition of $\ell$. A \emph{cylindric partition} with profile \( \xi \) is an \( (n+1) \)-tuple of partitions \( \pi = (\pi^{(1)}, \dots, \pi^{(n+1)}) \) such that
  \begin{itemize}
  \item \( \pi^{(i)}_j \geq \pi^{(i+1)}_{j+\xi_i} \) for
    \( 1 \leq i \leq n \) and \( j \geq 1 \), and
  \item \( \pi^{(n+1)}_j \geq \pi^{(1)}_{j+\xi_0} \) for \( j \geq 1 \).
  \end{itemize}
Let \( \mathcal{CYL}_\xi \) denote the set of cylindric partitions of
  profile \( \xi \). For a cylindric partition $\pi$, its size \( |\pi| \) is the sum of all its entries, and
  \( \max(\pi) \) is its largest entry, with \( \max(\pi) = 0 \) for the
  empty cylindric partition.

Borodin~\cite{Bor07} gave an infinite product formula for the size generating function of cylindric partitions of fixed profile. Later, Tingley~\cite{Tin08} endowed cylindric partitions of fixed profile with an affine crystal structure. As observed by Tingley, this yields a representation-theoretic proof of Borodin's product formula.

\begin{theorem}[Borodin, Tingley]
\label{th:cylprod}
Let \( n,\ell \geq 1 \). Let \( \xi = (\xi_0, \dots, \xi_n) \) be a weak composition of $\ell$ and $\Lambda_{\xi} = \xi_0 \Lambda_0 + \xi_1 \Lambda_1 + \cdots + \xi_n \Lambda_n$. Then
\begin{align}
\label{eq:cylchar}
\sum_{\pi \in \mathcal{CYL}_\xi} q^{|\pi|} = \frac{\mathrm{F}_1\left({\rm e}^{-\Lambda_{\xi}}\operatorname{ch}L(\Lambda_{\xi})\right)}{(q^{n+1};q^{n+1})_{\infty}}.
\end{align}
\end{theorem}
This was used by Foda--Welsh \cite{FodaWelsh} to give a proof of the Andrews--Gordon--Bressoud identities using the combinatorics of cylindric partitions. 

Recently, Foda--Welsh \cite{FodaWelsh} introduced so-called highest lift configurations, later renamed tight cylindric partitions by Kanade and Russell~\cite{KR26}, whose generating function is exactly the principally specialised character, without the $(q^{n+1};q^{n+1})_{\infty}$ factor.

A cylindric partition \( \pi \) is \emph{tight} if, for every positive integer \( j \), there exists some \( i \) such that \( \pi^{(i)} \) does not contain \( j \) as a part. Let $\mathcal{T}_{\xi}$ denote the set of tight cylindric partitions of profile $\xi$.

\begin{theorem}[Foda--Welsh]
Let \( n,\ell \geq 1 \). Let \( \xi = (\xi_0, \dots, \xi_n) \) be a weak composition of $\ell$ and $\Lambda_{\xi} = \xi_0 \Lambda_0 + \xi_1 \Lambda_1 + \cdots + \xi_n \Lambda_n$. Then
\begin{align}
\label{eq:KR}
\sum_{\pi \in \mathcal{T}_\xi} q^{|\pi|} = \mathrm{F}_1\left({\rm e}^{-\Lambda_{\xi}}\operatorname{ch}L(\Lambda_{\xi})\right).
\end{align}
\end{theorem}
Kanade--Russell~\cite{KR26} gave recurrences satisfied by the generating functions for tight cylindric partitions, analogous to those of Corteel-Welsh \cite{CorteelWelsh}. They also gave a bijection between tight cylindric partitions for $n=1$ and all $\ell$ and Dousse--Hardiman--Konan's grounded partitions.

\begin{theorem}[Kanade--Russell]
\label{th:KRbij}
Let $\ell \geq 1$ and $j \in \{0, 1, \dots, \ell \}$.
There is an explicit size-preserving bijection between $\mathcal{T}_{(\ell-j,j)}$ and $\mathcal{P}^{=}_{(j)}$, where $\mathcal{P}^{=}_{(j)}$ is defined as in Theorem \ref{th:DHK}.
\end{theorem}

More generally, as the product side of \eqref{eq:cylchar} (resp. \eqref{eq:KR}) is the same as the one of \eqref{eq:grounded-char-n+1} (resp. \eqref{eq:grounded-char}), it means that, when $\xi=(\ell-\lambda_1,\lambda_1-\lambda_2,\ldots,
\lambda_{n-1}-\lambda_n,\lambda_n)$, the sets $\mathcal{CYL}_{\xi}$ and $^{(n+1)}\mathcal{P}^{\Delta,\geq}_{(\lambda)}$ (resp. $\mathcal{T}_{\xi}$ and $\mathcal{P}^{\Delta,=}_{(\lambda)}$) are equinumerous. It is thus natural to look for a bijection between them, as Kanade and Russell did in the case $n=1$.

In Section \ref{sec:conn-with-cylindr}, we describe an explicit bijection $\Psi$ between $\mathcal{CYL}_{\xi}$ and $^{(n+1)}\mathcal{P}^{\Delta,\geq}_{(\lambda)}$, whose restriction to $\mathcal{T}_{\xi}$ induces a bijection between $\mathcal{T}_{\xi}$ and $\mathcal{P}^{\Delta,=}_{(\lambda)}$.

\begin{theorem}
\label{th:bij}
Let $n, \ell \geq 1$. Let $\xi=(\ell-\lambda_1,\lambda_1-\lambda_2,\ldots,\lambda_{n-1}-\lambda_n,\lambda_n)$ be a weak composition of $\ell$ (or equivalently, let $(\lambda_1, \dots, \lambda_n) \in \mathcal{V}_{n,\ell}$).
There is an explicit size-preserving bijection $\Psi$ between $\mathcal{CYL}_{\xi}$ and $^{(n+1)}\mathcal{P}^{\Delta,\geq}_{(\lambda)}$. Moreover, if $\Psi(\pi)=\mu$, then the number of non-zero parts of $\mu$ is $\max(\pi)$.
\end{theorem}

\begin{theorem}
\label{th:bij2}
Let $n, \ell \geq 1$. Let $\xi=(\ell-\lambda_1,\lambda_1-\lambda_2,\ldots,\lambda_{n-1}-\lambda_n,\lambda_n)$ be a weak composition of $\ell$ (or equivalently, let $(\lambda_1, \dots, \lambda_n) \in \mathcal{V}_{n,\ell}$).
The map $\Psi$ of Theorem \ref{th:bij} induces a size-preserving bijection between $\mathcal{T}_{\xi}$ and $\mathcal{P}^{\Delta,=}_{(\lambda)}$. Moreover, if $\Psi(\pi)=\mu$, then the number of non-zero parts of $\mu$ is $\max(\pi)$.
\end{theorem}

When $n=1$, Theorem \ref{th:bij2} reduces to Kanade and Russell's Theorem \ref{th:KRbij}, and our bijection reduces to theirs. Theorem \ref{th:bij} gives the following.

\begin{corollary}
\label{th:bij1l}
Let $\ell \geq 1$ and $j \in \{0, 1, \dots, \ell \}$. Let $^2\mathcal{P}^{\geq}_{(j)}$ be the set of partitions where the parts are coloured integers in $\{k_{(i)} : k \in \N_{\geq 0},\ i \in \{0, 1, \dots, \ell \} \}$, the smallest part is $0_{(j)}$, the second smallest part is different from $0_{(j)}$, and if $k_{(i)}$, $k'_{(i')}$ are consecutive parts, then $k-k'=|i-i'|+2m$ for some $m \in\Z_{\geq 0}$.

There is a size-preserving bijection between $\mathcal{CYL}_{(\ell-j,j)}$ and $^2\mathcal{P}^{\geq}_{(j)}$.
\end{corollary}

\begin{remark}
From Theorems \ref{th:bij} and \ref{th:bij2}, we also immediately obtain identities between the cylindric partitions of $\mathcal{T}_{\xi}$ and the partitions with congruence conditions described in Theorem \ref{th:mainidentity3}.
\end{remark}

\medskip
The paper is organised as follows. In Section~\ref{sec:KacMoody}, we recall the necessary definitions and results on affine Kac--Moody Lie algebras. In Section \ref{sec:prod_char}, we give explicit formulas for the principal specialisation of the characters. In Section \ref{sec:crystals}, we recall some basics on perfect crystals and introduce the $A_n^{(1)}$ perfect crystal of level $\ell$ which will be used in the subsequent sections. In Section \ref{sec:grounded}, we introduce the grounded partitions related to this crystal. In Section \ref{sec:proofs}, we compute the energy of the crystal explicitly, connect it to the distance in the crystal graph, and use it to give an explicit description of the corresponding grounded partitions, hence proving our main results on grounded partitions and characters. Finally, in Section \ref{sec:conn-with-cylindr}, we give the explicit bijections between cylindric and grounded partitions.

\section{Basics on affine Kac--Moody Lie algebras}
\label{sec:KacMoody}
In this section, we recall some fundamental results about Kac--Moody Lie algebras and fix notation. Classical references on the subject are \cite{Kac90,Car10}.

Let $I$ be a finite set. A \emph{generalised Cartan matrix} is a matrix
$A=(a_{ij})_{i,j\in I}$ with integer entries such that $a_{ii}=2$,
$a_{ij}\leq0$ for $i\neq j$, and $a_{ij}=0$ if and only if $a_{ji}=0$.
It is \emph{symmetrisable} if there is a diagonal matrix $D$ with positive
integer diagonal entries such that $DA$ is symmetric. Fix a symmetrisable
generalised Cartan matrix $A$.

Set $n\coloneq\operatorname{rank}(A)$. A \emph{realisation} of $A$ consists
of a complex vector space $\mathfrak h$ of dimension $2|I|-n$, called the \emph{Cartan subalgebra}, together with
linearly independent sets
$\{h_i:i\in I\}\subseteq\mathfrak h$ and
$\{\alpha_i:i\in I\}\subseteq\mathfrak h^*$ satisfying
$\alpha_j(h_i)=a_{ij}$. The elements $\alpha_i$ are the
\emph{simple roots}, and the elements $h_i$ are the \emph{simple coroots}.

The \emph{symmetrisable Kac--Moody algebra} associated with $A$ is the complex
Lie algebra $\mathfrak g=\mathfrak g(A)$ generated by $\mathfrak h$ and
elements $e_i,f_i$, for $i\in I$. For $x\in\mathfrak g$, define
$\operatorname{ad}x\in\operatorname{End}_{\C}(\mathfrak g)$ by
$(\operatorname{ad}x)(y)\coloneq[x,y]$ for $y\in\mathfrak g$. The defining
relations of $\mathfrak g$ are
\begin{align}
[h,h']&=0
\qquad(h,h'\in\mathfrak h),
\\
[h,e_i]&=\alpha_i(h)e_i
\qquad(h\in\mathfrak h,\ i\in I),
\\
[h,f_i]&=-\alpha_i(h)f_i
\qquad(h\in\mathfrak h,\ i\in I),
\\
[e_i,f_j]&=\delta_{ij}h_i
\qquad(i,j\in I),
\\
(\operatorname{ad}e_i)^{1-a_{ij}}(e_j)&=0
\qquad(i,j\in I,\ i\neq j),
\\
(\operatorname{ad}f_i)^{1-a_{ij}}(f_j)&=0
\qquad(i,j\in I,\ i\neq j),
\end{align}
where $\delta_{ij}$ is the usual Kronecker delta which equals $1$ if $i=j$ and $0$ otherwise.

Choose $d_1,\ldots,d_{|I|-n}\in\mathfrak h$ such that
$\{h_i:i\in I\}\sqcup\{d_1,\ldots,d_{|I|-n}\}$ is a basis of $\mathfrak h$.
The \emph{dual weight lattice} is
$$P^\vee \coloneq \bigoplus_{i \in I} \Z h_i
\oplus \Z d_1 \oplus \cdots \oplus \Z d_{|I|-n},$$
and the \emph{weight lattice} is
$$P = \{\Lambda \in \mathfrak h^* : \Lambda(P^\vee) \subset \Z\}.$$
For all $i\in I$, the \emph{fundamental weight} $\Lambda_i\in\mathfrak h^*$ is
defined by
\begin{align}
\Lambda_i(h_j)
&=\delta_{ij}
\qquad \forall j\in I,
&
\Lambda_i(d_s)
&=0
\qquad \forall 1\leq s\leq |I|-n.
\end{align}

Set $Q\coloneq\bigoplus_{i\in I}\Z\alpha_i$ and
$Q_+\coloneq\bigoplus_{i\in I}\Z_{\geq0}\alpha_i$. For
$\beta\in\mathfrak h^*$, define the \emph{root space}
\begin{align}
\mathfrak g_\beta
&\coloneq
\{x\in\mathfrak g:[h,x]=\beta(h)x\text{ for every }h\in\mathfrak h\}.
\end{align}
A nonzero element $\beta\in\mathfrak h^*$ is a \emph{root} if
$\mathfrak g_\beta\neq0$. Write $\Phi$ for the set of roots, also called \emph{root system}. Similarly, let $\Phi^\vee$ denote the \emph{dual root system}, i.e. the set of roots of $\mathfrak g(^tA)$. We have the direct sum decomposition
$\mathfrak g=\mathfrak h\oplus\bigoplus_{\beta\in\Phi}\mathfrak g_\beta$,
and every root lies in $Q$. Set
$\Phi_+\coloneq\Phi\cap Q_+$. Then
$\Phi=\Phi_+\sqcup(-\Phi_+)$, and the elements of $\Phi_+$ are the
\emph{positive roots}. For $\beta\in\Phi$, define its \emph{multiplicity} by
$\operatorname{mult}(\beta)\coloneq\dim_{\C}\mathfrak g_\beta$. 

For $i\in I$, define $s_i\in\operatorname{GL}(\mathfrak h^*)$ by
$s_i(\Lambda)\coloneq\Lambda-\Lambda(h_i)\alpha_i$. The \emph{Weyl group}
$W$ of $\mathfrak g$ is the subgroup of
$\operatorname{GL}(\mathfrak h^*)$ generated by the simple reflections
$s_i$, for $i\in I$. For $w\in W$, its \emph{length} $\ell(w)$ is defined as the
smallest $r\geq0$ such that $w=s_{i_1}\cdots s_{i_r}$ for some
$i_1,\ldots,i_r\in I$.

Set $\rho\coloneq\sum_{i\in I}\Lambda_i$, so that $\rho(h_i)=1$ for every
$i\in I$. Let
$$P^+\coloneq\{\Lambda\in P:
\Lambda(h_i)\in\Z_{\geq0}\text{ for every }i\in I\}.$$
Its elements are called the \emph{dominant integral weights}.

For $\Lambda\in P^+$, there is a unique
irreducible $\mathfrak g$-module, denoted $L(\Lambda)$ and called the \emph{irreducible highest weight module with highest weight $\Lambda$}, which is generated by a nonzero vector
$v_\Lambda$ satisfying $hv_\Lambda=\Lambda(h)v_\Lambda$ for every
$h\in\mathfrak h$ and $e_i v_\Lambda=0$ for every $i\in I$.

For $\beta\in\mathfrak h^*$, define the \emph{weight space}
\begin{align}
L(\Lambda)_\beta
&\coloneq
\{v\in L(\Lambda):hv=\beta(h)v\text{ for every }h\in\mathfrak h\}.
\end{align}
We have the direct sum decomposition
\begin{align}
L(\Lambda)
&=
\bigoplus_{\beta\in Q_+}L(\Lambda)_{\Lambda-\beta},
\end{align}
and each weight space is finite-dimensional.

For $\mu\in\mathfrak h^*$, let $e^\mu$ be a formal symbol, with
$e^\mu e^\nu=e^{\mu+\nu}$. Write
\begin{align}
\Z[[Q_+]]
&\coloneq
\left\{
\sum_{\beta\in Q_+}c_\beta e^{-\beta}:c_\beta\in\Z
\right\}.
\end{align}
The \emph{character} of $L(\Lambda)$ is defined as
\begin{align}
\operatorname{ch}L(\Lambda)
&\coloneq
\sum_{\beta\in Q_+}
\dim_{\C}L(\Lambda)_{\Lambda-\beta}\,e^{\Lambda-\beta}
\in e^\Lambda\Z[[Q_+]].
\end{align}

\begin{theorem}[Weyl--Kac character formula]
\label{thm:Weyl-Kac-character-formula}
Let $\mathfrak g$ be a symmetrisable Kac--Moody algebra, and let
$\Lambda\in P^+$. Then the character of $L(\Lambda)$ can be expressed as
\begin{align}
\operatorname{ch}L(\Lambda)
&=
\frac{
\displaystyle\sum_{w\in W}(-1)^{\ell(w)}
e^{w(\Lambda+\rho)-\rho}
}{
\displaystyle\prod_{\beta\in\Phi_+}
(1-e^{-\beta})^{\operatorname{mult}(\beta)}
}.
\end{align}
\end{theorem}

\begin{remark}
The product in the denominator is seen as an element of $\Z[[Q_+]]$; it has constant term $1$ and
is therefore invertible. The numerator and quotient are seen as elements of
$e^\Lambda\Z[[Q_+]]$.
\end{remark}

\begin{remark}
From the definition of the character, it is obvious that the \emph{normalised character} $e^{-\Lambda} \operatorname{ch}L(\Lambda)$ is a series in $\Z[[Q_+]]$ with non-negative coefficients. This fact is however not apparent from the Weyl--Kac character formula. 
\end{remark}

A generalised Cartan matrix $A=(a_{ij})_{i,j\in I}$ is
\emph{indecomposable} if there is no decomposition
$I=I_1\sqcup I_2$ into nonempty subsets such that $a_{ij}=0$ for every
$i\in I_1$ and $j\in I_2$. An indecomposable symmetrisable generalised
Cartan matrix $A$ is \emph{of affine type} if
$\operatorname{rank}(A)=|I|-1$ and there exist positive integers $a_i$, for all
$i\in I$, such that
\begin{align}
\sum_{j\in I}a_{ij}a_j
&=0
\qquad(i\in I).
\end{align}
The symmetrisable Kac--Moody algebra $\mathfrak g(A)$ is an
\emph{affine Kac--Moody algebra} if $A$ is of affine type.

From now on, assume that $A$ is of \textbf{affine type}.  The positive integers $a_i$ are unique
after requiring $\gcd\{a_i:i\in I\}=1$ and are called the \emph{Kac labels}.
Similarly, there are unique positive integers $a_i^\vee$ such that for $i\in I$, 
$\gcd\{a_i^\vee:i\in I\}=1$ and
$\sum_{i\in I}a_i^\vee a_{ij}=0$ for every $j\in I$. They are the
\emph{co-Kac labels}.

The \emph{canonical central element} is
$c\coloneq\sum_{i\in I}a_i^\vee h_i$. The \emph{level} of an element $\Lambda \in P^+$ is defined to be $\mathrm{lev}(\Lambda) := \Lambda(c)$, and $L(\Lambda)$ is also said to be of level $\mathrm{lev}(\Lambda)$.

Let $n=\operatorname{rank}(A)$, and use the standard affine numbering
$I=\{0,1,\ldots,n\}$. Choose the complementary basis
element $d\in\mathfrak h$ from the realisation of $A$ so that
$\alpha_i(d)=\delta_{i0}$ for all $i\in I$. Thus
$\{h_0,\ldots,h_n,d\}$ is a basis of $\mathfrak h$, and the fundamental
weights satisfy $\Lambda_i(h_j)=\delta_{ij}$ and $\Lambda_i(d)=0$ for all
$i,j\in I$.

The \emph{null root} is
$\delta\coloneq\sum_{i=0}^{n}a_i\alpha_i$. For all $j\in I$, we have
$\delta(h_j)=\sum_{i=0}^{n}a_i a_{ji}=0$, while
$\delta(d)=a_0$. The weight lattice can be written
\begin{align}
P
&=
\bigoplus_{i=0}^{n}\Z\Lambda_i\oplus \Z \frac{1}{a_0} \delta,
\end{align}
and the elements of $P$ are called the \emph{affine weights}.


We continue with this simple lemma, which relates the simple roots and fundamental weights, and for which we could not find a reference in the literature.

\begin{lemma}\label{lem:La_alpha}
For all $i \in \{0, \dots, n\}$, the following identity holds in $\mathfrak h^*$:
\begin{align}
\alpha_i
&=
\sum_{j=0}^{n}a_{ji}\Lambda_j+ \frac{\delta_{i0}}{a_0}\delta.
\end{align}
\end{lemma}

\begin{proof}
Fix $i \in \{0, \dots, n\}$. For all $k \in \{0, \dots, n\}$, we have
\begin{align}
\left(
\sum_{j=0}^{n}a_{ji}\Lambda_j+\frac{\delta_{i0}}{a_0}\delta
\right)(h_k)
&=
\sum_{j=0}^{n}a_{ji}\delta_{jk}
+\frac{\delta_{i0}}{a_0}\delta(h_k)
\\
&=
a_{ki}
\\
&=
\alpha_i(h_k).
\end{align}
Moreover,
\begin{align}
\left(
\sum_{j=0}^{n}a_{ji}\Lambda_j+\frac{\delta_{i0}}{a_0}\delta
\right)(d)
&=
\frac{\delta_{i0}}{a_0}\delta(d)
\\
&=
\delta_{i0}
\\
&=
\alpha_i(d).
\end{align}
Since $\{h_0,\ldots,h_n,d\}$ is a basis of $\mathfrak h$,
the result is proved.
\end{proof}

\begin{remark}
For all affine types except $A_{2n}^{(2)}$, $a_0=1$, making the above results slightly simpler.
\end{remark}

We use it to express the simple roots (except $\alpha_0$) in terms of the fundamental weights in $A_n^{(1)}$, which will be needed in Section \ref{sec:proofs}.
\begin{lemma}\label{lem:alpha_in_terms_of_lambda}
In $A_n^{(1)}$, for all $i\in\{1,\ldots,n\}$,
$$\alpha_i =2\Lambda_i-\Lambda_{i-1}-\Lambda_{i+1},$$
where $\Lambda_{n+1}$ should be read as $\Lambda_{0}$.
\end{lemma}
\begin{proof}
The Cartan matrix of $A_n^{(1)}$ has entries $a_{ji}=2\delta_{ji}-\delta_{j,i-1}-\delta_{j,i+1}$, where the indices are read modulo $n+1$. Thus, for $i\in\{1,\ldots,n\}$,
\begin{align}
\alpha_i
&=\sum_{j=0}^{n}a_{ji}\Lambda_j+\frac{\delta_{i0}}{a_0}\delta
\qquad{\scriptstyle\textcolor{gray!60}{\text{by Lemma~\ref{lem:La_alpha}}}}
\\
&=\sum_{j=0}^{n}a_{ji}\Lambda_j
\qquad{\scriptstyle\textcolor{gray!60}{\text{as $i\neq0$}}}
\\
&=\sum_{j=0}^{n}(2\delta_{ji}-\delta_{j,i-1}-\delta_{j,i+1})\Lambda_j
\\
&=2\Lambda_i-\Lambda_{i-1}-\Lambda_{i+1}.
\qquad{\scriptstyle\textcolor{gray!60}{\text{where the indices are read modulo $n+1$}}}
\end{align}
\end{proof}

\section{Product formula for the principal specialisation of the character}
\label{sec:prod_char}
To make the connection between characters and partitions, it is often useful to use specialisations of the character.

For a sequence $s = (s_0,s_1,\ldots,s_n)$ of positive integers, the \emph{$s$-specialisation} is defined as
\[
\mathrm{F}_s\colon \ \Z[[{\rm e}^{-\alpha_0},{\rm e}^{-\alpha_1},\ldots,{\rm e}^{-\alpha_n}]]\to \Z[[q]],\qquad {\rm e}^{-\alpha_i}\mapsto q^{s_i}.
\]
The special case $s=(1,1,\ldots,1)$ is called the \emph{principal specialisation} and is denoted by $\mathrm{F}_1$.

The Lepowsky product formula \cite{Lepowskyproduct} allows one to rewrite the principal specialisation of the normalised character as a quotient of $q$-Pochhammer symbols. We will state it using
$$D(\Phi)=\prod_{\beta\in\Phi_+} (1-e^{-\beta})^{\operatorname{mult}(\beta)},$$
the denominator of the Weyl--Kac character formula.

\begin{theorem}[Lepowsky's product formula]
Let $\mathfrak{g}$ be any affine Kac--Moody Lie algebra with root system $\Phi$ and let $\Lambda=\sum_{i\in I} m_i\Lambda_i \in P_{+}$. Then
\begin{equation}
\label{eq:lepowsky}
\mathrm{F}_1\bigl({\rm e}^{-\Lambda}\operatorname{ch}L(\Lambda)\bigr) = \frac{\mathrm{F}_{(m_0+1,\ldots,m_n+1)} \left( D\bigl(\Phi^\vee\bigr)\right)}{\mathrm{F}_1 \left( D\bigl(\Phi^\vee\bigr) \right)}.
\end{equation}
\end{theorem}

This formula has been used to give explicit formulas for the principal specialisation of the character for all dominant integral weights in type $A_n^{(1)}$ by Sills \cite{Sills2018} and Warnaar \cite{Warnaar23}, in type $C_n^{(1)}$ by Griffin--Ono--Warnaar \cite{GOW16}, and in types $A_{2n}^{(2)}$ and $D_{n+1}^{(2)}$ by  Kanade--Russell--Tsuchioka--Warnaar \cite{KRTW}.

Here we also need the principal specialisation of all the $A_n^{(1)}$ standard modules, in a form that easily relates to generating functions for partitions with congruence conditions. We give an expression similar to the one in \cite{Sills2018}, but as it was given without proof there, we include a proof here for the sake of completeness.

A \emph{cyclic interval} of $\{0, 1, \dots, n\}$ of length $k$ is a set $\{i_1, \dots, i_k\}$ with $1 \leq k \leq n$ such that for all $j \in \{1, \dots , k\}$, $i_j \in \{0, 1, \dots, n\}$ and for all $j \in \{1, \dots , k-1\}$, $i_{j+1} \equiv i_j +1 \pmod {n+1}$.
For example, $\{2,3,4\}$ and $\{4,0,1\}$ are cyclic intervals of $\{0, 1, 2,3, 4\}$ of length $3$. Let $\mathcal{C}_n$ denote the set of cyclic intervals of $\{0, 1, \dots, n\}$. In the following, we denote by $[i,j]$ the cyclic interval $\{i, i+1, \dots, j\}$ of $\{0, 1, \dots, n\}$.

Let $M=\ell+n+1$. 

The following observation will allow us to see that several infinite products appearing in the character formulas have manifestly positive coefficients.
\begin{lemma}
\label{lem:cyclic_intervals}
Let $\xi=(\xi_0,\ldots,\xi_n)$ be a weak composition of $\ell$. For all $r \in \{1, \dots , M-1\}$, let $m_{\xi}(r)$ denote the number of cyclic intervals $[i,j]$ of $\{0, 1, \dots, n\}$ such that
$$\sum_{k \in [i,j]} (\xi_k+1)=r.$$
Then for all $r \in \{1, \dots , M-1\}$,  $m_{\xi}(r) \leq n+1$.
\end{lemma}
\begin{proof}
Let $r \in \{1, \dots , M-1\}$. For each starting point $i \in \{0, 1, \dots, n\}$, there is at most one ending point $j \in \{0, 1, \dots, n\}$ such that $\sum_{k \in [i,j]} (\xi_k+1)=r$. Indeed, if there is such an ending point $j$, then because all the summands are strictly positive, any $j'$ cyclically between $i$ and $j$ (resp. $j$ and $i$) will satisfy $\sum_{k \in [i,j']} (\xi_k+1) <r$ (resp. $>r$). The bound is proven by noticing that there are $n+1$ possible starting points.
\end{proof}

We are now ready to prove the main theorem of this section, which is instrumental in giving the product or congruence conditions side in the main theorems.
\begin{theorem}
\label{th:product_formula}
Let $\xi=(\xi_0,\ldots,\xi_n)$ be a weak composition of $\ell$, and write $\Lambda_\xi :=\sum_{i=0}^{n}\xi_i\Lambda_i$. Then
\begin{equation}
\mathrm{F}_1(e^{-\Lambda_\xi}\operatorname{ch}L(\Lambda_\xi))
=
\frac{(q^{n+1};q^{n+1})_{\infty}}{(q^M;q^M)_{\infty} \prod_{r=1}^{M-1}(q^r;q^M)_{\infty}^{n+1-m_{\xi}(r)}}.
\end{equation}
Moreover, $n+1-m_{\xi}(r)$ is non-negative for all $1 \leq r \leq M-1$.
\end{theorem}
\begin{proof}
 In $A_n^{(1)}$, the Cartan matrix is symmetric, so $\Phi=\Phi^\vee$.

By \cite[p.568]{Car10}, in $A_n^{(1)}$,
$$\Phi = \Phi_{\mathrm{Re}} \sqcup \Phi_{\mathrm{Im}},$$
where
$$\Phi_{\mathrm{Re}} = \{ \alpha + k \delta : \alpha \in \Phi_0, k \in \Z \}\text{ with multiplicity $1$},$$
$$\Phi_{\mathrm{Im}} = \{ k \delta :  k\in \Z^{*} \} \text{ with multiplicity $n$},$$
and 
$$\Phi_{0} = \{ \alpha_i + \cdots + \alpha_j : 1 \leq i \leq j \leq n \} \sqcup \{ -\alpha_i - \cdots - \alpha_j : 1 \leq i \leq j \leq n \}.$$
Thus
\begin{align}
\Phi_{\mathrm{Re}}^+ =& \{  \alpha_i + \cdots + \alpha_j + k \delta :  1 \leq i \leq j \leq n,\ k \geq 0 \}\\
&\sqcup \{ \delta -(\alpha_i + \cdots + \alpha_j) + k \delta :  1 \leq i \leq j \leq n,\ k \geq 0 \}\\
=& \{  \alpha_i + \cdots + \alpha_j + k \delta :  1 \leq i \leq j \leq n,\ k \geq 0 \}\\
&\sqcup \{ \alpha_{j+1} + \cdots + \alpha_n+\alpha_0 + \cdots + \alpha_{i-1} + k \delta :  1 \leq i \leq j \leq n,\ k \geq 0 \} \label{eq:roots1}\\
=& \{  \alpha_i + \cdots + \alpha_j + k \delta :  [i,j] \text{ cyclic interval of }\{0, 1, \dots, n\},\ k \geq 0 \}, \label{eq:roots2}
\end{align}
and
$$\Phi_{\mathrm{Im}}^+ = \{ k \delta :  k \geq 1 \} \text{ with multiplicity $n$}.$$
Then by \eqref{eq:roots2},
\begin{equation}
\label{eq:DPhi}
\begin{aligned}
D(\Phi) &= \prod_{k \geq 1}(1-e^{-k\delta})^n \prod_{[i,j]\in \mathcal{C}_n} \prod_{k \geq 0}(1-e^{-\alpha_i - \cdots - \alpha_j - k\delta})\\
&= (e^{-\delta};e^{-\delta})_\infty^n \prod_{[i,j]\in \mathcal{C}_n}(e^{-\alpha_i - \cdots - \alpha_j}; e^{-\delta})_\infty.
\end{aligned}
\end{equation}

Noticing that for all $1 \leq r \leq n$, there are exactly $n+1$ cyclic intervals of $\{0, 1, \dots, n\}$ of length $r$, we obtain the following formula for the principal specialisation of $D(\Phi)$:
\begin{align}
\mathrm{F}_1\left( D\bigl(\Phi^\vee\bigr)\right) &= (q^{n+1};q^{n+1})_\infty^n \prod_{r=1}^{n} (q^{r};q^{n+1})_\infty^{n+1}\\
&= \frac{(q;q)_\infty^{n+1}}{(q^{n+1};q^{n+1})_\infty}. \label{eq:F1(D)}
\end{align}

In a similar way, we obtain
 \begin{align*}
\mathrm{F}_{(\xi_0+1,\ldots,\xi_n+1)} \left( D\bigl(\Phi^\vee\bigr)\right) &= (q^{M};q^{M})_\infty^n \prod_{r=1}^{M-1} (q^{r};q^{M})_\infty^{m_{\xi}(r)}.
\end{align*}

Using \eqref{eq:lepowsky} with the last two formulas yields the desired formula, and by Lemma \ref{lem:cyclic_intervals}, all the $n+1-m_{\xi}(r)$ are non-negative.
\end{proof}

\begin{remark}
Except for the factor $(q^{n+1};q^{n+1})_{\infty}$ in the numerator, Theorem \ref{th:product_formula} gives a manifestly positive expression which is the generating function for partitions with congruence conditions. 

Moreover, whenever $m_{\xi}(r) \leq n$ for all $r$ (which is the case when there is no cyclic periodicity in the parts of $\xi$), we get an extra $(q;q)_{\infty}$ in the denominator which cancels with $(q^{n+1};q^{n+1})_{\infty}$ and this formula is already manifestly positive and the generating function for partitions with congruence conditions:
$$\mathrm{F}_1(e^{-\Lambda_\xi}\operatorname{ch}L(\Lambda_\xi))
=
\frac{1}{\prod_{r=1}^{M-1}(q^r;q^M)_{\infty}^{n-m_{\xi}(r)} \prod_{s=1}^{n}(q^s;q^{n+1})_\infty}.$$
\end{remark}

\begin{remark}
When $\xi=(\ell-\lambda_1,\lambda_1-\lambda_2,\ldots,
\lambda_{n-1}-\lambda_n,\lambda_n)$ with $\lambda \in \mathcal{V}_{n,\ell}$, which is the parametrisation we use throughout the paper, we have for all $r \in \{1, \dots, M-1\}$,
\begin{equation}
\label{eq:explicit_m_xi}
m_{\xi}(r)= \# \{ (i,j) : 1 \leq i < j \leq n+1 \text{ and } \lambda_i-\lambda_j+j-i =r \} + \# \{ (i,j) : 1 \leq i < j \leq n+1 \text{ and } \lambda_j-\lambda_i+M-j+i =r \},
\end{equation}
where $\lambda_{n+1}$ should be read as $0$.
\end{remark}

\begin{example}
\label{ex:Lepowsky_A2}
Take $n=2$ and $\ell=2$. Then $M=n+\ell+1=5$. In this case, the weak compositions of $2$ into $3$ parts will always have either a part $2$ and two parts $0$, or a  part $0$ and two parts $1$, and hence will never be cyclically periodic. Hence the principal specialisation of the character will always be manifestly positive.

\begin{enumerate}
\item Consider the highest weight $2\Lambda_0$. Then
$\xi=(2,0,0)$. We have $m_{\xi}(1)=2$ with the cyclic intervals $[1,1]$ and $[2,2]$, $m_{\xi}(2)=1$ with the cyclic interval $[1,2]$, $m_{\xi}(3)=1$ with $[0,0]$, and
$m_{\xi}(4)=2$ with $[0,1]$ and $[2,0]$. Therefore
\begin{align}
\mathrm{F}_1(e^{-2\Lambda_0}\operatorname{ch}L(2\Lambda_0))
&=
\frac{(q^3;q^3)_\infty
}{(q^5;q^5)_\infty
(q;q^5)_\infty
(q^2;q^5)_\infty^2
(q^3;q^5)_\infty^2
(q^4;q^5)_\infty
} \\
&=
\frac{(q^3;q^3)_\infty
}{
(q^2;q^5)_\infty
(q^3;q^5)_\infty
(q;q)_\infty
} \\
&=
\frac{1}{
(q^2;q^5)_\infty
(q^3;q^5)_\infty
(q;q^3)_\infty
(q^2;q^3)_\infty
}.
\end{align}
By cyclic symmetry, the same principal specialisation is obtained for
$2\Lambda_1$ and $2\Lambda_2$.

\item Consider the highest weight $\Lambda_0+\Lambda_1$. Then
$\xi=(1,1,0)$ and we have $m_{\xi}(1)=1$ with $[2,2]$, $m_{\xi}(2)=2$ with $[0,0]$ and $[1,1]$, $m_{\xi}(3)=2$ with $[1,2]$ and $[2,0]$, and
$m_{\xi}(4)=1$ with $[0,1]$. Therefore
\begin{align}
\mathrm{F}_1(e^{-(\Lambda_0+\Lambda_1)}\operatorname{ch}L(\Lambda_0+\Lambda_1))
&=
\frac{(q^3;q^3)_\infty
}{(q^5;q^5)_\infty
(q;q^5)_\infty^2
(q^2;q^5)_\infty
(q^3;q^5)_\infty
(q^4;q^5)_\infty^2
} \\
&=
\frac{(q^3;q^3)_\infty
}{
(q;q^5)_\infty
(q^4;q^5)_\infty
(q;q)_\infty
} \\
&=
\frac{1}{
(q;q^5)_\infty
(q^4;q^5)_\infty
(q;q^3)_\infty
(q^2;q^3)_\infty
}.
\end{align}
The same principal specialisation is obtained for
$\Lambda_1+\Lambda_2$ and $\Lambda_2+\Lambda_0$.
\end{enumerate}
These two product formulas will be useful for our running example of $A_2^{(1)}$ at level $2$ throughout the paper.
\end{example}

\begin{example}
\label{ex:Lepowsky_A1}
In $A_1^{(1)}$ at level $\ell$, the irreducible highest weights are of the form $(\ell-j)\Lambda_0+j\Lambda_1$, corresponding to the weak composition $\xi = (\ell -j, j)$. Here $M=\ell +2$. Moreover, if $\ell \neq 2j$, then $m_{(\ell -j, j)}(r)= 1$ for $r=j+1$ and $r=\ell-j+1$  and $0$ otherwise. If $\ell \neq 2j$, then $m_{(\ell -j, j)}(r)= 2$ if $r=j+1$ and $0$ otherwise. This yields

$$\mathrm{F}_1(e^{-((\ell-j)\Lambda_0+j\Lambda_1)}\operatorname{ch}L((\ell-j)\Lambda_0+j\Lambda_1))
=
\frac{(q^{2};q^{2})_{\infty}}{(q^{\ell+2},q^{j+1},q^{\ell-j+1};q^{\ell+2})_{\infty} \prod_{r \in \{1, \dots, \ell+1\} \setminus \{j+1, \ell-j+1\}}(q^r;q^{\ell+2})_{\infty}^{2}}.$$

For $\ell \neq 2j$, this can be rewritten as the manifestly positive expression
$$\mathrm{F}_1(e^{-((\ell-j)\Lambda_0+j\Lambda_1)}\operatorname{ch}L((\ell-j)\Lambda_0+j\Lambda_1))
= \frac{(q^{j+1},q^{\ell-j+1},q^{\ell+2};q^{\ell+2})_\infty}{(q;q^2)_\infty(q;q)_\infty},$$
which is, up to the factor $\frac{1}{(q;q^2)_\infty}$, the classical way to write the product side of the Andrews--Gordon--Bressoud identities \cite{BressoudRR}.

For $\ell = 2j$, we also get an expression but which is not manifestly positive:
$$\mathrm{F}_1(e^{-(\frac{\ell}{2}\Lambda_0+\frac{\ell}{2}\Lambda_1)}\operatorname{ch}L(\frac{\ell}{2}\Lambda_0+\frac{\ell}{2}\Lambda_1))
= \frac{(q^{\frac{\ell}{2}+1};q^{\ell+2})^2_\infty,(q^{\ell+2};q^{\ell+2})_\infty}{(q;q^2)_\infty(q;q)_\infty}.$$
\end{example}

We conclude with a different formulation of the principal specialisation, already stated in \cite{Warnaar23}, which is more explicit but where the positivity of the coefficients, as well as the corresponding congruence conditions, is less visible. For completeness, we also include a short proof.

\begin{theorem}[Warnaar]
Let $n,\ell\geq1$ and $\lambda \in \mathcal{V}_{n,\ell}$. Let 
$$\Lambda= (\ell-\lambda_1)\Lambda_0 +(\lambda_1-\lambda_2) \Lambda_1 + \cdots +
(\lambda_{n-1}-\lambda_n)\Lambda_{n-1}+\lambda_n \Lambda_n.$$
Then
\begin{equation}
\mathrm{F}_1(e^{-\Lambda}\operatorname{ch}L(\Lambda))
=
\frac{(q^{n+1};q^{n+1})_{\infty}(q^M;q^M)^n_{\infty}}{ (q;q)^{n+1}_{\infty}} \prod_{1 \leq i <j \leq n+1} \theta(q^{\lambda_i-\lambda_j+j-i};q^M)_{\infty},
\end{equation}
where $\lambda_{n+1}$ should be read as $0$.
\end{theorem}
\begin{proof}
By \eqref{eq:roots1},
\begin{equation}
\begin{aligned}
D(\Phi) = \prod_{k \geq 1}(1-e^{-k\delta})^n &\prod_{1 \leq i \leq j \leq n} \prod_{k \geq 0}(1-e^{-\alpha_i - \cdots - \alpha_j - k\delta})\\
&\times \prod_{1 \leq i \leq j \leq n} \prod_{k \geq 0}(1-e^{-\alpha_{j+1} - \cdots - \alpha_n - \alpha_0 - \cdots - \alpha_{i-1} - k\delta}).
\end{aligned}
\end{equation}
A change of variable $j=j-1$ and the $(\ell-\lambda_1+1,\lambda_1-\lambda_2+1,\ldots,
\lambda_{n-1}-\lambda_n+1,\lambda_n+1)$-specialisation gives
 \begin{align*}
\mathrm{F}_{(\ell-\lambda_1+1,\lambda_1-\lambda_2+1,\ldots,
\lambda_{n-1}-\lambda_n+1,\lambda_n+1)} \left( D\bigl(\Phi^\vee\bigr)\right) &= (q^{M};q^{M})_\infty^n \prod_{1 \leq i <j \leq n+1} \theta(q^{\lambda_i-\lambda_j+j-i};q^M)_{\infty}.
\end{align*}
Dividing by \eqref{eq:F1(D)} yields the desired formula.
\end{proof}

\section{Perfect crystals}
\label{sec:crystals}
\subsection{Basics}
In this subsection, we first introduce the notion of crystal purely combinatorially.
Then, to keep the length of the exposition reasonable, we do not introduce every definition needed to define perfect crystals rigorously, but instead give some intuition and refer the reader to \cite{HK02}. However this should not be a problem, as the starting point to prove all our results is an explicit combinatorial description of a perfect crystal of type $A_n^{(1)}$ at any level $\ell$ due to Nakayashiki and Yamada (see Section \ref{subsec:Shimo}). Hence, it should be possible to follow all the arguments of this paper with only the definitions given here.

Let $\mathfrak{g}$ be an affine Kac--Moody Lie algebra, and keep the notation from Section \ref{sec:KacMoody}.
A \emph{crystal} is a non-empty set $\B$ together with maps
\begin{align*}
e_i,f_i &: \B \to \B\sqcup\{0\},\\
\varepsilon_i, \varphi_i&: \B \to \Z\sqcup\{-\infty\},\\
\operatorname{wt}&: \B\to P,
\end{align*}
for all $i \in I$, satisfying the conditions:
\begin{enumerate}
\item for all $b,b'\in \B$ and $i\in I$, 
$$e_i(b')=b \text{ if and only if } f_i(b)=b'.$$
Moreover,
\begin{align*}
\operatorname{wt}(b) &=\operatorname{wt}(b')+\alpha_i,\\
\varepsilon_i(b') &= \varepsilon_i(b)+1,\\
\varphi_i(b') &= \varphi_i(b)-1,
\end{align*}
\item for all $b \in \B$, 
$$\varphi_i(b)-\varepsilon_i(b)=\operatorname{wt}(b)(h_i).$$
Moreover if $\varphi_i(b)= - \infty$, then $e_i(b)=f_i(b)=0$.
\end{enumerate}

If in addition for all $b\in \B$ and $i\in I$,
\begin{align}
\varepsilon_i(b)
&=
\max\{n\geq0:e_i^n(b)\neq0\},
&
\varphi_i(b)
&=
\max\{n\geq0:f_i^n(b)\neq0\},
\end{align}
then the crystal $\B$ is said to be \emph{seminormal}. The quantity $\varepsilon_i(b)$ (resp. $\varphi_i(b)$) can be seen as the length of the longest $i$-chain ending (resp. starting) in $b$.

A vertex $b\in \B$ is a \emph{highest-weight vertex} if $e_i(b)=0$ for
every $i\in I$.

A crystal $\B$ can be represented as a \emph{crystal graph}, whose vertices are labelled by the elements of $\B$, and such that for all $b,b' \in \B$, there is an $i$-labelled arrow $b\xrightarrow{i}b'$ if and only if $f_i(b)=b'$. When $b \in \B$ is such that $f_i(b)=0$, one does not draw any $i$-arrow starting from vertex $b$.

Let $\B$ and $\mathcal{C}$ be crystals. Their \emph{tensor product}
$\B\otimes \mathcal{C}\coloneq\{b\otimes c:b\in \B,\ c\in \mathcal{C}\}$ is also a crystal, with
\begin{align}
\operatorname{wt}(b\otimes c)
&\coloneq
\operatorname{wt}(b)+\operatorname{wt}(c),
\\
e_i(b\otimes c)
&\coloneq
\begin{cases}
e_i(b)\otimes c
&\text{if }\varphi_i(b)\geq\varepsilon_i(c),\\
b\otimes e_i(c)
&\text{if }\varphi_i(b)<\varepsilon_i(c),
\end{cases}
\\
f_i(b\otimes c)
&\coloneq
\begin{cases}
f_i(b)\otimes c
&\text{if }\varphi_i(b)>\varepsilon_i(c),\\
b\otimes f_i(c)
&\text{if }\varphi_i(b)\leq\varepsilon_i(c),
\end{cases}
\end{align}
for $b\in \B$, $c\in \mathcal{C}$, and $i\in I$, where a tensor containing $0$ is
read as $0$.
Moreover, if $\B$ and $\mathcal{C}$ are seminormal, then so is $\B\otimes \mathcal{C}$.

Define the set of \emph{classical weights}
\begin{align}
\overline P
&\coloneq
P/\Z\delta,
\end{align}
and let $\operatorname{cl}$ denote the projection from $P$ to $\overline{P}$. For $\Lambda \in P$, write $\operatorname{cl}(\Lambda) =\overline{\Lambda}.$ For example, $\overline{\delta}=0$.

Let
$$\overline P^+
\coloneq  \operatorname{cl}(P^+)=
\left\{
\sum_{i\in I}m_i\overline{\Lambda_i}:m_i\in\Z_{\geq0}
\right\}.$$
be the set of \emph{classical dominant integral weights}.

Since $\delta(c)=0$, evaluation at $c$ is well-defined
on $\overline P$. For $\ell\in\Z_{\geq0}$, let
$$\overline P_\ell^+\coloneq
\{\Lambda\in\overline P^+:\Lambda(c)=\ell\}.$$
We say that a classical dominant integral weight $\Lambda$ has \emph{level} $\ell$ if $\Lambda \in \overline P_\ell^+$.

Let $\mathfrak{g}$ be an affine Kac--Moody Lie algebra, and let $U(\mathfrak{g})$ be
its universal enveloping algebra. For some parameter $q$, one can associate to it the quantum group $U_q(\mathfrak{g})$, which is a Hopf algebra whose structure tends to that of
$U(\mathfrak{g})$ as $q$ tends to $1$.
Very roughly, a crystal basis of an integrable $U_q(\mathfrak{g})$-module $M$ can be seen as a basis at $q=0$. It is of the form $(\mathcal L, \B)$, where $\mathcal{L}$ is a submodule of $M$ and $\B$ is a crystal.
There is also an important subalgebra $U'_q(\mathfrak g)$ of $U_q(\mathfrak g)$ called \emph{quantum affine algebra without the degree operator}.
Crystals defined as above can also be associated with $U_q(\mathfrak g)$ and $U'_q(\mathfrak g)$. We call \emph{affine crystal} a crystal where $P$ is an affine weight lattice (associated to the quantum algebra $U_q(\mathfrak g)$), while the term \emph{classical crystal} denotes a crystal
for which $P$ has been replaced by $\overline{P}$, the classical weight lattice (associated with the quantum algebra $U'_q(\mathfrak g)$.

For a classical crystal $\B$, define
\begin{equation}
\label{eq:epsilonphi}
\varepsilon(b) \coloneq \sum_{i=0}^{n} \varepsilon_i(b) \Lambda_i,
\qquad \text{and} \qquad \varphi(b) \coloneq \sum_{i=0}^{n} \varphi_i(b) \Lambda_i.
\end{equation}

\begin{definition}
\label{def:perfectcrystal}
For a positive integer $\ell$, a finite
classical crystal $\B$ is said to be a \emph{perfect crystal of
level $\ell$} if
\begin{enumerate}
\item  there is a finite-dimensional $U'_q(\mathfrak g)$-module
with a crystal basis whose crystal graph is isomorphic to $\B$;
\item  $\B \otimes \B$  is connected;
\item There exists $\widetilde{\Lambda}\in\overline P$ such that
\begin{align}
\{\overline{\operatorname{wt}}(b):b\in\B\}
&\subseteq
\widetilde{\Lambda} + \frac{1}{a_0}
\sum_{i\in I\setminus\{0\}}
\Z_{\leq0}\overline{\alpha_i},
&
\left|
\{b\in\B:\overline{\operatorname{wt}}(b)=\widetilde{\Lambda}\}
\right|
&=1.
\end{align}
\item For every $b\in\B$, one has $\varepsilon(b)(c)\geq\ell$.
\item for each $\Lambda \in \overline P_\ell^+$, there exist unique
vertices $b^\Lambda$ and $b_\Lambda$  in $\B$ such that
$\varepsilon(b^\Lambda) = \Lambda$ and $\varphi(b_\Lambda) = \Lambda$.
\end{enumerate}
\end{definition}

\begin{definition}\label{def:energy}
An \emph{energy function} on $\B$ is a map $H : \B  \otimes \B  \rightarrow \mathbb{Z}$ such that for all $i \in I$ and all $b_1, b_2 \in \B$ such that $f_i(b_1 \otimes b_2) \neq 0$,
\begin{align*}
H\left(f_i(b_1 \otimes b_2)\right) &=
\begin{cases}
H(b_1 \otimes b_2) & \text{if } i \neq 0, \\
H(b_1 \otimes b_2) - 1 & \text{if } i = 0 \text{ and } \varphi_0(b_1) > \varepsilon_0(b_2), \\
H(b_1 \otimes b_2) + 1 & \text{if } i = 0 \text{ and } \varphi_0(b_1) \leq \varepsilon_0(b_2).
\end{cases}
\end{align*}
Given a total order on $\B $, the square matrix $H$ with rows and columns indexed by $\B $ whose $(v_1,v_2)$-th entry (i.e. the entry in row $v_1$ and column $v_2$) is $H(v_2 \otimes v_1)$ is called the \emph{energy matrix} of $\B $. The unique energy matrix of $\B $ whose smallest entry is $0$ is called the \emph{normalised energy matrix} of $\B $.
\end{definition}

For $\Lambda \in \overline P^+_\ell$, the \emph{ground state path} of weight $\Lambda$ is the infinite sequence  $g_\Lambda = (g_0,g_1, g_2, \dots)$ of vertices of $\mathcal{B}$
such that 
$$g_0 := b_{\Lambda} = \varphi^{-1}(\Lambda),$$
and for all $k \geq 0$
 \begin{equation}\label{eq:ground}
  g_{k+1} = \varphi^{-1}(\varepsilon(g_k)).
\end{equation}

The maps $\Lambda \mapsto \varepsilon(b_\Lambda)$ and $\Lambda\mapsto \varphi(b^\Lambda)$ are two permutations of $\overline P_\ell^+$. Therefore, the ground state path is periodic. Let $t$ be its period, that is, the smallest positive integer such that
$g_{n+t}=g_n$ for every $n\geq0$. The finite sequence $(g_0,\ldots,g_{t-1})$ is
called the \emph{ground} of weight $\Lambda$.

A \emph{$\Lambda$-path} is a sequence $(p_n)_{n\geq 0}$ of vertices of $\B$ such that $p_n=g_n$ for $n$ large enough. Let $\mathcal{P}(\Lambda)$ denote the set of $\Lambda$-paths. The tensor product rule endows the set $\mathcal{P}(\Lambda)$ with a crystal structure, which led Kang--Kashiwara--Misra--Miwa--Nakashima--Nakayashiki to the following character formula.

\begin{theorem}[\text{(\textit{KMN})}$^2$\textit{-character formula, \cite{KMN2a}}]\label{thm:KMN2}
Let $\Lambda \in \overline P^+_\ell$
 and $p=(p_0, p_1, \dots) \in\mathcal{P}(\Lambda)$. Then
\begin{align}
\mathrm{ch}\,L(\Lambda) 
&= \sum_{p \in \mathcal{P}(\Lambda)} e^{\mathrm{wt}(p)},
\end{align}
where
\begin{align}
\mathrm{wt}(p) = \Lambda + \sum_{k=0}^{\infty} \left(\overline{\mathrm{wt}}p_k - \overline{\mathrm{wt}}g_k \right) - \frac{\delta}{a_0} \sum_{k=0}^{\infty} (k+1) \left( H(p_{k+1} \otimes p_k) - H(g_{k+1} \otimes g_k) \right),
\end{align}
where $\overline{P}$ is embedded in $P$ by taking the coefficient of $\alpha_0$ to be $0$.
\end{theorem}

\begin{remark}
From Lemma \ref{lem:La_alpha}, $\alpha_0$ is the only simple root with a non-zero coefficient of $\delta$ when expanded in the basis $\{\Lambda_0, \dots, \Lambda_n, \delta\}$ of $P$. Thus taking the embedding of $\overline{P}$ in $P$ such that the coefficient of $\alpha_0$ is $0$ is the same as the embedding of $\overline{P}$ in $P$ such that the coefficient of $\delta$ is $0$.
\end{remark}

\subsection{Explicit description of perfect crystals in type $A_n^{(1)}$ at level $\ell$ and their energy}
\label{subsec:Shimo}

\subsubsection{The tableau model}

Kashiwara--Nakashima~\cite[Theorem~3.4.2]{KN94} constructed crystals of type $A_n$ associated to each irreducible highest-weight module.
Building on this work, Kang--Kashiwara--Misra--Miwa--Nakashima--Nakayashiki~\cite[Proposition~1.2.1, Theorem~1.2.2]{KMN92} defined perfect crystals of level $\ell$ and type $A_n^{(1)}$ for all $n\geq2$ and $\ell\geq1$, depending on another parameter $k \in \{1, \dots, n\}$, which reduces to the Kashiwara--Nakashima crystal associated to $\ell\Lambda_k$ when deleting the $0$ arrows. For $k=1$, Nakayashiki--Yamada~\cite[Section~2.4]{NY97} described this crystal explicitly in terms of semi-standard Young tableaux. 

If $\mu$ is a partition, a \emph{semi-standard Young tableau} (SSYT for short) of shape $\mu$ is a filling of the boxes of the Young diagram of $\mu$ with positive integers such that rows are weakly increasing from left to right and columns are strictly increasing from top to bottom. Let $\mathrm{SSYT}_{n,\ell}$ be the set of SSYT of shape $(\ell)$ with entries in $\{1,\ldots,n+1\}$. Explicitly,
\begin{align}
\mathrm{SSYT}_{n,\ell}
=
\left\{
(i_1,\ldots,i_\ell)\in\{1,\ldots,n+1\}^{\ell}
:
i_1\leq\cdots\leq i_\ell
\right\}.
\end{align}
For example, $\mathrm{SSYT}_{2,2}
=
\{(1,1),(1,2),(1,3),(2,2),(2,3),(3,3)\}$.

\begin{theorem}[{Nakayashiki--Yamada~\cite{NY97}}]
\label{thm:NY1}
For $n,\ell\geq1$, a perfect crystal $\mathcal{B}_{n,\ell}^T$ of level $\ell$ in type $A_{n}^{(1)}$ is given by the vertex set $\mathrm{SSYT}_{n,\ell}$ and the following operators:
\begin{enumerate}
\item For all $i\in\{1,\ldots,n\}$, the operator $f_i$ changes the rightmost $i$ to $i+1$, and $e_i$ changes the leftmost $i+1$ to $i$. If $v \in \mathrm{SSYT}_{n,\ell}$ does not have any entry $i$ (resp. $i+1$), then $f_i(v)=0$ (resp. $e_i(v)=0$).
\item The operator $f_0$ deletes an $n+1$ at the end and adds a $1$ at the front, while $e_0$ deletes a $1$ at the front and adds an $n+1$ at the end.
\item The operators $\varepsilon_i(b)$ (resp. $\varphi_i(b)$) can be seen as the length of the longest $i$-chain ending (resp. starting) in $b$.
\item For all $v \in \mathrm{SSYT}_{n,\ell}$, $\overline{{\rm wt}}(v)= \operatorname{cl} ( \varphi(v) - \varepsilon(v))$.
\end{enumerate}
\end{theorem}

We will refer to this crystal as the \emph{tableau model}, and we will soon define an equivalent formulation of the same crystal called the \emph{partition model}.

\begin{example}\label{ex:runningexample1}
The crystal $\B_{2,2}^T$ is shown in
Figure~\ref{fig:graph_B22_tableau}. The $0$-arrows are drawn in green,
the $1$-arrows in blue, and the $2$-arrows in red.

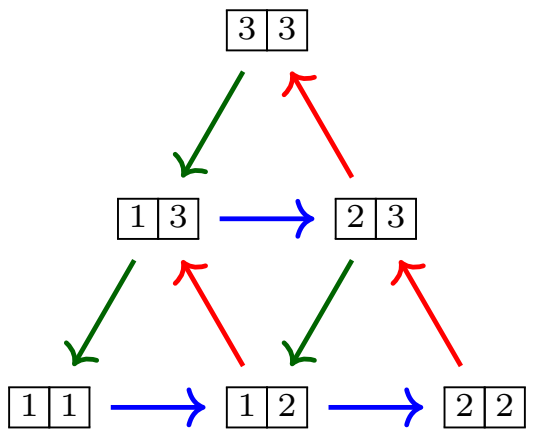
\begin{figure}[ht]
  \centering
  \begin{tikzpicture}[scale=1.2, every node/.style={font=\small}]
    \def\s{1.2}
    \def\h{0.866*\s}

    \node (a) at (0*\s,0)    {\scalebox{0.9}{$\begin{ytableau}1 & 1\end{ytableau}$}};
    \node (b) at (1*\s,0)    {\scalebox{0.9}{$\begin{ytableau}1 & 2\end{ytableau}$}};
    \node (d) at (2*\s,0)    {\scalebox{0.9}{$\begin{ytableau}2 & 2\end{ytableau}$}};
    \node (c) at (0.5*\s,\h) {\scalebox{0.9}{$\begin{ytableau}1 & 3\end{ytableau}$}};
    \node (e) at (1.5*\s,\h) {\scalebox{0.9}{$\begin{ytableau}2 & 3\end{ytableau}$}};
    \node (f) at (1*\s,2*\h) {\scalebox{0.9}{$\begin{ytableau}3 & 3\end{ytableau}$}};

    \draw[->, line width=0.9pt, blue] (a) -- (b);
    \draw[->, line width=0.9pt, blue] (b) -- (d);
    \draw[->, line width=0.9pt, blue] (c) -- (e);

    \draw[->, line width=0.9pt, darkgreen] (c) -- (a);
    \draw[->, line width=0.9pt, darkgreen] (f) -- (c);
    \draw[->, line width=0.9pt, darkgreen] (e) -- (b);

    \draw[->, line width=0.9pt, red] (b) -- (c);
    \draw[->, line width=0.9pt, red] (d) -- (e);
    \draw[->, line width=0.9pt, red] (e) -- (f);
  \end{tikzpicture}
  \caption{The crystal graph of $\B_{2,2}^T$}
  \label{fig:graph_B22_tableau}
\end{figure}

For future reference, we compute the grounds associated to all the dominant integral weights in
\begin{align}
\overline{P}_2^+
=
\{2\Lambda_0,\ 2\Lambda_1,\ 2\Lambda_2,\ \Lambda_0+\Lambda_1,\ 
\Lambda_0+\Lambda_2,\ \Lambda_1+\Lambda_2\}.
\end{align}

The vertices are abbreviated by $a=11$, $b=12$, $c=13$, $d=22$, $e=23$, and $f=33$.

From the crystal graph, we obtain the following.
\begin{align}
&
\begin{array}{c|c|c}
v & \varepsilon(v) & \varphi(v)\\
\hline
a & 2\Lambda_0 & 2\Lambda_1\\
b & \Lambda_0+\Lambda_1 & \Lambda_1+\Lambda_2\\
c & \Lambda_0+\Lambda_2 & \Lambda_0+\Lambda_1\\
d & 2\Lambda_1 & 2\Lambda_2\\
e & \Lambda_1+\Lambda_2 & \Lambda_0+\Lambda_2\\
f & 2\Lambda_2 & 2\Lambda_0
\end{array}
\end{align}

Let us start by computing the ground state path $(g_0,g_1, \dots)$ of weight $2 \Lambda_0$.
Since $\varphi(f)=2\Lambda_0$, we have $g_0=f$. Moreover,
$\varepsilon(f)=2\Lambda_2=\varphi(d)$,
$\varepsilon(d)=2\Lambda_1=\varphi(a)$, and
$\varepsilon(a)=2\Lambda_0=\varphi(f)$. Thus
$(f,d,a,f,d,a,\ldots)$ is the ground state path of weight $2\Lambda_0$.

Similarly, one can compute the grounds associated to the six level-$2$ weights.
\begin{align}
\label{eq:tabgrounds22}
\begin{array}{c|c}
\text{weight } \Lambda &  \text{ground } (g_0,g_1,g_2)\\
\hline
2\Lambda_0 & (f,d,a)\\
2\Lambda_1 & (a,f,d)\\
2\Lambda_2 & (d,a,f)\\
\Lambda_0+\Lambda_1 & (c,e,b)\\
\Lambda_0+\Lambda_2 & (e,b,c)\\
\Lambda_1+\Lambda_2 & (b,c,e)
\end{array}
\end{align}
\end{example}

\begin{example}\label{ex:runningexample2}
For $n=1$ and $\ell\geq1$, we abbreviate the SSYT with $\ell-j$ entries $1$ followed by $j$ entries $2$ by $1^{\ell-j}2^{j}$, for $0\leq j\leq\ell$. The crystal graph of $\B_{1,\ell}^T$ is shown in Figure~\ref{fig:graph_B1l_tableau}. The $0$-arrows are drawn in green and the $1$-arrows in blue.
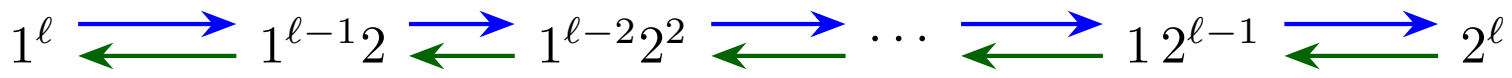
\begin{figure}[h]
  \centering
  \begin{tikzpicture}[scale=1.2, every node/.style={font=\small,inner sep=2pt}, >=Stealth]
    \def\s{1.6}
    \tikzset{arrow style/.style={->,shorten <=2pt,shorten >=2pt,line width=0.8pt}}

    \node (v0) at (0*\s,0) {$1^{\ell}$};
    \node (v1) at (1*\s,0) {$1^{\ell-1}2$};
    \node (v2) at (2*\s,0) {$1^{\ell-2}2^{2}$};
    \node (dots) at (3*\s,0) {$\cdots$};
    \node (vl1) at (4*\s,0) {$1\,2^{\ell-1}$};
    \node (vl) at (5*\s,0) {$2^{\ell}$};

    \foreach \a/\b in {v0/v1,v1/v2,v2/dots,dots/vl1,vl1/vl}{
      \draw[arrow style,blue,transform canvas={yshift=3pt}] (\a) -- (\b);
      \draw[arrow style,darkgreen,transform canvas={yshift=-3pt}] (\b) -- (\a);
    }
  \end{tikzpicture}
  \caption{The crystal graph of $\B_{1,\ell}^T$}
  \label{fig:graph_B1l_tableau}
\end{figure}

From the crystal graph, we get
\begin{align}
\varepsilon(1^{\ell-j}2^{j})=(\ell-j)\Lambda_0+j\Lambda_1,
\qquad
\varphi(1^{\ell-j}2^{j})=j\Lambda_0+(\ell-j)\Lambda_1
\qquad(0\leq j\leq\ell).
\end{align}

We compute the grounds associated to all the dominant integral weights in
\begin{align}
\overline{P}_{\ell}^+
=
\{(\ell-j)\Lambda_0+j\Lambda_1 : 0\leq j\leq\ell\}.
\end{align}
Let $\Lambda=(\ell-j)\Lambda_0+j\Lambda_1$ and compute the ground state path $(g_0, g_1, \dots)$ of weight $\Lambda$. Since $\varphi(1^{j}2^{\ell-j})=\Lambda$, we have $g_0=1^{j}2^{\ell-j}$. Moreover, $\varepsilon(1^{j}2^{\ell-j})=j\Lambda_0+(\ell-j)\Lambda_1=\varphi(1^{\ell-j}2^{j})$ and $\varepsilon(1^{\ell-j}2^{j})=\Lambda=\varphi(1^{j}2^{\ell-j})$. Thus $(1^{j}2^{\ell-j},1^{\ell-j}2^{j},1^{j}2^{\ell-j},1^{\ell-j}2^{j},\ldots)$ is the ground state path of weight $\Lambda$. Its period is $t=2$ if $\ell\neq2j$, and $t=1$ if $\ell=2j$.
\end{example}

We now describe the energy of the perfect crystal $\B_{n,\ell}^T$.
Let $S=(s_1\leq\cdots\leq s_\ell)$ and
$T=(t_1\leq\cdots\leq t_\ell)$ be one-row semistandard Young tableaux
of the same length $\ell$. For $0\leq k\leq\ell$, place the first $k$
cells of $S$ above the last $k$ cells of $T$. The overlap is
\emph{admissible} if every column is strictly increasing, that is,
$s_i<t_{\ell-k+i}$ for all $i\in\{1,\ldots,k\}$. The \emph{cocharge}
of $(S,T)$ is the largest integer $k$ such that an overlap of $k$ is admissible, i.e.
\begin{align}
\operatorname{cc}(S,T)
\coloneq
\max\bigl\{
0\leq k\leq\ell:
s_i<t_{\ell-k+i}
\text{ for all }i\in\{1,\ldots,k\}
\bigr\}.
\end{align}

Nakayashiki--Yamada~\cite[Rule~3.11, Proposition~3.18]{NY97} gave a combinatorial description of the energy function of $\B_{n,\ell}^T$. Shimozono~\cite[Theorem~23]{Sh02} generalised this result. The following explicit formulation in terms of cocharge was given in Shimozono~\cite[Subsection~5.5]{Shi05}.

\begin{theorem}[Nakayashiki--Yamada~\cite{NY97}, Shimozono~\cite{Shi05}]
\label{thm:cocharge_energy}
The normalised energy function of $\B_{n,\ell}^T$ is given by
\begin{align}
H(S\otimes T)
=
\ell-\operatorname{cc}(S,T).
\end{align}
\end{theorem}

Thus, by Definition~\ref{def:energy}, the normalised energy matrix of $\B_{n,\ell}^T$ is
\begin{align}
H
=
\bigl(\ell-\operatorname{cc}(T,S)\bigr)_
{S,T\in\mathrm{SSYT}_{n,\ell}}.
\end{align}

\begin{example}\label{ex:runningexample1_energy}
We continue Example~\ref{ex:runningexample1}. The tensor product
$\B_{2,2}^T\otimes\B_{2,2}^T$ is drawn in Figure~\ref{fig:graph_B22_tensor}.

\begin{figure}[ht]
\centering
{%
\ytableausetup{boxsize=0.8em, smalltableaux}
\begin{tikzpicture}[
  x=2.45cm,
  y=2cm,
  >=Stealth,
  line join=round,
  every node/.style={inner sep=1pt,font=\scriptsize,fill=white}
]
\path[use as bounding box] (-0.9,-0.75) rectangle (5.9,5.75);
\pgfdeclarelayer{background}
\pgfsetlayers{background,main}
\tikzset{arrow style/.style={->,shorten <=2pt,shorten >=2pt,line width=0.7pt}}

\node (N11x11) at (0,5) {$\begin{ytableau}1&1\end{ytableau}\otimes\begin{ytableau}1&1\end{ytableau}$};
\node (N12x11) at (1,5) {$\begin{ytableau}1&2\end{ytableau}\otimes\begin{ytableau}1&1\end{ytableau}$};
\node (N13x11) at (2,5) {$\begin{ytableau}1&3\end{ytableau}\otimes\begin{ytableau}1&1\end{ytableau}$};
\node (N22x11) at (3,5) {$\begin{ytableau}2&2\end{ytableau}\otimes\begin{ytableau}1&1\end{ytableau}$};
\node (N23x11) at (4,5) {$\begin{ytableau}2&3\end{ytableau}\otimes\begin{ytableau}1&1\end{ytableau}$};
\node (N33x11) at (5,5) {$\begin{ytableau}3&3\end{ytableau}\otimes\begin{ytableau}1&1\end{ytableau}$};
\node (N11x12) at (0,4) {$\begin{ytableau}1&1\end{ytableau}\otimes\begin{ytableau}1&2\end{ytableau}$};
\node (N12x12) at (1,4) {$\begin{ytableau}1&2\end{ytableau}\otimes\begin{ytableau}1&2\end{ytableau}$};
\node (N13x12) at (2,4) {$\begin{ytableau}1&3\end{ytableau}\otimes\begin{ytableau}1&2\end{ytableau}$};
\node (N22x12) at (3,4) {$\begin{ytableau}2&2\end{ytableau}\otimes\begin{ytableau}1&2\end{ytableau}$};
\node (N23x12) at (4,4) {$\begin{ytableau}2&3\end{ytableau}\otimes\begin{ytableau}1&2\end{ytableau}$};
\node (N33x12) at (5,4) {$\begin{ytableau}3&3\end{ytableau}\otimes\begin{ytableau}1&2\end{ytableau}$};
\node (N11x13) at (0,3) {$\begin{ytableau}1&1\end{ytableau}\otimes\begin{ytableau}1&3\end{ytableau}$};
\node (N12x13) at (1,3) {$\begin{ytableau}1&2\end{ytableau}\otimes\begin{ytableau}1&3\end{ytableau}$};
\node (N13x13) at (2,3) {$\begin{ytableau}1&3\end{ytableau}\otimes\begin{ytableau}1&3\end{ytableau}$};
\node (N22x13) at (3,3) {$\begin{ytableau}2&2\end{ytableau}\otimes\begin{ytableau}1&3\end{ytableau}$};
\node (N23x13) at (4,3) {$\begin{ytableau}2&3\end{ytableau}\otimes\begin{ytableau}1&3\end{ytableau}$};
\node (N33x13) at (5,3) {$\begin{ytableau}3&3\end{ytableau}\otimes\begin{ytableau}1&3\end{ytableau}$};
\node (N11x22) at (0,2) {$\begin{ytableau}1&1\end{ytableau}\otimes\begin{ytableau}2&2\end{ytableau}$};
\node (N12x22) at (1,2) {$\begin{ytableau}1&2\end{ytableau}\otimes\begin{ytableau}2&2\end{ytableau}$};
\node (N13x22) at (2,2) {$\begin{ytableau}1&3\end{ytableau}\otimes\begin{ytableau}2&2\end{ytableau}$};
\node (N22x22) at (3,2) {$\begin{ytableau}2&2\end{ytableau}\otimes\begin{ytableau}2&2\end{ytableau}$};
\node (N23x22) at (4,2) {$\begin{ytableau}2&3\end{ytableau}\otimes\begin{ytableau}2&2\end{ytableau}$};
\node (N33x22) at (5,2) {$\begin{ytableau}3&3\end{ytableau}\otimes\begin{ytableau}2&2\end{ytableau}$};
\node (N11x23) at (0,1) {$\begin{ytableau}1&1\end{ytableau}\otimes\begin{ytableau}2&3\end{ytableau}$};
\node (N12x23) at (1,1) {$\begin{ytableau}1&2\end{ytableau}\otimes\begin{ytableau}2&3\end{ytableau}$};
\node (N13x23) at (2,1) {$\begin{ytableau}1&3\end{ytableau}\otimes\begin{ytableau}2&3\end{ytableau}$};
\node (N22x23) at (3,1) {$\begin{ytableau}2&2\end{ytableau}\otimes\begin{ytableau}2&3\end{ytableau}$};
\node (N23x23) at (4,1) {$\begin{ytableau}2&3\end{ytableau}\otimes\begin{ytableau}2&3\end{ytableau}$};
\node (N33x23) at (5,1) {$\begin{ytableau}3&3\end{ytableau}\otimes\begin{ytableau}2&3\end{ytableau}$};
\node (N11x33) at (0,0) {$\begin{ytableau}1&1\end{ytableau}\otimes\begin{ytableau}3&3\end{ytableau}$};
\node (N12x33) at (1,0) {$\begin{ytableau}1&2\end{ytableau}\otimes\begin{ytableau}3&3\end{ytableau}$};
\node (N13x33) at (2,0) {$\begin{ytableau}1&3\end{ytableau}\otimes\begin{ytableau}3&3\end{ytableau}$};
\node (N22x33) at (3,0) {$\begin{ytableau}2&2\end{ytableau}\otimes\begin{ytableau}3&3\end{ytableau}$};
\node (N23x33) at (4,0) {$\begin{ytableau}2&3\end{ytableau}\otimes\begin{ytableau}3&3\end{ytableau}$};
\node (N33x33) at (5,0) {$\begin{ytableau}3&3\end{ytableau}\otimes\begin{ytableau}3&3\end{ytableau}$};

\begin{pgfonlayer}{background}
\draw[arrow style,blue] (N11x11) -- (N12x11);
\draw[arrow style,red] (N12x11) -- (N13x11);
\draw[arrow style,blue] (N12x11) to[out=16,in=164,looseness=1.15] (N22x11);
\draw[arrow style,blue] (N13x11) to[out=-16,in=196,looseness=1.15] (N23x11);
\draw[arrow style,red] (N22x11) -- (N23x11);
\draw[arrow style,red] (N23x11) -- (N33x11);
\draw[arrow style,blue] (N11x12) -- (N12x12);
\draw[arrow style,red] (N12x12) -- (N13x12);
\draw[arrow style,red] (N22x12) -- (N23x12);
\draw[arrow style,red] (N23x12) -- (N33x12);
\draw[arrow style,darkgreen] (N33x12) to[out=168,in=12,looseness=1.15] (N13x12);
\draw[arrow style,blue] (N11x13) -- (N12x13);
\draw[arrow style,blue] (N12x13) to[out=16,in=164,looseness=1.15] (N22x13);
\draw[arrow style,blue] (N13x13) to[out=28,in=152,looseness=1.15] (N23x13);
\draw[arrow style,red] (N22x13) -- (N23x13);
\draw[arrow style,darkgreen] (N33x13) to[out=192,in=-12,looseness=1.15] (N13x13);
\draw[arrow style,red] (N12x22) -- (N13x22);
\draw[arrow style,darkgreen] (N13x22) to[out=164,in=16,looseness=1.15] (N11x22);
\draw[arrow style,red] (N22x22) -- (N23x22);
\draw[arrow style,darkgreen] (N23x22) to[out=192,in=-12,looseness=1.15] (N12x22);
\draw[arrow style,red] (N23x22) -- (N33x22);
\draw[arrow style,darkgreen] (N33x22) to[out=168,in=12,looseness=1.15] (N13x22);
\draw[arrow style,blue] (N11x23) -- (N12x23);
\draw[arrow style,darkgreen] (N13x23) to[out=164,in=16,looseness=1.15] (N11x23);
\draw[arrow style,red] (N22x23) -- (N23x23);
\draw[arrow style,darkgreen] (N23x23) to[out=192,in=-12,looseness=1.15] (N12x23);
\draw[arrow style,darkgreen] (N33x23) to[out=168,in=12,looseness=1.15] (N13x23);
\draw[arrow style,blue] (N11x33) -- (N12x33);
\draw[arrow style,blue] (N12x33) to[out=28,in=152,looseness=1.15] (N22x33);
\draw[arrow style,darkgreen] (N13x33) to[out=164,in=16,looseness=1.15] (N11x33);
\draw[arrow style,blue] (N13x33) to[out=28,in=152,looseness=1.15] (N23x33);
\draw[arrow style,darkgreen] (N23x33) to[out=192,in=-12,looseness=1.15] (N12x33);
\draw[arrow style,darkgreen] (N33x33) to[out=192,in=-12,looseness=1.15] (N13x33);

\draw[arrow style,red] (N11x12) -- (N11x13);
\draw[arrow style,darkgreen] (N11x13) to[out=70,in=-70,looseness=1.15] (N11x11);
\draw[arrow style,red] (N11x22) -- (N11x23);
\draw[arrow style,darkgreen] (N11x23) to[out=106,in=-106,looseness=1.15] (N11x12);
\draw[arrow style,red] (N11x23) -- (N11x33);
\draw[arrow style,darkgreen] (N11x33) to[out=74,in=-74,looseness=1.15] (N11x13);
\draw[arrow style,blue] (N12x12) to[out=-56,in=56,looseness=1.15] (N12x22);
\draw[arrow style,darkgreen] (N12x13) to[out=70,in=-70,looseness=1.15] (N12x11);
\draw[arrow style,darkgreen] (N12x23) to[out=106,in=-106,looseness=1.15] (N12x12);
\draw[arrow style,red] (N12x23) -- (N12x33);
\draw[arrow style,darkgreen] (N12x33) to[out=60,in=-60,looseness=1.15] (N12x13);
\draw[arrow style,red] (N13x12) -- (N13x13);
\draw[arrow style,blue] (N13x12) to[out=-70,in=70,looseness=1.15] (N13x22);
\draw[arrow style,darkgreen] (N13x13) to[out=110,in=-110,looseness=1.15] (N13x11);
\draw[arrow style,red] (N13x22) -- (N13x23);
\draw[arrow style,red] (N13x23) -- (N13x33);
\draw[arrow style,blue] (N22x11) -- (N22x12);
\draw[arrow style,blue] (N22x12) to[out=-56,in=56,looseness=1.15] (N22x22);
\draw[arrow style,darkgreen] (N22x13) to[out=70,in=-70,looseness=1.15] (N22x11);
\draw[arrow style,blue] (N22x13) to[out=-56,in=56,looseness=1.15] (N22x23);
\draw[arrow style,darkgreen] (N22x23) to[out=106,in=-106,looseness=1.15] (N22x12);
\draw[arrow style,darkgreen] (N22x33) to[out=120,in=-120,looseness=1.15] (N22x13);
\draw[arrow style,blue] (N23x11) -- (N23x12);
\draw[arrow style,blue] (N23x12) to[out=-70,in=70,looseness=1.15] (N23x22);
\draw[arrow style,darkgreen] (N23x13) to[out=110,in=-110,looseness=1.15] (N23x11);
\draw[arrow style,blue] (N23x13) to[out=-110,in=110,looseness=1.15] (N23x23);
\draw[arrow style,red] (N23x23) -- (N23x33);
\draw[arrow style,blue] (N33x11) -- (N33x12);
\draw[arrow style,red] (N33x12) -- (N33x13);
\draw[arrow style,blue] (N33x12) to[out=-70,in=70,looseness=1.15] (N33x22);
\draw[arrow style,blue] (N33x13) to[out=-110,in=110,looseness=1.15] (N33x23);
\draw[arrow style,red] (N33x22) -- (N33x23);
\draw[arrow style,red] (N33x23) -- (N33x33);
\end{pgfonlayer}
\end{tikzpicture}%
}
\caption{The crystal graph of $\B_{2,2}^T\otimes\B_{2,2}^T$.}
\label{fig:graph_B22_tensor}
\end{figure}
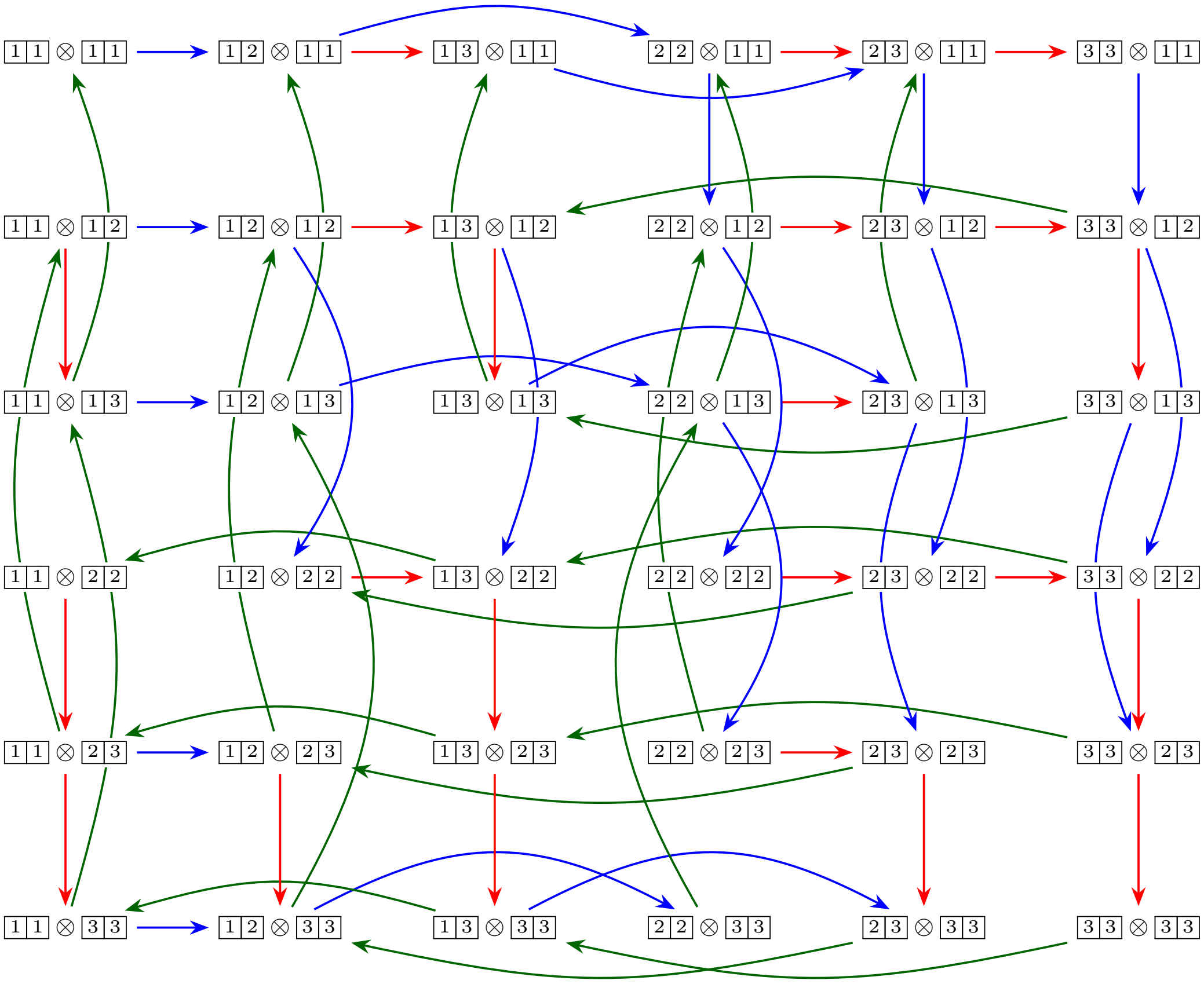

In Figure~\ref{fig:cocharge_comp_example}, we show the computation of
$\operatorname{cc}(S,T)$ for $S,T\in\mathrm{SSYT}_{2,2}$.
\begin{figure}[h]
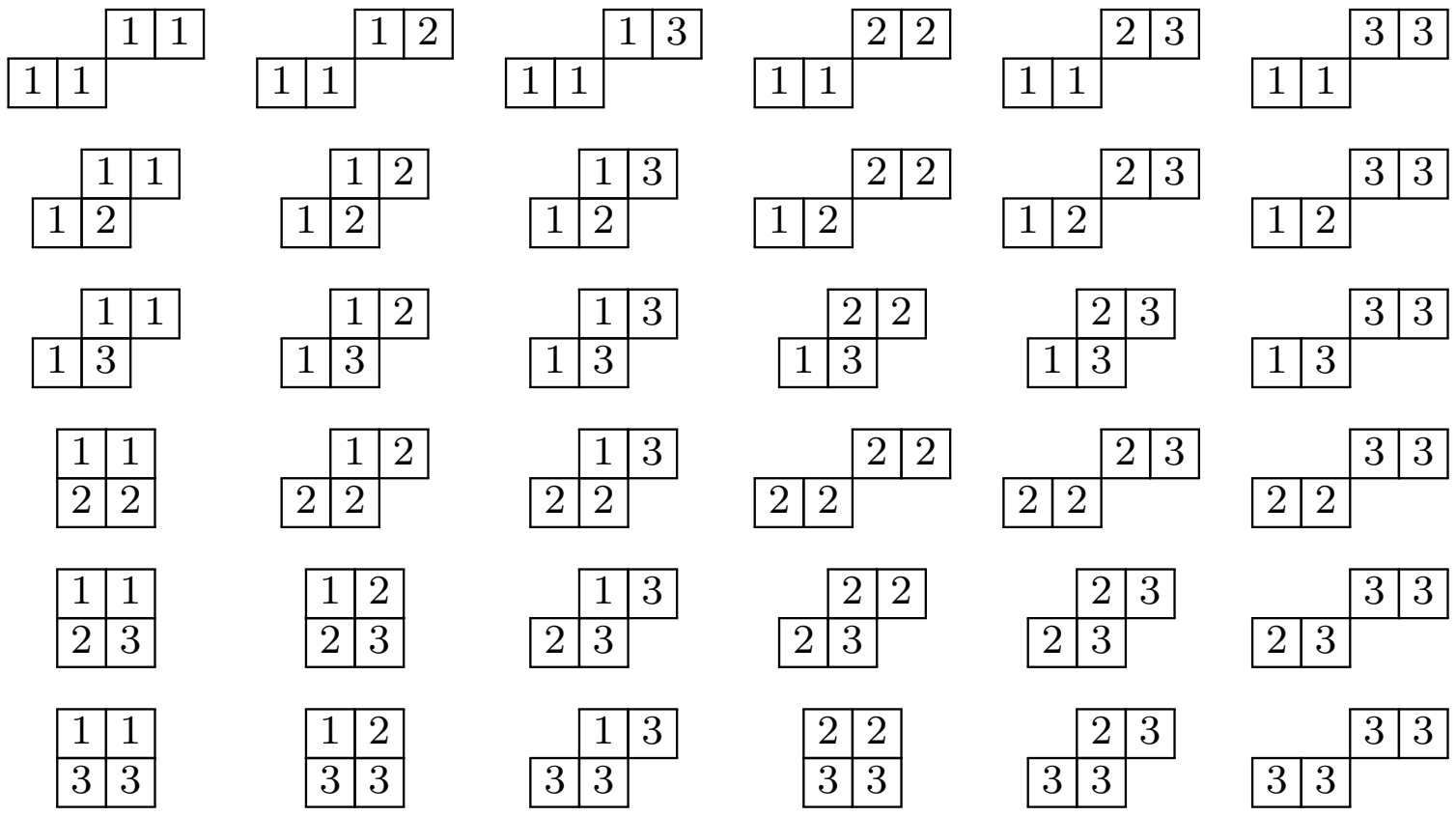

\centering
\ytableausetup{boxsize=1.15em, smalltableaux}
\begin{tabular}{cccccc}
\begin{ytableau}\none&\none&1&1\\ 1&1\end{ytableau} &
\begin{ytableau}\none&\none&1&2\\ 1&1\end{ytableau} &
\begin{ytableau}\none&\none&1&3\\ 1&1\end{ytableau} &
\begin{ytableau}\none&\none&2&2\\ 1&1\end{ytableau} &
\begin{ytableau}\none&\none&2&3\\ 1&1\end{ytableau} &
\begin{ytableau}\none&\none&3&3\\ 1&1\end{ytableau} \\[1.0em]

\begin{ytableau}\none&1&1\\ 1&2\end{ytableau} &
\begin{ytableau}\none&1&2\\ 1&2\end{ytableau} &
\begin{ytableau}\none&1&3\\ 1&2\end{ytableau} &
\begin{ytableau}\none&\none&2&2\\ 1&2\end{ytableau} &
\begin{ytableau}\none&\none&2&3\\ 1&2\end{ytableau} &
\begin{ytableau}\none&\none&3&3\\ 1&2\end{ytableau} \\[1.0em]

\begin{ytableau}\none&1&1\\ 1&3\end{ytableau} &
\begin{ytableau}\none&1&2\\ 1&3\end{ytableau} &
\begin{ytableau}\none&1&3\\ 1&3\end{ytableau} &
\begin{ytableau}\none&2&2\\ 1&3\end{ytableau} &
\begin{ytableau}\none&2&3\\ 1&3\end{ytableau} &
\begin{ytableau}\none&\none&3&3\\ 1&3\end{ytableau} \\[1.0em]

\begin{ytableau}1&1\\ 2&2\end{ytableau} &
\begin{ytableau}\none&1&2\\ 2&2\end{ytableau} &
\begin{ytableau}\none&1&3\\ 2&2\end{ytableau} &
\begin{ytableau}\none&\none&2&2\\ 2&2\end{ytableau} &
\begin{ytableau}\none&\none&2&3\\ 2&2\end{ytableau} &
\begin{ytableau}\none&\none&3&3\\ 2&2\end{ytableau} \\[1.0em]

\begin{ytableau}1&1\\ 2&3\end{ytableau} &
\begin{ytableau}1&2\\ 2&3\end{ytableau} &
\begin{ytableau}\none&1&3\\ 2&3\end{ytableau} &
\begin{ytableau}\none&2&2\\ 2&3\end{ytableau} &
\begin{ytableau}\none&2&3\\ 2&3\end{ytableau} &
\begin{ytableau}\none&\none&3&3\\ 2&3\end{ytableau} \\[1.0em]

\begin{ytableau}1&1\\ 3&3\end{ytableau} &
\begin{ytableau}1&2\\ 3&3\end{ytableau} &
\begin{ytableau}\none&1&3\\ 3&3\end{ytableau} &
\begin{ytableau}2&2\\ 3&3\end{ytableau} &
\begin{ytableau}\none&2&3\\ 3&3\end{ytableau} &
\begin{ytableau}\none&\none&3&3\\ 3&3\end{ytableau}
\end{tabular}
\caption{Computation of $\operatorname{cc}(S,T)$ for $S,T\in\mathrm{SSYT}_{2,2}$}
\label{fig:cocharge_comp_example}
\end{figure}

Thus, the normalised energy matrix of $\B_{2,2}^T$ is
\begin{align}
H\,=\,\,\scalebox{0.95}{$
\renewcommand{\arraystretch}{1.15}
\setlength{\tabcolsep}{6.5pt}
\begin{array}{@{}c|cccccc@{}}
 & \scalebox{1}{$\begin{ytableau}1&1\end{ytableau}$} & \scalebox{1}{$\begin{ytableau}1&2\end{ytableau}$} & \scalebox{1}{$\begin{ytableau}1&3\end{ytableau}$} & \scalebox{1}{$\begin{ytableau}2&2\end{ytableau}$} & \scalebox{1}{$\begin{ytableau}2&3\end{ytableau}$} & \scalebox{1}{$\begin{ytableau}3&3\end{ytableau}$} \\ \hline
\scalebox{1}{$\begin{ytableau}1&1\end{ytableau}$} & 2 & 2 & 2 & 2 & 2 & 2 \\
\scalebox{1}{$\begin{ytableau}1&2\end{ytableau}$} & 1 & 1 & 1 & 2 & 2 & 2 \\
\scalebox{1}{$\begin{ytableau}1&3\end{ytableau}$} & 1 & 1 & 1 & 1 & 1 & 2 \\
\scalebox{1}{$\begin{ytableau}2&2\end{ytableau}$} & 0 & 1 & 1 & 2 & 2 & 2 \\
\scalebox{1}{$\begin{ytableau}2&3\end{ytableau}$} & 0 & 0 & 1 & 1 & 1 & 2 \\
\scalebox{1}{$\begin{ytableau}3&3\end{ytableau}$} & 0 & 0 & 1 & 0 & 1 & 2 \\
\end{array}
$}.
\end{align}
This can also be verified directly using
Figure~\ref{fig:graph_B22_tensor} and the definition of energy.
\end{example}

\begin{example}\label{ex:runningexample2_energy}
We continue Example~\ref{ex:runningexample2}. 

By the tensor product rule, for $0\leq i,j\leq\ell$,
\begin{align}
f_1(1^{\ell-i}2^{i}\otimes1^{\ell-j}2^{j})
&=
\begin{cases}
1^{\ell-i-1}2^{i+1}\otimes1^{\ell-j}2^{j}&\text{if }i+j<\ell,\\
1^{\ell-i}2^{i}\otimes1^{\ell-j-1}2^{j+1}&\text{if }i+j\geq\ell,
\end{cases}\\
f_0(1^{\ell-i}2^{i}\otimes1^{\ell-j}2^{j})
&=
\begin{cases}
1^{\ell-i+1}2^{i-1}\otimes1^{\ell-j}2^{j}&\text{if }i+j>\ell,\\
1^{\ell-i}2^{i}\otimes1^{\ell-j+1}2^{j-1}&\text{if }i+j\leq\ell.
\end{cases}
\end{align}
Thus $\B_{1,\ell}^T\otimes\B_{1,\ell}^T$ is a connected graph with $(\ell+1)^2$ vertices. For $\ell=3$, it is drawn in Figure~\ref{fig:graph_B13_tensor}.

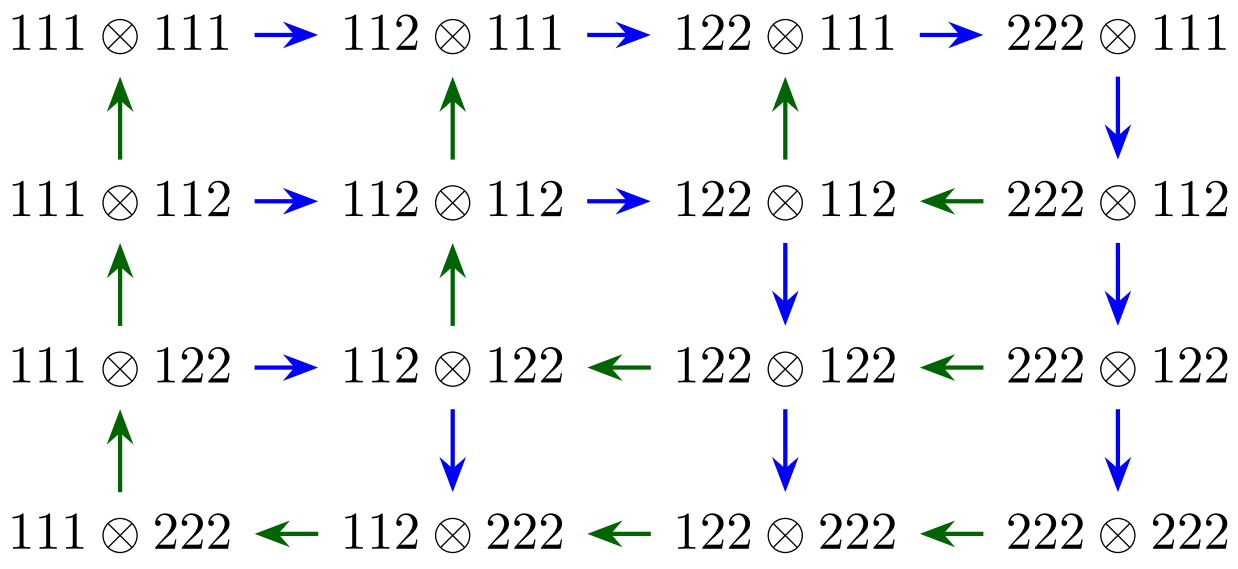
\begin{figure}[ht]
  \centering
  \begin{tikzpicture}[every node/.style={font=\small,inner sep=2pt}, >=Stealth]
    \def\s{2.2}
    \tikzset{arrow style/.style={->,shorten <=2pt,shorten >=2pt,line width=0.8pt}}
    \node (n00) at (0*\s,0*\s) {$111\otimes111$};
    \node (n01) at (0*\s,-0.5*\s) {$111\otimes112$};
    \node (n02) at (0*\s,-1*\s) {$111\otimes122$};
    \node (n03) at (0*\s,-1.5*\s) {$111\otimes222$};
    \node (n10) at (1*\s,0*\s) {$112\otimes111$};
    \node (n11) at (1*\s,-0.5*\s) {$112\otimes112$};
    \node (n12) at (1*\s,-1*\s) {$112\otimes122$};
    \node (n13) at (1*\s,-1.5*\s) {$112\otimes222$};
    \node (n20) at (2*\s,0*\s) {$122\otimes111$};
    \node (n21) at (2*\s,-0.5*\s) {$122\otimes112$};
    \node (n22) at (2*\s,-1*\s) {$122\otimes122$};
    \node (n23) at (2*\s,-1.5*\s) {$122\otimes222$};
    \node (n30) at (3*\s,0*\s) {$222\otimes111$};
    \node (n31) at (3*\s,-0.5*\s) {$222\otimes112$};
    \node (n32) at (3*\s,-1*\s) {$222\otimes122$};
    \node (n33) at (3*\s,-1.5*\s) {$222\otimes222$};
    \draw[arrow style,blue] (n00) -- (n10);
    \draw[arrow style,blue] (n01) -- (n11);
    \draw[arrow style,darkgreen] (n01) -- (n00);
    \draw[arrow style,blue] (n02) -- (n12);
    \draw[arrow style,darkgreen] (n02) -- (n01);
    \draw[arrow style,darkgreen] (n03) -- (n02);
    \draw[arrow style,blue] (n10) -- (n20);
    \draw[arrow style,blue] (n11) -- (n21);
    \draw[arrow style,darkgreen] (n11) -- (n10);
    \draw[arrow style,blue] (n12) -- (n13);
    \draw[arrow style,darkgreen] (n12) -- (n11);
    \draw[arrow style,darkgreen] (n13) -- (n03);
    \draw[arrow style,blue] (n20) -- (n30);
    \draw[arrow style,blue] (n21) -- (n22);
    \draw[arrow style,darkgreen] (n21) -- (n20);
    \draw[arrow style,blue] (n22) -- (n23);
    \draw[arrow style,darkgreen] (n22) -- (n12);
    \draw[arrow style,darkgreen] (n23) -- (n13);
    \draw[arrow style,blue] (n30) -- (n31);
    \draw[arrow style,blue] (n31) -- (n32);
    \draw[arrow style,darkgreen] (n31) -- (n21);
    \draw[arrow style,blue] (n32) -- (n33);
    \draw[arrow style,darkgreen] (n32) -- (n22);
    \draw[arrow style,darkgreen] (n33) -- (n23);
  \end{tikzpicture}
  \caption{The graph $\B^T_{1,3}\otimes\B^T_{1,3}$}
  \label{fig:graph_B13_tensor}
\end{figure}

Let $S=1^{\ell-i}2^{i}$ and $T=1^{\ell-j}2^{j}$. Then the overlap of $k$ is admissible if and only if $k\leq\ell-i$ and $k\leq j$. Thus $\operatorname{cc}(S,T)=\min(\ell-i,j)$, and the normalised energy function of $\B_{1,\ell}^T$ is
\begin{align}
\label{eq:energy1l}
H(1^{\ell-i}2^{i}\otimes1^{\ell-j}2^{j})
=\ell-\min(\ell-i,j)
=\max(i,\ell-j)
\qquad(0\leq i,j\leq\ell).
\end{align}
For $\ell=3$, the normalised energy matrix of $\B_{1,3}^T$ is
\begin{align}
H\,=\,\,\scalebox{0.95}{$
\renewcommand{\arraystretch}{1.15}
\setlength{\tabcolsep}{6.5pt}
\begin{array}{@{}c|cccc@{}}
 & 111 & 112 & 122 & 222 \\ \hline
111 & 3 & 3 & 3 & 3 \\
112 & 2 & 2 & 2 & 3 \\
122 & 1 & 1 & 2 & 3 \\
222 & 0 & 1 & 2 & 3 \\
\end{array}
$}.
\end{align}
\end{example}

\subsubsection{The partition model}
To give an explicit formula for the energy and state our main results in the most simple form possible, as well as to make a natural connection with cylindric partitions, it is better to label the vertices of the crystal by partitions rather than SSYTs. Therefore we introduce a simple bijection between the vertices of $\mathcal{B}_{n,\ell}^T$ and partitions into $n$ non-negative parts at most $\ell$, which gives a crystal isomorphism (an isomorphism of edge-coloured directed graphs), and we describe the arrows in the resulting crystal in terms of these new vertices.

Recall from the introduction that for $n,\ell\geq1$,
\begin{align}
\mathcal{V}_{n,\ell}
=
\left\{
(\lambda_1,\ldots,\lambda_n)\in\Z^n:
\ell\geq\lambda_1\geq\cdots\geq\lambda_n\geq0
\right\}.
\end{align}

Consider the bijection between $\mathcal{V}_{n,\ell}$ and
$\mathrm{SSYT}_{n,\ell}$ given by
\begin{align}
\operatorname{tab} : \qquad \qquad  \mathcal{V}_{n,\ell}  &\longrightarrow \mathrm{SSYT}_{n,\ell} \\
 (\lambda_1, \dots , \lambda_n) & \longmapsto
1^{\ell-\lambda_1}
2^{\lambda_1-\lambda_2}
3^{\lambda_2-\lambda_3}
\cdots
j^{\lambda_{j-1}-\lambda_j}
\cdots
n^{\lambda_{n-1}-\lambda_n}
(n+1)^{\lambda_n},
\end{align}
with inverse map
\begin{align}
\operatorname{tab}^{-1} : \qquad \qquad \qquad \qquad \qquad \mathrm{SSYT}_{n,\ell} &\longrightarrow  \mathcal{V}_{n,\ell} \\
1^{k_1} 2^{k_2} \cdots n^{k_n} (n+1)^{\ell-k_1 - \cdots - k_n}  & \longmapsto (\ell-k_1, \ell-k_1-k_2, \dots, \ell-k_1 - \cdots - k_n).
\end{align}

Consider the graph obtained from $\B_{n,\ell}^T$ by replacing each vertex $b \in \mathrm{SSYT}_{n,\ell}$ by $\operatorname{tab}^{-1}(b) \in \mathcal{V}_{n,\ell}$. We call this graph the \emph{partition model} and denote it by $\mathcal{B}_{n,\ell}^P$. The following description of the crystal comes from Theorem \ref{thm:NY1}.

\begin{corollary}
\label{cor:partition model}
For $n,\ell\geq1$, a perfect crystal $\mathcal{B}_{n,\ell}^P$ of level $\ell$ in type $A_{n}^{(1)}$ is given by the vertex set $\mathcal{V}_{n,\ell}$ and the following operators:
\begin{enumerate}
\item For all $j\in\{1,\ldots,n\}$ and $\lambda=(\lambda_1, \dots, \lambda_n) \in \mathcal{V}_{n,\ell}$,
$$f_j(\lambda)= \begin{cases}
(\lambda_1, \dots , \lambda_{j-1}, \lambda_j +1, \lambda_{j+1}, \dots, \lambda_n):= \mu \text{ if } \mu \in \mathcal{V}_{n,\ell}, \\
0 \text{ otherwise.}
\end{cases}$$

\item For all $ \lambda=(\lambda_1, \dots, \lambda_n) \in \mathcal{V}_{n,\ell}$,
$$f_0(\lambda)= \begin{cases}
(\lambda_1-1, \dots, \lambda_n-1) \text{ if } \lambda_i >0 \text{ for all } i \in \{1, \dots, n \}, \\
0 \text{ otherwise.}
\end{cases}$$
\item For all $\lambda=(\lambda_1, \dots, \lambda_n) \in \mathcal{V}_{n,\ell}$, setting $\lambda_0=\ell$ and $\lambda_{n+1}=0$, then
\begin{align}\label{eq:phi-eps}
\varphi_0(\lambda)=\lambda_n,\qquad
\varphi_i(\lambda)=\lambda_{i-1}-\lambda_i,\qquad
\varepsilon_0(\lambda)=\lambda_0-\lambda_1,\qquad
\varepsilon_i(\lambda)=\lambda_i-\lambda_{i+1}
\qquad(i\in\{1,\ldots,n\}).
\end{align}
In other words,
\begin{align}
\varphi(\lambda) &=\lambda_n \Lambda_0 +(\ell-\lambda_1) \Lambda_1 + (\lambda_1-\lambda_2) \Lambda_2 +\cdots +
(\lambda_{n-1}-\lambda_n) \Lambda_n, \label{eq:phi} \\
\varepsilon(\lambda) &= (\ell - \lambda_1) \Lambda_0 + (\lambda_1-\lambda_2) \Lambda_1 + \cdots + (\lambda_{n-1}-\lambda_n) \Lambda_{n-1}+ \lambda_n \Lambda_n. \label{eq:epsilon}
\end{align}

\item For all $\lambda \in \mathcal{V}_{n,\ell}$, $\overline{{\rm wt}}(\lambda)= \operatorname{cl} ( \varphi(\lambda) - \varepsilon(\lambda))$.
\end{enumerate}
\end{corollary}
\begin{proof}
Items (i) and (ii) follow directly from the definition of $\operatorname{tab}$. The arrows
can be described explicitly as follows: there is a $0$-arrow from $\lambda$ to $\mu=(\mu_1, \dots, \mu_n)$ if and only if $\mu_i=\lambda_i-1$ for all
$i\in\{1,\ldots,n\}$; for each $j\in\{1,\ldots,n\}$, there is a $j$-arrow from
$\lambda$ to $\mu$ iff $\mu_j=\lambda_j+1$ and $\mu_i=\lambda_i$ for all
$i\in\{1,\ldots,n\}\setminus\{j\}$.

Item (iii) can be proved as follows. Let $\lambda \in \mathcal{V}_{n,\ell}$. The quantity $\varphi_0(\lambda)$ is the length of the longest sequence of $0$-arrows starting in $\lambda$. Each $0$ arrow decreases all entries by $1$, so the chain of $0$-arrows stops when the smallest part becomes $0$, which happens after applying $\lambda_n$ arrows to $\lambda$. For all $i\in\{1,\ldots,n\}$, the $i$-arrows increase the $i$-th part. This can be done repeatedly until the $i$-th part becomes equal to the $(i-1)$-th part (or equal to $\ell$ in the case $i=1$), i.e. this can be done $\lambda_{i-1}-\lambda_i$ times. The formulas for $\varepsilon$ can be proved in the same way.

Item (iv) is exactly the same as in Theorem \ref{thm:NY1}.
\end{proof}

\begin{example}\label{ex:runningexample1_partition}
We continue Example~\ref{ex:runningexample1_energy}. The tableau and partition models $\mathcal{B}_{2,2}^T$ and $\mathcal{B}_{2,2}^P$ are shown in
Figure~\ref{fig:graph_B22_partition}. Again, the $0$-arrows are drawn in green,
the $1$-arrows in blue, and the $2$-arrows in red. 
\begin{figure}[ht]
  \centering
  \begin{tikzpicture}[scale=1.2, every node/.style={font=\small}]
    \def\s{1.2}
    \def\h{0.866*\s}

    \node (a) at (0*\s,0)        {\scalebox{0.9}{$\begin{ytableau}1 & 1\end{ytableau}$}};
    \node (b) at (1*\s,0)        {\scalebox{0.9}{$\begin{ytableau}1 & 2\end{ytableau}$}};
    \node (d) at (2*\s,0)        {\scalebox{0.9}{$\begin{ytableau}2 & 2\end{ytableau}$}};
    \node (c) at (0.5*\s,\h)     {\scalebox{0.9}{$\begin{ytableau}1 & 3\end{ytableau}$}};
    \node (e) at (1.5*\s,\h)     {\scalebox{0.9}{$\begin{ytableau}2 & 3\end{ytableau}$}};
    \node (f) at (1*\s,2*\h)     {\scalebox{0.9}{$\begin{ytableau}3 & 3\end{ytableau}$}};

    \draw[->, line width=0.9pt, blue] (a)--(b);
    \draw[->, line width=0.9pt, blue] (b)--(d);
    \draw[->, line width=0.9pt, blue] (c)--(e);

    \draw[->, line width=0.9pt, darkgreen] (c)--(a);
    \draw[->, line width=0.9pt, darkgreen] (f)--(c);
    \draw[->, line width=0.9pt, darkgreen] (e)--(b);

    \draw[->, line width=0.9pt, red] (b)--(c);
    \draw[->, line width=0.9pt, red] (d)--(e);
    \draw[->, line width=0.9pt, red] (e)--(f);
  \end{tikzpicture}
  \hspace{3em}
  \begin{tikzpicture}[scale=1.2, every node/.style={font=\small}]
    \def\s{1.2}
    \def\h{0.866*\s}

    \node (a) at (0*\s,0)        {\scalebox{0.8}{$(0,0)$}};
    \node (b) at (1*\s,0)        {\scalebox{0.8}{$(1,0)$}};
    \node (d) at (2*\s,0)        {\scalebox{0.8}{$(2,0)$}};
    \node (c) at (0.5*\s,\h)     {\scalebox{0.8}{$(1,1)$}};
    \node (e) at (1.5*\s,\h)     {\scalebox{0.8}{$(2,1)$}};
    \node (f) at (1*\s,2*\h)     {\scalebox{0.8}{$(2,2)$}};

    \draw[->, line width=0.9pt, blue] (a)--(b);
    \draw[->, line width=0.9pt, blue] (b)--(d);
    \draw[->, line width=0.9pt, blue] (c)--(e);

    \draw[->, line width=0.9pt, darkgreen] (c)--(a);
    \draw[->, line width=0.9pt, darkgreen] (f)--(c);
    \draw[->, line width=0.9pt, darkgreen] (e)--(b);

    \draw[->, line width=0.9pt, red] (b)--(c);
    \draw[->, line width=0.9pt, red] (d)--(e);
    \draw[->, line width=0.9pt, red] (e)--(f);
  \end{tikzpicture}
  \caption{The two graphs $\mathcal{B}_{2,2}^T$ and $\mathcal{B}_{2,2}^P$}
  \label{fig:graph_B22_partition}
\end{figure}
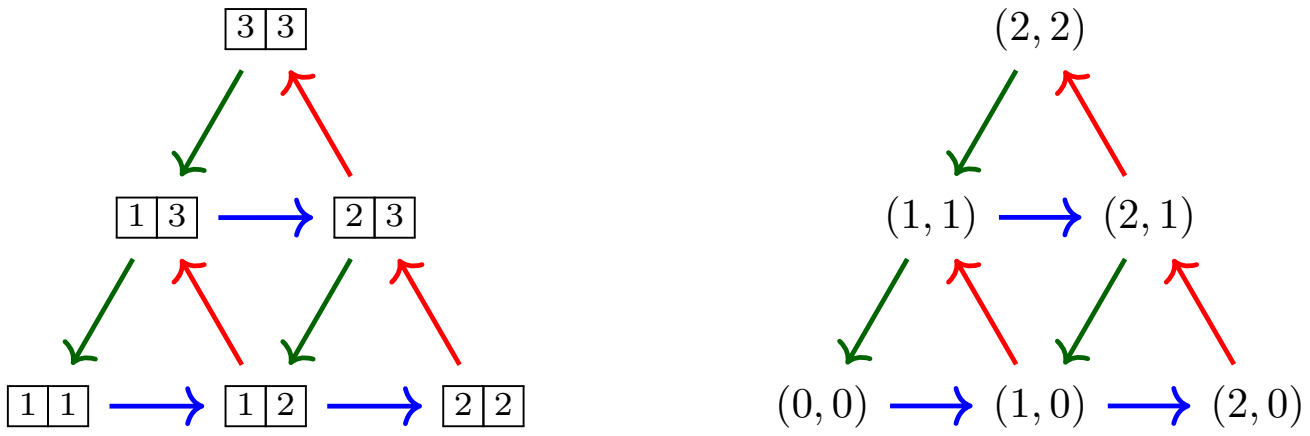

In the remainder of the paper, we use the notation
$a=(0,0)$, $b=(1,0)$, $c=(1,1)$, $d=(2,0)$, $e=(2,1)$, and $f=(2,2)$, which is coherent with Example \ref{ex:runningexample1}.

\end{example}

\begin{example}\label{ex:runningexample2_partition}
We continue Example~\ref{ex:runningexample2_energy}. For $n=1$, we have $\operatorname{tab}((i))=1^{\ell-i}2^{i}$ for $0\leq i\leq\ell$. The tableau and partition models $\mathcal{B}_{1,\ell}^T$ and $\mathcal{B}_{1,\ell}^P$ are shown in Figure~\ref{fig:graph_B1l_partition}, where the $0$-arrows are drawn in green and the $1$-arrows in blue.
\begin{figure}[ht]
  \centering
  \begin{tikzpicture}[scale=1.2, every node/.style={font=\small,inner sep=2pt}, >=Stealth]
    \def\s{1.6}
    \tikzset{arrow style/.style={->,shorten <=2pt,shorten >=2pt,line width=0.8pt}}
    \node (v0) at (0*\s,0) {$1^{\ell}$};
    \node (v1) at (1*\s,0) {$1^{\ell-1}2$};
    \node (v2) at (2*\s,0) {$1^{\ell-2}2^{2}$};
    \node (dots) at (3*\s,0) {$\cdots$};
    \node (vl1) at (4*\s,0) {$1\,2^{\ell-1}$};
    \node (vl) at (5*\s,0) {$2^{\ell}$};
    \foreach \a/\b in {v0/v1,v1/v2,v2/dots,dots/vl1,vl1/vl}{
      \draw[arrow style,blue,transform canvas={yshift=3pt}] (\a) -- (\b);
      \draw[arrow style,darkgreen,transform canvas={yshift=-3pt}] (\b) -- (\a);
    }
  \end{tikzpicture}
  \\[1em]
  \begin{tikzpicture}[scale=1.2, every node/.style={font=\small,inner sep=2pt}, >=Stealth]
    \def\s{1.6}
    \tikzset{arrow style/.style={->,shorten <=2pt,shorten >=2pt,line width=0.8pt}}
    \node (v0) at (0*\s,0) {$(0)$};
    \node (v1) at (1*\s,0) {$(1)$};
    \node (v2) at (2*\s,0) {$(2)$};
    \node (dots) at (3*\s,0) {$\cdots$};
    \node (vl1) at (4*\s,0) {$(\ell-1)$};
    \node (vl) at (5*\s,0) {$(\ell)$};
    \foreach \a/\b in {v0/v1,v1/v2,v2/dots,dots/vl1,vl1/vl}{
      \draw[arrow style,blue,transform canvas={yshift=3pt}] (\a) -- (\b);
      \draw[arrow style,darkgreen,transform canvas={yshift=-3pt}] (\b) -- (\a);
    }
  \end{tikzpicture}
  \caption{The two graphs $\mathcal{B}_{1,\ell}^T$ and $\mathcal{B}_{1,\ell}^P$}
  \label{fig:graph_B1l_partition}
\end{figure}
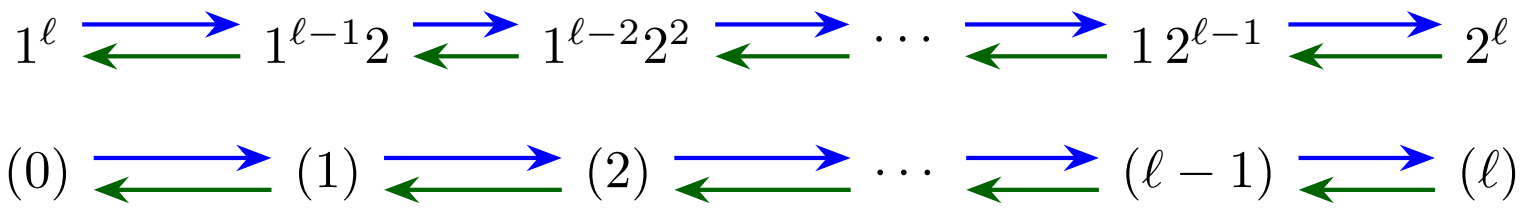

For all $i \in \{1, \dots , \ell\}$, there is a $1$-arrow $(i-1) \rightarrow (i)$ and a $0$-arrow $(i) \rightarrow (i-1)$.

\end{example}

One of the main contributions of this paper is Theorem \ref{lem:energy}, which gives a simple explicit formula for the energy function of this crystal. 
However we postpone its proof to Section \ref{sec:proofs}, and for now we only use the formula
$$H(\lambda \otimes \mu)
=
\ell-\operatorname{cc}(\operatorname{tab}(\lambda),\operatorname{tab}(\mu))$$
coming from the tableau model.

\section{Multi-grounded partitions}
\label{sec:grounded}
First recall the definition of multi-grounded partitions, first introduced in \cite{DK22}.

\begin{definition}
Let $\mathfrak{C}$ be a finite set; we call its elements \emph{colours}. The set of \emph{coloured integers} with colours in $\mathfrak{C}$ is 
$$\Z_{\mathfrak{C}} := \{k_c : k \in \Z,  c \in \mathfrak{C} \}.$$
\end{definition}

\begin{definition}\label{def:multi-grounded partitions}
Let $\mathfrak{C}$ be a finite set, and let
$M=(M_{c,d})_{c,d\in \mathfrak{C}}$ be a square matrix with integer entries whose rows
and columns are indexed by $\mathfrak{C}$. Let $g_0, \dots, g_{t-1} \in \mathfrak{C}$ such that there are \textit{unique} coloured integers $(v_0)_{c_0},\ldots,(v_{t-1})_{c_{t-1}} \in \Z_{\mathfrak{C}}$ such that $c_i\coloneq g_{t-1-i}$ for all $0\leq i<t$ and 
\begin{align}
v_{i+1}-v_i
&=M_{c_{i+1},c_i}
\qquad\text{for all }i\in\Z/t\Z,\\
v_0+\cdots+v_{t-1}
&=0.
\end{align}
Then $((v_0)_{c_0},\ldots,(v_{t-1})_{c_{t-1}})$ are called the \emph{ground parts}.

A \emph{multi-grounded partition with exact difference conditions}, respectively with \emph{non-exact difference conditions} with \emph{difference matrix} $M$ and \emph{ground} $(g_0, \dots, g_{t-1})$, is a finite sequence
\begin{align}
\pi
=
\bigl((k_0)_{c_0},\ldots,(k_{m-1})_{c_{m-1}}\bigr)
\end{align}
of elements of $\Z_{\mathfrak{C}}$ such that

\begin{itemize}
\item  $t$ divides $m$,
\item  for all $0\leq i<t$, $k_i=v_i$,
\item  for all $t\leq i<m$,
\begin{align}
k_i-k_{i-1}=M_{c_i,c_{i-1}},
\end{align}
respectively
\begin{align}
k_i-k_{i-1}
&\geq M_{c_i,c_{i-1}}.
\end{align}
\item if $m>t$,
\begin{align}
\bigl((k_t,c_t),\ldots,(k_{2t-1},c_{2t-1})\bigr)
&\neq
\bigl((v_0,c_0),\ldots,(v_{t-1},c_{t-1})\bigr).
\end{align}
\end{itemize}
\end{definition}

For $\pi=\bigl((k_0)_{c_0},\ldots,(k_{m-1})_{c_{m-1}}\bigr)$, the \emph{size} and \emph{colour monomial} of $\pi$ are $|\pi|\coloneq\sum_{s=0}^{m-1}k_s$ and $C(\pi)\coloneq\prod_{s=0}^{m-1}c_s$, respectively.

We denote the set of multi-grounded partitions with exact, respectively non-exact,
difference conditions by $\mathcal{P}^{M,=}_{(g_0, \dots, g_{t-1})}$, respectively
$\mathcal{P}^{M,\geq}_{(g_0, \dots, g_{t-1})}$. 

Moreover, for $u$ a positive integer, let $^u\mathcal{P}^{M,\geq}_{(g_0, \dots, g_{t-1})}$ be the set of multi-grounded partitions $\bigl((k_0)_{c_0},\ldots,(k_{m-1})_{c_{m-1}}\bigr)$ in $\mathcal{P}^{M,\geq}_{(g_0, \dots, g_{t-1})}$ satisfying the additional condition that for all $t\leq i<m$,
$$k_i-k_{i-1}-M_{c_i,c_{i-1}} \in u \Z_{\geq0}.$$

\begin{remark}
The multi-grounded partitions of \cite[Definition~3.1, Proposition~3.4]{DK22} are the objects of Definition~\ref{def:multi-grounded partitions} with the following notational changes: the parts are listed in the reverse order, the ground parts are $u^{(i)}=v_{t-1-i}$. Here we chose to write the parts in non-decreasing order because it is more natural to construct multi-grounded partitions starting from the smallest part.
\end{remark}

\begin{remark}
Sometimes we drop the commas and parentheses from the notations for brevity. For example, $(0_c,1_b,2_a)$ can be written simply $0_c1_b2_a$.
\end{remark}

The multi-grounded partitions with exact and non-exact differences are closely related, as shown in the next lemma.

\begin{lemma}[Dousse--Konan~\cite{DK22}, Proposition 3.8]\label{lem:exact-nonexact}
Let $^u \mathcal{P}$ be the set of classical partitions where all parts are divisible by $u$, and assume that, as a colour monomial, $g_0\cdots g_{t-1}=1$. Then there is a bijection $\Phi_u$ between $^u\mathcal{P}^{M,\geq}_{(g_0, \dots, g_{t-1})}$ and $\mathcal{P}^{M,=}_{(g_0, \dots, g_{t-1})}\times \, ^u\mathcal{P}$, such that if $\Phi_u(\pi) =(\mu,\nu)$, then $|\pi|=|\mu|+|\nu|$ and $C(\pi)=C(\mu)$.
\end{lemma}

The main theorem we will use is the following, which shows that the character can be rewritten as a generating function for grounded partitions whose difference matrix comes from the energy of the corresponding perfect crystal.

\begin{theorem}[Dousse--Konan~\cite{DK22}, Theorem 1.1]\label{thm:multi-grounded}
Fix a perfect crystal $\mathcal{B}$ of level $\ell$ and a dominant classical weight $\Lambda\in\overline{P_\ell}^+$. Let $(g_0, \dots, g_{t-1})$ be the ground of weight $\Lambda$. Let $H:\mathcal{B}\otimes\mathcal{B}\to\Z$ be an energy function, and define
\begin{align}
H_\Lambda(b'\otimes b)
\coloneq
H(b'\otimes b)
-\frac{1}{t}\sum_{k=0}^{t-1}H(g_{k+1}\otimes g_k),
\end{align}
and the matrix
\begin{align}
H_\Lambda \coloneq
\bigl(H_\Lambda(b'\otimes b)\bigr)_{b,b'\in\mathcal{B}}.
\end{align}
Let $D$ be the smallest positive integer such that $D H_\Lambda(\mathcal{B}\otimes\mathcal{B})\subseteq\Z$ and
\begin{align}
\frac{D}{t}\sum_{k=0}^{t-1}(k+1)H_\Lambda(g_{k+1}\otimes g_k)\in\Z.
\end{align}
Let $\mathfrak{C}$ be the vertex set of $\mathcal{B}$.

Then, setting $q=e^{-\delta/(a_0D)}$ and, for each vertex $b\in \mathfrak{C}$, $b=e^{\overline{\mathrm{wt}}(b)}$,
\begin{align}
\sum_{\pi \in \mathcal{P}^{DH_\Lambda,=}_{(g_0, \dots, g_{t-1})}} C(\pi)q^{|\pi|}
=
e^{-\Lambda}\operatorname{ch}(L(\Lambda)),
\end{align}
where $\overline{P}$ is embedded in $P$ by taking the coefficient of $\alpha_0$ to be $0$.
\end{theorem}
%

We illustrate the definitions and theorem above on our running examples.

\begin{example}\label{ex:runningexample1_multi-grounded}
We continue Example~\ref{ex:runningexample1_partition}. For all $\Lambda \in \overline{P}_2^+$, the period of the ground is $t=3$ and $\sum_{k=0}^{t-1}H(g_{k+1}\otimes g_k)=2$. So in all these cases, one has $D=3$ and 
\begin{align}
DH_{\Lambda}=
\begin{array}{c|cccccc}
 & a & b & c & d & e & f\\ \hline
a & 4 & 4 & 4 & 4 & 4 & 4\\
b & 1 & 1 & 1 & 4 & 4 & 4\\
c & 1 & 1 & 1 & 1 & 1 & 4\\
d & -2 & 1 & 1 & 4 & 4 & 4\\
e & -2 & -2 & 1 & 1 & 1 & 4\\
f & -2 & -2 & 1 & -2 & 1 & 4\\
\end{array}.
\end{align}
For the six grounds $(g_0,g_1,g_2)$ computed in Example~\ref{ex:runningexample1}, the colours $(c_0,c_1,c_2)$ and the values $(v_0,v_1,v_2)$ are
\begin{align}
\begin{array}{c|c|c}
(g_0,g_1,g_2) & (c_0,c_1,c_2) & (v_0,v_1,v_2)\\ \hline
(f,d,a) & (a,d,f) & (2,0,-2)\\
(a,f,d) & (d,f,a) & (0,-2,2)\\
(d,a,f) & (f,a,d) & (-2,2,0)\\
(c,e,b) & (b,e,c) & (1,-1,0)\\
(e,b,c) & (c,b,e) & (0,1,-1)\\
(b,c,e) & (e,c,b) & (-1,0,1)
\end{array}
\end{align}
For the ground $(g_0,g_1,g_2)=(a,f,d)$, corresponding to weight $2 \Lambda_1$, an example of multi-grounded partition of size $3$ in $\mathcal{P}^{DH_{\Lambda},=}_{(a,f,d)}$ is $\textcolor{gray}{0_d\,({-}2)_f\,2_a}\,\textcolor{black}{0_d\,({-}2)_f}\,2_b\,0_e\,1_e\,2_e$, where the ground parts are written in grey. Note that, by the last condition of Definition~\ref{def:multi-grounded partitions}, the first three black parts cannot be equal to the three grey parts.

Let
$$G_{(a,f,d)}(a,b,c,d,e,f,q) \coloneq \sum_{\pi \in \mathcal{P}^{DH_{\Lambda},=}_{(a,f,d)}} C(\pi) q^{|\pi|}.$$
By Lemma~\ref{lem:alpha_in_terms_of_lambda}, $\alpha_1 =
-\Lambda_0+2\Lambda_1-\Lambda_2$ and $\alpha_2 =
-\Lambda_0-\Lambda_1+2\Lambda_2$ in $P$. Thus $\alpha_1 = 2(\Lambda_1-\Lambda_0)-(\Lambda_2-\Lambda_0)$,
$\alpha_2 = -(\Lambda_1-\Lambda_0)+2(\Lambda_2-\Lambda_0)$. Therefore
\begin{align}
\Lambda_1-\Lambda_0
=
\frac{2}{3}\alpha_1+\frac{1}{3}\alpha_2,\qquad \Lambda_2-\Lambda_0 =
\frac{1}{3}\alpha_1+\frac{2}{3}\alpha_2.
\end{align}
The vertex weights are
\begin{align}
\overline{\mathrm{wt}}(a)&=(\varphi-\varepsilon)(a)=2(\Lambda_1-\Lambda_0),\qquad
\overline{\mathrm{wt}}(b)=(\varphi-\varepsilon)(b)=\Lambda_2-\Lambda_0,\qquad
\overline{\mathrm{wt}}(c)=(\varphi-\varepsilon)(c)=\Lambda_1-\Lambda_2,\\
\overline{\mathrm{wt}}(d)&=(\varphi-\varepsilon)(d)=2(\Lambda_2-\Lambda_1),\qquad
\overline{\mathrm{wt}}(e)=(\varphi-\varepsilon)(e)=\Lambda_0-\Lambda_1,\qquad
\overline{\mathrm{wt}}(f)=(\varphi-\varepsilon)(f)=2(\Lambda_0-\Lambda_2).
\end{align}
Therefore
\begin{align}
\overline{\mathrm{wt}}(a)
&=
2\left(\frac{2}{3}\alpha_1+\frac{1}{3}\alpha_2\right)
=
\frac{4}{3}\alpha_1+\frac{2}{3}\alpha_2,\\[0.5em]
\qquad
\overline{\mathrm{wt}}(b)
&=
\frac{1}{3}\alpha_1+\frac{2}{3}\alpha_2,
\\[0.5em]
\overline{\mathrm{wt}}(c)
&=
\left(\frac{2}{3}\alpha_1+\frac{1}{3}\alpha_2\right)
-
\left(\frac{1}{3}\alpha_1+\frac{2}{3}\alpha_2\right)
=
\frac{1}{3}\alpha_1-\frac{1}{3}\alpha_2,\\[0.5em]
\qquad
\overline{\mathrm{wt}}(d)
&=
2\left(
\frac{1}{3}\alpha_1+\frac{2}{3}\alpha_2
-
\frac{2}{3}\alpha_1-\frac{1}{3}\alpha_2
\right)
=
-\frac{2}{3}\alpha_1+\frac{2}{3}\alpha_2,\\[0.5em]
\overline{\mathrm{wt}}(e)
&=
-\left(\frac{2}{3}\alpha_1+\frac{1}{3}\alpha_2\right)
=
-\frac{2}{3}\alpha_1-\frac{1}{3}\alpha_2,\\[0.5em]
\overline{\mathrm{wt}}(f)
&=
-2\left(\frac{1}{3}\alpha_1+\frac{2}{3}\alpha_2\right)
=
-\frac{2}{3}\alpha_1-\frac{4}{3}\alpha_2.
\end{align}
By Theorem~\ref{thm:multi-grounded}, the substitutions $a\mapsto e^{\frac43\alpha_1+\frac23\alpha_2}$, $b\mapsto e^{\frac13\alpha_1+\frac23\alpha_2}$, $c\mapsto e^{\frac13\alpha_1-\frac13\alpha_2}$, $d\mapsto e^{-\frac23\alpha_1+\frac23\alpha_2}$, $e\mapsto e^{-\frac23\alpha_1-\frac13\alpha_2}$, $f\mapsto e^{-\frac23\alpha_1-\frac43\alpha_2}$, and $q\mapsto e^{-\delta/3}$ where $\delta= \alpha_0 + \alpha_1 + \alpha_2$ yield
\begin{align}
G_{(a,f,d)}(a,b,c,d,e,f,q)&=e^{-2 \Lambda_1}\operatorname{ch}(L(2\Lambda_1)).
\end{align}

The substitutions $q\mapsto q$, and then $a\mapsto q^{-2}$, $b\mapsto q^{-1}$, $c\mapsto 1$, $d\mapsto 1$, $e\mapsto q$, $f\mapsto q^2$ correspond to the principal specialisation, so 
\begin{align}
G_{(a,f,d)}(q^{-2},q^{-1},1,1,q,q^2,q)
&=F_1(e^{-2 \Lambda_1}\operatorname{ch}(L(2\Lambda_1)))\\
&=\frac{1}{
(q^2;q^5)_\infty
(q^3;q^5)_\infty
(q;q^3)_\infty
(q^2;q^3)_\infty
},
\end{align}
where the second equality follows from Theorem~\ref{th:product_formula} illustrated in Example \ref{ex:Lepowsky_A2} (i).

These substitutions are equivalent to the following transformations on the coloured integers: for all $k \in \Z$,
\begin{equation}
\label{eq:dilations}
k_a \mapsto (k-2)_a, \quad k_b \mapsto (k-1)_b, \quad k_c \mapsto k_c, \quad k_d \mapsto k_d, \quad k_e \mapsto (k+1)_e, \quad k_f \mapsto (k+2)_f.
\end{equation}
Thus multi-grounded partitions of $\mathcal{P}^{DH_{\Lambda},=}_{(a,f,d)}$ are transformed into multi-grounded partitions of $\mathcal{P}^{\widetilde{M},=}_{(a,f,d)}$ and
$$G_{(a,f,d)}(q^{-2},q^{-1},1,1,q,q^2,q) = \sum_{\pi \in \mathcal{P}^{\widetilde{M},=}_{(a,f,d)}} q^{|\pi|}=\frac{1}{
(q^2;q^5)_\infty
(q^3;q^5)_\infty
(q;q^3)_\infty
(q^2;q^3)_\infty
},$$
with
\begin{align}
\widetilde{M}=
\begin{array}{c|cccccc}
 & a & b & c & d & e & f\\ \hline
a & 4 & 3 & 2 & 2 & 1 & 0\\
b & 2 & 1 & 0 & 3 & 2 & 1\\
c & 3 & 2 & 1 & 1 & 0 & 2\\
d & 0 & 2 & 1 & 4 & 3 & 2\\
e & 1 & 0 & 2 & 2 & 1 & 3\\
f & 2 & 1 & 3 & 0 & 2 & 4\\
\end{array}.
\end{align}
The entries of $\widetilde{M}$ are obtained from $DH_{\Lambda}$ via the dilations \eqref{eq:dilations}, namely $\widetilde{M}_{x,y}=DH_{\Lambda}(y \otimes x)+s_x-s_y$, where $s_a=-2$, $s_b=-1$, $s_c=0$, $s_d=0$, $s_e=1$, $s_f=2$. For example, $\widetilde{M}_{a,f}=DH_{\Lambda}(f \otimes a)+s_a-s_f=4-2-2=0$.
The multi-grounded partition $\textcolor{gray}{0_d\,({-}2)_f\,2_a}\,\textcolor{black}{0_d\,({-}2)_f}\,2_b\,0_e\,1_e\,2_e \in \mathcal{P}^{DH_{\Lambda},=}_{(a,f,d)}$ is mapped to $\textcolor{gray}{0_d\,0_f\,0_a}\,\textcolor{black}{0_d\,0_f}\,1_b\,1_e\,2_e\,3_e \in \mathcal{P}^{\widetilde{M},=}_{(a,f,d)}$.

Note that for all grounds, the ground parts are mapped to $(0,0,0)$.
\end{example}

\begin{example}\label{ex:runningexample2_multi-grounded}
We continue Example~\ref{ex:runningexample2_partition}. By Lemma~\ref{lem:La_alpha}, we have $\alpha_1=-2\Lambda_0+2\Lambda_1$ in $P$. Therefore $\Lambda_1-\Lambda_0=\frac12\alpha_1$, and the vertex weights are
\begin{align}
\overline{\mathrm{wt}}((i))
=(\varphi-\varepsilon)((i))
=(\ell-2i)(\Lambda_1-\Lambda_0)
=\frac{\ell-2i}{2}\alpha_1
\qquad(0\leq i\leq\ell).
\end{align}

For the remainder of this example, we need to treat the cases $\ell=2j$ and $\ell\neq2j$ separately, as the former corresponds to a constant ground state path, while the latter corresponds to a ground state path of period two.

\underline{Case $\ell=2j$}:
Let $\Lambda=j\Lambda_0+j\Lambda_1$. One has $t=1$, $D=1$, $DH_\Lambda((i')\otimes (i))=\max(i',\ell-i)-\ell/2$, $g_0=c_0=(j)$ and $v_0=0$.

By Theorem~\ref{thm:multi-grounded}, the substitutions $(i)\mapsto e^{\frac{\ell-2i}{2}\alpha_1}$ and $q\mapsto e^{-\delta}$, where $\delta=\alpha_0+\alpha_1$, yield 
$$\sum_{\pi \in \mathcal{P}^{DH_{\Lambda},=}_{(g_0)}} C(\pi) q^{|\pi|}=e^{-\Lambda}\operatorname{ch}(L(\Lambda)).$$
Thus the substitutions $q\mapsto q^{2}$, and then $(i)\mapsto q^{-\frac{\ell-2i}{2}}$, which correspond to the principal specialisation, give
\begin{align}
\mathrm{F}_1\left(\sum_{\pi \in \mathcal{P}^{DH_{\Lambda},=}_{(g_0)}} C(\pi) q^{|\pi|}\right)
= \frac{(q^{\frac{\ell}{2}+1};q^{\ell+2})^2_\infty,(q^{\ell+2};q^{\ell+2})_\infty}{(q;q^2)_\infty(q;q)_\infty},
\end{align}
where the right hand side follows from Theorem~\ref{th:product_formula} illustrated in Example \ref{ex:Lepowsky_A1}.

\medskip

\underline{Case $\ell\neq2j$}:
Let $\Lambda=(\ell-j)\Lambda_0+j\Lambda_1$ with $\ell\neq2j$. The corresponding ground is $(g_0,g_1)=((\ell-j),(j))$, with $H(g_1\otimes g_0)=j$ and $H(g_0\otimes g_1)=\ell-j$, so
\begin{align}
H_\Lambda((i')\otimes (i))=\max(i',\ell-i)-\frac{\ell}{2},
\qquad
\frac{D}{2}\bigl(H_\Lambda(g_1\otimes g_0)+2H_\Lambda(g_0\otimes g_1)\bigr)=\frac{D(\ell-2j)}{4}.
\end{align}
Thus $D=4/\gcd(4,\ell-2j)$, and
\begin{align}
DH_\Lambda((i')\otimes (i))=D\max(i',\ell-i)-\frac{D\ell}{2}.
\end{align}
The ground colours and parts are
\begin{align}
(c_0,c_1)=((j),(\ell-j)),
\quad
(v_0,v_1)=\Bigl(\frac{D(\ell-2j)}{4},-\frac{D(\ell-2j)}{4}\Bigr).
\end{align}
By Theorem~\ref{thm:multi-grounded}, the substitutions $(i)\mapsto e^{\frac{\ell-2i}{2}\alpha_1}$ and $q\mapsto e^{-\delta/D}$, where $\delta=\alpha_0+\alpha_1$, yield 
$$\sum_{\pi \in \mathcal{P}^{DH_{\Lambda},=}_{(g_0,g_1)}} C(\pi) q^{|\pi|}=e^{-\Lambda}\operatorname{ch}(L(\Lambda)).$$
Thus the substitutions $q\mapsto q^{2/D}$, and then $(i)\mapsto q^{-\frac{\ell-2i}{2}}$, which correspond to the principal specialisation, give
\begin{align}
\label{eq:exprodA13}
\mathrm{F}_1\left(\sum_{\pi \in \mathcal{P}^{DH_{\Lambda},=}_{(g_0,g_1)}} C(\pi) q^{|\pi|}\right)
=\frac{(q^{j+1},q^{\ell-j+1},q^{\ell+2};q^{\ell+2})_\infty}{(q;q^2)_\infty(q;q)_\infty},
\end{align}
where the right hand side follows from Theorem~\ref{th:product_formula} illustrated in Example \ref{ex:Lepowsky_A1}.

The substitutions $q\mapsto q^{2/D}$, and then $(i)\mapsto (i)\,q^{i-\frac{\ell}{2}}$, turn the ground parts into $(0_{(j)},0_{(\ell-j)})$ and the difference matrix into
\begin{align}
\widetilde{M}_{(i),\,(i')}
=\frac{2}{D}(DH_\Lambda)_{(i),\,(i')}+\Bigl(i-\frac{\ell}{2}\Bigr)-\Bigl(i'-\frac{\ell}{2}\Bigr)
=2\max(i',\ell-i)-\ell+i-i' = |\ell-i-i'|.
\end{align}
Therefore 
$$\sum_{\pi \in \mathcal{P}^{\widetilde{M},=}_{(g_0,g_1)}} q^{|\pi|}
=\frac{(q^{j+1},q^{\ell-j+1},q^{\ell+2};q^{\ell+2})_\infty}{(q;q^2)_\infty(q;q)_\infty}.$$

For example let $\ell=3$, and abbreviate the vertices by $a=(0)$, $b=(1)$, $c=(2)$, and $d=(3)$. For all four grounds, one has $D=4$, and the difference matrix is
\begin{align}
DH_{\Lambda}=
\begin{array}{c|cccc}
 & a & b & c & d\\ \hline
a & 6 & 6 & 6 & 6\\
b & 2 & 2 & 2 & 6\\
c & -2 & -2 & 2 & 6\\
d & -6 & -2 & 2 & 6\\
\end{array}.
\end{align}
The four grounds $(g_0,g_1)$, their colours $(c_0,c_1)$ and their values $(v_0,v_1)$ are
\begin{align}
\begin{array}{c|c|c|c}
\Lambda & (g_0,g_1) & (c_0,c_1) & (v_0,v_1)\\ \hline
3\Lambda_0 & (d,a) & (a,d) & (3,-3)\\
2\Lambda_0+\Lambda_1 & (c,b) & (b,c) & (1,-1)\\
\Lambda_0+2\Lambda_1 & (b,c) & (c,b) & (-1,1)\\
3\Lambda_1 & (a,d) & (d,a) & (-3,3)
\end{array}
\end{align}
For the ground $(g_0,g_1)=(d,a)$, an example of a multi-grounded partition in $\mathcal{P}_{(d,a)}^{DH_{\Lambda},=}$ is $\textcolor{gray}{3_a\,({-}3)_d}\,\textcolor{black}{3_a}\,1_c\,3_b\,1_c$.
Let
\begin{align}
F_{(d,a)}(a,b,c,d;q)
&= \sum_{\pi \in \mathcal{P}_{(d,a)}^{DH_{\Lambda},=}} C(\pi) q^{|\pi|}.
\end{align}
The vertex weights are $\overline{\mathrm{wt}}(a)=\tfrac32\alpha_1$, $\overline{\mathrm{wt}}(b)=\tfrac12\alpha_1$, $\overline{\mathrm{wt}}(c)=-\tfrac12\alpha_1$, $\overline{\mathrm{wt}}(d)=-\tfrac32\alpha_1$. By Theorem~\ref{thm:multi-grounded}, the substitutions $a\mapsto e^{\frac32\alpha_1}$, $b\mapsto e^{\frac12\alpha_1}$, $c\mapsto e^{-\frac12\alpha_1}$, $d\mapsto e^{-\frac32\alpha_1}$, and $q\mapsto e^{-\delta/4}$ yield
\begin{align}
F_{(d,a)}(a,b,c,d;q)&=e^{-3\Lambda_0}\operatorname{ch}(L(3\Lambda_0)).
\end{align}
The substitutions $q\mapsto q^{1/2}$, and then $a\mapsto q^{-3/2}$, $b\mapsto q^{-1/2}$, $c\mapsto q^{1/2}$, $d\mapsto q^{3/2}$, yield the principal specialisation, so
\begin{align}
F_{(d,a)}(q^{-3/2},q^{-1/2},q^{1/2},q^{3/2};q^{1/2})
&=F_1( e^{-3\Lambda_0}\operatorname{ch} L(3\Lambda_0))\\[0.5ex]
&=\frac{1}{
(q;q^2)_\infty
(q^2;q^5)_\infty
(q^3;q^5)_\infty
},
\end{align}
where the last equality follows from Theorem~\ref{th:product_formula}.

These substitutions are equivalent to the following transformations on the coloured integers: for all $k \in \Z$,
\begin{equation}
k_a \mapsto \left(\frac{k-3}{2}\right)_a, \quad k_b \mapsto \left(\frac{k-1}{2}\right)_b, \quad k_c \mapsto \left(\frac{k+1}{2}\right)_c, \quad k_d \mapsto \left(\frac{k+3}{2}\right)_d.
\end{equation}
Thus multi-grounded partitions of $\mathcal{P}^{DH_{\Lambda},=}_{(d,a)}$ are transformed into multi-grounded partitions of $\mathcal{P}^{\widetilde{M},=}_{(d,a)}$ and
$$F_{(d,a)}(q^{-3/2},q^{-1/2},q^{1/2},q^{3/2};q^{1/2}) = \sum_{\pi \in \mathcal{P}^{\widetilde{M},=}_{(d,a)}} q^{|\pi|}=\frac{1}{
(q;q^2)_\infty
(q^2;q^5)_\infty
(q^3;q^5)_\infty
},$$
with
\begin{align}
\widetilde{M}=
\begin{array}{c|cccc}
 & a & b & c & d\\ \hline
a & 3 & 2 & 1 & 0\\
b & 2 & 1 & 0 & 1\\
c & 1 & 0 & 1 & 2\\
d & 0 & 1 & 2 & 3\\
\end{array}.
\end{align}
The entries of $\widetilde{M}$ are obtained from $DH_{\Lambda}$ via the formula $\widetilde{M}_{x,y}= \frac12 DH_{\Lambda}(y \otimes x)+s_x-s_y$, where $s_a=-\frac32$, $s_b=-\frac12$, $s_c=\frac12$, $s_d=\frac32$.
For example, $\widetilde{M}_{a,d}=\frac12 DH_\Lambda(d \otimes a)+s_a-s_d=3-\frac32-\frac32=0$ and $\widetilde{M}_{d,a}=\frac12DH_{\Lambda}(a \otimes d)+s_d-s_a=-3+\frac32+\frac32=0$.
The multi-grounded partition $\textcolor{gray}{3_a\,({-}3)_d}\,\textcolor{black}{3_a}\,1_c\,3_b\,1_c \in \mathcal{P}^{DH_{\Lambda},=}_{(d,a)}$ is mapped to $\textcolor{gray}{0_a\,0_d}\,\textcolor{black}{0_a}\,1_c\,1_b\,1_c \in \mathcal{P}^{\widetilde{M},=}_{(d,a)}$.

Note that for all grounds, the ground parts are mapped to $(0,0)$.
\end{example}
In the next section, we will give a general theory encompassing these two examples and give a set of grounded partitions with nicer difference conditions whose generating function is also the principal specialisation of the character.

To do so, at some point we will need a different type of partitions, similar to grounded partitions, but with a few differences.

\begin{definition}
Let $\mathfrak{C}$ be a finite set, and let
$M=(M_{c,d})_{c,d\in \mathfrak{C}}$ be a square matrix with integer entries whose rows
and columns are indexed by $\mathfrak{C}$. Fix $\nu\in \mathfrak{C}$. A \emph{coloured partition}
with difference matrix $M$, ground $\nu$ and \emph{exact difference
conditions}, respectively \emph{non-exact difference conditions}, is a finite sequence $\pi=0_\nu(k_1)_{c_1}\cdots(k_s)_{c_s}$ where $k_1, \dots, k_s$ are strictly positive coloured integers with colours in $\mathfrak{C}$, such that for all $2\leq j\leq s$,
\begin{align}
k_1
=M_{c_1,\nu},
\qquad
k_j-k_{j-1}
=M_{c_j,c_{j-1}},
\end{align}
respectively
\begin{align}
k_1
\geq M_{c_1,\nu},
\qquad
k_j-k_{j-1}
\geq M_{c_j,c_{j-1}}.
\end{align}
We denote the set of grounded partitions with exact, respectively non-exact,
difference conditions by $\mathcal{C}^{M,=}_\nu$, respectively
$\mathcal{C}^{M,\geq}_\nu$. The  \emph{size} $|\pi|$ and \emph{colour monomial} $C(\pi)$ of $\pi$ are defined in the same way as for multi-grounded partitions. For $s=0$, the only coloured partition is $0_\nu$, which has size $0$.
\end{definition}

\begin{remark}
\label{rk:grounded_coloured} Unlike for grounded partitions, here the matrix does not need to satisfy $M_{\nu,\nu}=0$. Also unlike for grounded partitions, $k_1$ needs to be strictly positive.

However, if the ground is constant equal to $(\nu)$, and the energy matrix $M$ is such that $M_{\nu,\nu}=0$ and $M_{c,\nu}>0$ for all colours $c \neq \nu$, then $\mathcal{C}^{M,=}_\nu = \mathcal{P}^{M,=}_{(\nu)}$ and 
$\mathcal{C}^{M,\geq}_\nu = \mathcal{P}^{M,\geq}_{(\nu)}$.
\end{remark}

\section{Explicit description of the energy and grounded partitions}
\label{sec:proofs}
\subsection{Explicit description of grounds and energy}
We start by giving an explicit description of the grounds for all the dominant integral weights of level $\ell$ in the crystal $\mathcal{B}^P_{n,\ell}$. To do this, we introduce a bijection on the set $\mathcal{V}_{n,\ell}$ of its vertices.

\begin{lemma}
\label{lem:rot}
Consider the map 
$$\begin{array}{rccl}
\operatorname{rot}:&\mathcal{V}_{n,\ell}&\longrightarrow &\mathcal{V}_{n,\ell}\\
&\lambda=(\lambda_1, \lambda_2, \dots, \lambda_n)&\longmapsto & (\ell-\lambda_n,\lambda_1-\lambda_n,\ldots,\lambda_{n-1}-\lambda_n).
\end{array}$$
Then the map $\operatorname{rot}$ is a bijection with inverse map
$$\begin{array}{rccl}
\operatorname{rot}^{-1}:&\mathcal{V}_{n,\ell}&\longrightarrow &\mathcal{V}_{n,\ell}\\
&\mu=(\mu_1, \mu_2, \dots, \mu_n)&\longmapsto & (\ell-\mu_1+\mu_2,\ldots,\ell-\mu_1+\mu_n,\ell-\mu_1).
\end{array}$$
\end{lemma}
\begin{proof}
The map $\operatorname{rot}$ is well-defined. If
$\lambda=(\lambda_1,\ldots,\lambda_n)\in\mathcal{V}_{n,\ell}$, then
$\ell\ge \lambda_1\ge\cdots\ge\lambda_n\ge0$, so
$\ell\geq\ell-\lambda_n\ge\lambda_1-\lambda_n\ge\cdots\ge
\lambda_{n-1}-\lambda_n\ge0$. Thus
$\operatorname{rot}(\lambda)\in\mathcal{V}_{n,\ell}$.
Now let us check that for all $\lambda \in \mathcal{V}_{n,\ell}$,  $\operatorname{rot}(\operatorname{rot}^{-1}(\lambda))=\operatorname{rot}^{-1}(\operatorname{rot}(\lambda))=\lambda$. We have
\begin{align}
\operatorname{rot}(\operatorname{rot}^{-1}(\lambda))&= \operatorname{rot}\bigl(\ell-\lambda_1+\lambda_2,\ldots,\ell-\lambda_1+\lambda_n,\ell-\lambda_1\bigr)\\
&= \bigl(\ell-(\ell-\lambda_1),\ell-\lambda_1+\lambda_2-(\ell-\lambda_1),\ldots,\ell-\lambda_1+\lambda_n-(\ell-\lambda_1)\bigr)\\
&= \lambda,
\end{align}
and
\begin{align}
\operatorname{rot}^{-1}(\operatorname{rot}(\lambda))&= \operatorname{rot}^{-1}\bigl(\ell-\lambda_n,\lambda_1-\lambda_n,\ldots,\lambda_{n-1}-\lambda_n\bigr)\\
&= \bigl(\ell-(\ell-\lambda_n)+\lambda_1-\lambda_n,\ldots,\ell-(\ell-\lambda_n)+\lambda_{n-1}-\lambda_n,\ell-(\ell-\lambda_n)\bigr)\\
&= \lambda.
\end{align}
\end{proof}

\begin{lemma}
\label{lem:grounds-are-rot-orbits}
Let $\Lambda= \varphi(\lambda)= \lambda_n \Lambda_0 +(\ell-\lambda_1) \Lambda_1 + (\lambda_1-\lambda_2) \Lambda_2 +\cdots +
(\lambda_{n-1}-\lambda_n) \Lambda_n \in \overline P^+_\ell$. Then the ground of weight $\Lambda$ in $\mathcal{B}^P_{n,\ell}$ is
$$\bigl(
\lambda,
\operatorname{rot}^{-1}(\lambda),
\ldots,
\operatorname{rot}^{-(t-1)}(\lambda)
\bigr),$$
where $t$ is the smallest positive integer such that $\operatorname{rot}^{t}(\lambda)=\lambda$.
\end{lemma}
\begin{remark}
Any weight $\Lambda \in \overline P^+_\ell$ can be written as $\Lambda=\lambda_n \Lambda_0 +(\ell-\lambda_1) \Lambda_1 + (\lambda_1-\lambda_2) \Lambda_2 +\cdots +
(\lambda_{n-1}-\lambda_n) \Lambda_n$ with $\lambda \in \mathcal{V}_{n,\ell}$, so this lemma gives a complete description of the grounds of all the weights in $\overline P^+_\ell$.
\end{remark}

\begin{proof}
Let $\lambda=(\lambda_1,\dots, \lambda_n) \in \mathcal{V}_{n,\ell}$. By \eqref{eq:phi}, $\varphi(\lambda)= \lambda_n \Lambda_0 +(\ell-\lambda_1) \Lambda_1 + (\lambda_1-\lambda_2) \Lambda_2 +\cdots +
(\lambda_{n-1}-\lambda_n) \Lambda_n = \Lambda$. Thus, writing $(g_0, g_1, \ldots)$ for the ground state path of weight $\Lambda$, we have $g_0=\lambda$, and by \eqref{eq:ground},
for all $k \geq 1$,
$$\varphi(g_{k+1}) = \varepsilon(g_k).$$
By \eqref{eq:phi} and \eqref{eq:epsilon}, for $\mu=(\mu_1,\dots, \mu_n),\ \nu=(\nu_1,\dots, \nu_n) \in\mathcal{V}_{n,\ell}$, the condition $\varphi(\nu)=\varepsilon(\mu)$ gives $\ell-\mu_1=\nu_n$ and
$\mu_i-\mu_{i+1}=\nu_{i-1}-\nu_i$ for all $i\in\{1,\ldots,n\}$, where
$\mu_{n+1}=0$ and $\nu_0=\ell$. This means that $\mu=\operatorname{rot}(\nu)$.

Thus for all $k \geq 0$,
$$g_{k+1} = \operatorname{rot}^{-1}(g_k),$$
and the ground of weight $\Lambda$ is therefore $\bigl(
\lambda,
\operatorname{rot}^{-1}(\lambda),
\ldots,
\operatorname{rot}^{-(t-1)}(\lambda)
\bigr)$.
\end{proof}

\begin{example}\label{ex:runningexample1_rot}
We continue Example~\ref{ex:runningexample1_partition} on $\B_{2,2}^P$. We have
\begin{align*}
(2,2) &\xrightarrow[]{\operatorname{rot}^{-1}} (2,0) \xrightarrow[]{\operatorname{rot}^{-1}} (0,0) \xrightarrow[]{\operatorname{rot}^{-1}} (2,2),
\\ (1,0) &\xrightarrow[]{\operatorname{rot}^{-1}} (1,1) \xrightarrow[]{\operatorname{rot}^{-1}} (2,1) \xrightarrow[]{\operatorname{rot}^{-1}} (1,0),
\end{align*}
which is coherent with the grounds given in \eqref{eq:tabgrounds22}.
\end{example}

\begin{example}\label{ex:runningexample2_rot}
We continue Example~\ref{ex:runningexample2_multi-grounded} on $\B_{1,\ell}^P$.

\underline{Case $\ell=2j$}:
The ground corresponding to $\Lambda=j\Lambda_0+j\Lambda_1$ is $((j))$. It is coherent with $\operatorname{rot}^{-1}((j))=(\ell-j)=(j)$.

\underline{Case $\ell\neq2j$}:
The ground corresponding to $\Lambda=(\ell-j)\Lambda_0+j\Lambda_1$  is $(g_0,g_1)=((\ell-j),(j))$, which is coherent with
$$(\ell -j) \xrightarrow[]{\operatorname{rot}^{-1}} (j) \xrightarrow[]{\operatorname{rot}^{-1}} (\ell-j).$$
\end{example}

Thus, applying Theorem \ref{thm:multi-grounded} to our case, we obtain the following.
\begin{theorem}
\label{th:DK_for_An1}
Let $\Lambda= \varphi(\lambda) \in \overline P^+_\ell$, and let $D$ be as in Theorem \ref{thm:multi-grounded}.
Setting $\nu=e^{\overline{\mathrm{wt}}(\nu)}$ for each $\nu \in\mathcal{V}_{n,\ell}$, 
\begin{align}
\sum_{\pi \in \mathcal{P}^{DH_{\Lambda},=}_{(\lambda,\operatorname{rot}^{-1}(\lambda),\ldots,\operatorname{rot}^{-(t-1)}(\lambda))}} C(\pi)e^{-|\pi|\delta/D}
=
e^{-\Lambda}\operatorname{ch}(L(\Lambda)).
\end{align}
\end{theorem}
In order to make this theorem fully explicit, we need to compute the energy and the weights of all the vertices of the crystal.

\begin{definition}
The \emph{rotated energy matrix} is the matrix $H^{\mathrm{rot}}= (H^{\mathrm{rot}}_{\mu, \lambda})_{\mu, \lambda \in \mathcal{V}_{n,\ell}}$ defined for all $\mu, \lambda \in \mathcal{V}_{n,\ell}$ by
\begin{align}\label{def:Hrot}
H^{\mathrm{rot}}_{\mu,\lambda}\coloneq H(\lambda \otimes \mathrm{rot}(\mu))=\ell-\mathrm{cc}(\mathrm{tab}(\lambda),\mathrm{tab}(\mathrm{rot}(\mu))).
\end{align}
\end{definition}

\begin{example}\label{ex:runningexample1_Hrot}
We continue Example~\ref{ex:runningexample1_rot}. The matrices $H$ and $H^{\mathrm{rot}}$ for $\B_{2,2}^P$, where rows are indexed by partitions $\mu$ and columns by $\lambda$, are given by
\begin{align}
\label{eq:H_Hrot_22}
H\,=\,\,\scalebox{0.8}{$
\renewcommand{\arraystretch}{1.15}
\setlength{\tabcolsep}{5.5pt}
\begin{array}{@{}c|cccccc@{}}
\scalebox{1}{$\mu \setminus \lambda$}  & \scalebox{1}{$(0,0)$} & \scalebox{1}{$(1,0)$} & \scalebox{1}{$(1,1)$} & \scalebox{1}{$(2,0)$} & \scalebox{1}{$(2,1)$} & \scalebox{1}{$(2,2)$} \\ \hline
\scalebox{1}{$(0,0)$} & 2 & 2 & 2 & 2 & 2 & 2 \\
\scalebox{1}{$(1,0)$} & 1 & 1 & 1 & 2 & 2 & 2 \\
\scalebox{1}{$(1,1)$} & 1 & 1 & 1 & 1 & 1 & 2 \\
\scalebox{1}{$(2,0)$} & 0 & 1 & 1 & 2 & 2 & 2 \\
\scalebox{1}{$(2,1)$} & 0 & 0 & 1 & 1 & 1 & 2 \\
\scalebox{1}{$(2,2)$} & 0 & 0 & 1 & 0 & 1 & 2 \\
\end{array}
$},\hspace{3em}
H^{\mathrm{rot}}\,=\,\,\scalebox{0.8}{$
\renewcommand{\arraystretch}{1.15}
\setlength{\tabcolsep}{6.5pt}
\begin{array}{@{}c|cccccc@{}}
\scalebox{1}{$\mu \setminus \lambda$}  & \scalebox{1}{$(0,0)$} & \scalebox{1}{$(1,0)$} & \scalebox{1}{$(1,1)$} & \scalebox{1}{$(2,0)$} & \scalebox{1}{$(2,1)$} & \scalebox{1}{$(2,2)$} \\ \hline
\scalebox{1}{$(0,0)$} & 0 & 1 & 1 & 2 & 2 & 2 \\
\scalebox{1}{$(1,0)$} & 0 & 0 & 1 & 1 & 1 & 2 \\
\scalebox{1}{$(1,1)$} & 1 & 1 & 1 & 2 & 2 & 2 \\
\scalebox{1}{$(2,0)$} & 0 & 0 & 1 & 0 & 1 & 2 \\
\scalebox{1}{$(2,1)$} & 1 & 1 & 1 & 1 & 1 & 2 \\
\scalebox{1}{$(2,2)$} & 2 & 2 & 2 & 2 & 2 & 2 \\
\end{array}
$}.
\end{align}
Note that $H^{\mathrm{rot}}$ is obtained from $H$ by a permutation of the rows.
\end{example}

\begin{example}\label{ex:runningexample2_Hrot}
We continue Example~\ref{ex:runningexample2_rot}. By \eqref{eq:energy1l}, for all $i,m \in \{0 , \dots , \ell \}$,
\begin{align}
\label{eq:H1l}
H((i)\otimes (m))=\max(i,\ell-m),
\end{align}
and thus
$$H^{\mathrm{rot}}_{(m),(i)}=H((i)\otimes (\ell-m))=\max(m,i).$$

For $\ell=3$, these matrices are
\begin{align}
H\,=\,\,\scalebox{0.8}{$
\renewcommand{\arraystretch}{1.15}
\setlength{\tabcolsep}{6.5pt}
\begin{array}{@{}c|cccc@{}}
 & \scalebox{1}{$(0)$} & \scalebox{1}{$(1)$} & \scalebox{1}{$(2)$} & \scalebox{1}{$(3)$} \\ \hline
\scalebox{1}{$(0)$} & 3 & 3 & 3 & 3 \\
\scalebox{1}{$(1)$} & 2 & 2 & 2 & 3 \\
\scalebox{1}{$(2)$} & 1 & 1 & 2 & 3 \\
\scalebox{1}{$(3)$} & 0 & 1 & 2 & 3 \\
\end{array}
$},\hspace{3em}
H^{\mathrm{rot}}\,=\,\,\scalebox{0.8}{$
\renewcommand{\arraystretch}{1.15}
\setlength{\tabcolsep}{6.5pt}
\begin{array}{@{}c|cccc@{}}
 & \scalebox{1}{$(0)$} & \scalebox{1}{$(1)$} & \scalebox{1}{$(2)$} & \scalebox{1}{$(3)$} \\ \hline
\scalebox{1}{$(0)$} & 0 & 1 & 2 & 3 \\
\scalebox{1}{$(1)$} & 1 & 1 & 2 & 3 \\
\scalebox{1}{$(2)$} & 2 & 2 & 2 & 3 \\
\scalebox{1}{$(3)$} & 3 & 3 & 3 & 3 \\
\end{array}
$}.
\end{align}
\end{example}

\begin{lemma}\label{lem:energy_rot}
Let $\lambda=(\lambda_1,\ldots,\lambda_n)$ and $\mu=(\mu_1,\ldots,\mu_n)$ be two vertices of $\mathcal{B}_{n,\ell}^P$. Let $j\in\{1,\ldots,n\}$ be an index such that $\lambda_j-\mu_j\geq \lambda_i-\mu_i$ for all $i\in\{1,\ldots,n\}$. Then
\begin{align}
H^{\mathrm{rot}}_{\mu,\lambda}= \mu_n+ \max(\lambda_j-\mu_j,0).
\end{align}
\end{lemma}
\begin{proof}
We will prove the equivalent statement
\begin{align}\label{eq:coenergy}
\mathrm{cc}(\mathrm{tab}(\lambda),\mathrm{tab}(\mathrm{rot}(\mu)))=
\begin{cases}
\ell-\mu_n
  & \text{if } \lambda_i -\mu_i \leq 0 \text{ for all } i\in\{1,\ldots,n\},\\[6pt]
\ell-\mu_n-(\lambda_j-\mu_j)
  & \text{otherwise}.
\end{cases}
\end{align}
\textit{Case 1:} Assume $\mu_i\geq\lambda_i$ for all $i\in\{1,\ldots,n\}$. Recall that $\mathrm{rot}(\mu)\coloneq(\ell-\mu_n,\mu_1-\mu_n,\ldots,\mu_{n-1}-\mu_n)$. We have
\begin{align}
\mathrm{tab}(\lambda)=&1^{\ell-\lambda_1}2^{\lambda_1-\lambda_2}3^{\lambda_2-\lambda_3}\cdots j^{\lambda_{j-1}-\lambda_j}\cdots n^{\lambda_{n-1}-\lambda_n}(n+1)^{\lambda_n},\\[2ex]
\mathrm{tab}(\mathrm{rot}(\mu))=&1^{\mu_n}2^{\ell-\mu_1}3^{\mu_1-\mu_2}\cdots j^{\mu_{j-2}-\mu_{j-1}}\cdots n^{\mu_{n-2}-\mu_{n-1}}(n+1)^{\mu_{n-1}-\mu_n}.
\end{align}

No cell of $\mathrm{tab}(\lambda)$ can be placed above a $1$-cell of $\mathrm{tab}(\mathrm{rot}(\mu))$. Thus
\[\mathrm{cc}(\mathrm{tab}(\lambda),\mathrm{tab}(\mathrm{rot}(\mu)))\leq\ell-\mu_n.\]
The number of $1$s in $\mathrm{tab}(\lambda)$ is $\ell-\lambda_1$; the number of
letters $j$ in $\mathrm{tab}(\lambda)$ is $\lambda_{j-1}-\lambda_j$ for
$j\in\{2,\ldots,n\}$; and the number of letters $n+1$ in $\mathrm{tab}(\lambda)$ is
$\lambda_n$. The number of $1$s in $\mathrm{tab}(\operatorname{rot}(\mu))$ is $\mu_n$; the number
of $2$s in $\mathrm{tab}(\operatorname{rot}(\mu))$ is $\ell-\mu_1$; and the number of
letters $j$ in $\mathrm{tab}(\operatorname{rot}(\mu))$ is $\mu_{j-2}-\mu_{j-1}$ for
$j\in\{3,\ldots,n+1\}$. Thus, the length of the subword of $\mathrm{tab}(\lambda)$ consisting of letters
$1,\ldots,j$ is $\ell-\lambda_j$ for all $j\in\{1,\ldots,n\}$.
Similarly, the length of the subword of $\mathrm{tab}(\operatorname{rot}(\mu))$
consisting of letters $2,\ldots,j+1$ is $\ell-\mu_j$ for all
$j\in\{1,\ldots,n\}$. By assumption, we have $\ell-\lambda_i\geq\ell-\mu_i$ for all $i\in\{1,\ldots,n\}$. Therefore, the subword of $\mathrm{tab}(\lambda)$ consisting of letters $1,\ldots,n$
can be shifted above the subword of $\mathrm{tab}(\operatorname{rot}(\mu))$ consisting
of letters $2,\ldots,n+1$ with their left endpoints aligned.

It remains to check that, after this shift, no letter $n+1$ in $\mathrm{tab}(\lambda)$
lies above a letter of $\mathrm{tab}(\operatorname{rot}(\mu))$.
Since both words have length $\ell$, the number of letters of
$\mathrm{tab}(\operatorname{rot}(\mu))$ which do not have a letter of $\mathrm{tab}(\lambda)$ above
them is equal to the number of letters of $\mathrm{tab}(\lambda)$ which do not have a
letter of $\mathrm{tab}(\operatorname{rot}(\mu))$ below them. This number is $\mu_n$,
because exactly the $1$s in $\mathrm{tab}(\operatorname{rot}(\mu))$ are uncovered.
The number of letters $n+1$ in $\mathrm{tab}(\lambda)$ is $\lambda_n$, and
$\mu_n\ge\lambda_n$ by assumption. Hence, after this shift, no letter
$n+1$ in $\mathrm{tab}(\lambda)$ lies above a letter of $\mathrm{tab}(\operatorname{rot}(\mu))$. Thus
\[\mathrm{cc}(\mathrm{tab}(\lambda),\mathrm{tab}(\mathrm{rot}(\mu)))\geq\ell-\mu_n.\]
This case is illustrated in Figure~\ref{fig:energy_case1}.
\begin{figure}[ht]
\centering
\resizebox{0.95\linewidth}{!}{
\begin{tikzpicture}[every node/.style={inner sep=0pt, font=\normalsize}]
  \node[anchor=west] (topR) at (0,0)
    {$\overbrace{\,1\cdots 1}^{\mathclap{\ell-\lambda_1}}\;
      \overbrace{2\cdots 2}^{\mathclap{\lambda_1-\lambda_2}}\;
      \cdots\;
      \quad \overbrace{(j-1)\cdots(j-1)}^{\mathclap{\lambda_{j-2}-\lambda_{j-1}}}\;
      \quad \overbrace{j\cdots j}^{\mathclap{\lambda_{j-1}-\lambda_j}} \;
      \quad \overbrace{(j+1)\cdots(j+1)}^{\mathclap{\lambda_j-\lambda_{j+1}}}\;
      \cdots\;
      \quad \overbrace{(n-1)\cdots(n-1)}^{\mathclap{\lambda_{n-2}-\lambda_{n-1}}}\;
      \quad \overbrace{n\cdots n}^{\mathclap{\lambda_{n-1}-\lambda_n}}\;
      \quad \overbrace{(n+1)\cdots(n+1)}^{\mathclap{\lambda_n}}$};

  \node[anchor=east] (botL) at (0,-2.0)
    {$\underbrace{1\cdots 1\,}_{\mathclap{\mu_n}}$};
  \node[anchor=west] (botR) at (0,-2.0)
    {$\;\underbrace{\,2\cdots 2}_{\mathclap{\ell-\mu_1}}\;
      \cdots\;
      \underbrace{(j-1)\cdots(j-1)}_{\mathclap{\mu_{j-3}-\mu_{j-2}}}\;
      \underbrace{j\cdots j}_{\mathclap{\mu_{j-2}-\mu_{j-1}}}\;
      \underbrace{(j+1)\cdots(j+1)}_{\mathclap{\mu_{j-1}-\mu_j}}\;
      \cdots\;
      \underbrace{(n-1)\cdots(n-1)}_{\mathclap{\mu_{n-3}-\mu_{n-2}}}\;
      \underbrace{n\cdots n}_{\mathclap{\mu_{n-2}-\mu_{n-1}}}\;
      \underbrace{(n+1)\cdots(n+1)}_{\mathclap{\mu_{n-1}-\mu_n}}$};

  \draw[gray, line width=0.6pt]
  ($(topR.north west)+(0,1.6ex)$) -- ($(botR.south west)+(0,-1.6ex)$);

  \draw[gray,decorate,decoration={brace,mirror,amplitude=4pt}]
    ($(topR.south east)+(0.8em,-0.8ex)$) -- ($(topR.north east)+(0.8em,0.8ex)$)
      node[midway,right=0.9em,gray] {$\mathrm{tab}(\lambda_1,\dots,\lambda_n)$};
  \draw[gray,decorate,decoration={brace,mirror,amplitude=4pt}]
    ($(botR.south east)+(0.8em,-0.8ex)$) -- ($(botR.north east)+(0.8em,0.8ex)$)
      node[midway,right=0.9em,gray]
      {$\mathrm{tab}(\ell-\mu_n,\mu_1-\mu_n,\ldots,\mu_{n-1}-\mu_n)$};
\end{tikzpicture}
}
\caption{Case 1: computing cocharge}
\label{fig:energy_case1}
\end{figure}
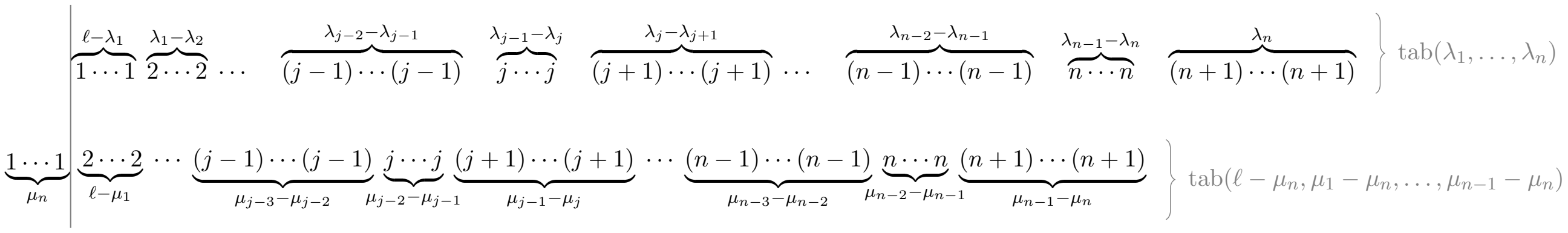

\textit{Case 2:} Assume that $\mu_j<\lambda_j$.
By definition of $j$,
\begin{align*}
&\lambda_{j-1}-\lambda_j\leq \mu_{j-1}-\mu_j,\quad \lambda_{j-2}-\lambda_j\leq \mu_{j-2}-\mu_j,\, \ldots,\quad \lambda_1-\lambda_j\leq \mu_1-\mu_j,\\
&\lambda_{j}-\lambda_{j+1}\geq \mu_{j}-\mu_{j+1},\quad \lambda_j-\lambda_{j+2}\geq \mu_j-\mu_{j+2},\, \ldots,\quad \lambda_j-\lambda_n\geq \mu_j-\mu_n.
\end{align*}
Thus, the subword of $\mathrm{tab}(\lambda)$ consisting of letters $1,\ldots,j$ can be shifted above the subword of $\mathrm{tab}(\mathrm{rot}(\mu))$ consisting of letters $2,\ldots,j+1$, with their right endpoints aligned. The number of cells in $\mathrm{tab}(\lambda)$ with entries $1,\ldots,j$ is $\ell-\lambda_j$. The number of cells in $\mathrm{tab}(\mathrm{rot}(\mu))$ with entries $j+2,\ldots,n+1$ is $\mu_j-\mu_n$.
Therefore,
\begin{align*}
\mathrm{cc}(\mathrm{tab}(\lambda),\mathrm{tab}(\mathrm{rot}(\mu)))\geq\ell-\lambda_j+(\mu_j-\mu_n).
\end{align*}
In any overlap of more than $\ell-\lambda_j+(\mu_j-\mu_n)$ cells, the first cell of $\mathrm{tab}(\lambda)$ after its $\ell-\lambda_j$ cells with entries $1,\ldots,j$ lies above one of the first $\ell+\mu_n-\mu_j$ cells of $\mathrm{tab}(\mathrm{rot}(\mu))$. The upper entry is at least $j+1$, whereas the lower entry is at most $j+1$, so such an overlap is not admissible. Therefore,
\begin{align*}
\mathrm{cc}(\mathrm{tab}(\lambda),\mathrm{tab}(\mathrm{rot}(\mu)))\leq\ell-\lambda_j+(\mu_j-\mu_n).
\end{align*}
This case is illustrated in Figure~\ref{fig:energy_case2}.

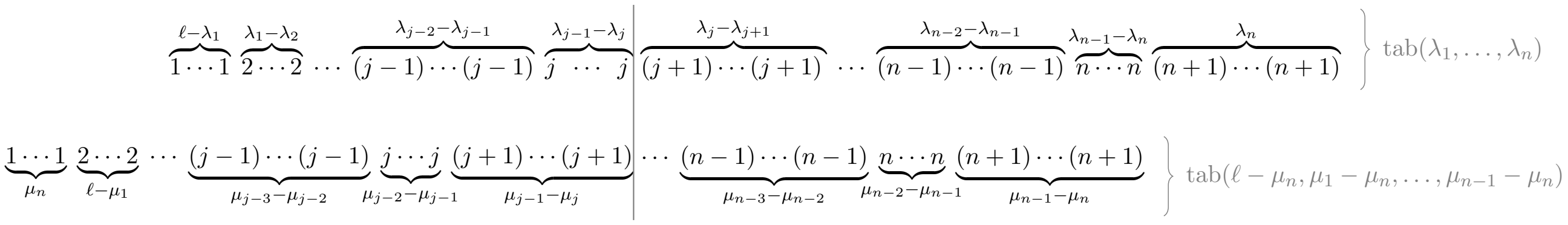
\begin{figure}[ht]
\centering
\resizebox{0.95\linewidth}{!}{
\begin{tikzpicture}[every node/.style={inner sep=0pt, font=\normalsize}]
  \node[anchor=east] (topL) at (0,0)
    {$\overbrace{1\cdots 1}^{\mathclap{\ell-\lambda_1}}\;
      \overbrace{2\cdots 2}^{\mathclap{\lambda_1-\lambda_2}}\;
      \cdots\;
      \overbrace{(j-1)\cdots(j-1)}^{\mathclap{\lambda_{j-2}-\lambda_{j-1}}}\;
      \overbrace{j\,\,\,\cdots\,\,\, j\,}^{\mathclap{\lambda_{j-1}-\lambda_j}}$};
  \node[anchor=west] (topR) at (0,0)
    {$\;\overbrace{(j+1)\cdots(j+1)\,}^{\mathclap{\lambda_j-\lambda_{j+1}}}\;
      \cdots\;
      \overbrace{(n-1)\cdots(n-1)}^{\mathclap{\lambda_{n-2}-\lambda_{n-1}}}\;
      \overbrace{n\cdots n}^{\mathclap{\lambda_{n-1}-\lambda_n}}\;
      \overbrace{(n+1)\cdots(n+1)}^{\mathclap{\lambda_n}}$};

  \node[anchor=east] (botL) at (0,-2.0)
    {$\underbrace{1\cdots 1}_{\mathclap{\mu_n}}\;
      \underbrace{2\cdots 2}_{\mathclap{\ell-\mu_1}}\;
      \cdots\;
      \underbrace{(j-1)\cdots(j-1)}_{\mathclap{\mu_{j-3}-\mu_{j-2}}}\;
      \underbrace{j\cdots j}_{\mathclap{\mu_{j-2}-\mu_{j-1}}}\;
      \underbrace{(j+1)\cdots(j+1)}_{\mathclap{\mu_{j-1}-\mu_j}}$};
  \node[anchor=west] (botR) at (0,-2.0)
    {$\;\cdots\;
      \underbrace{(n-1)\cdots(n-1)}_{\mathclap{\mu_{n-3}-\mu_{n-2}}}\;
      \underbrace{n\cdots n}_{\mathclap{\mu_{n-2}-\mu_{n-1}}}\;
      \underbrace{(n+1)\cdots(n+1)}_{\mathclap{\mu_{n-1}-\mu_n}}$};

  \draw[gray, line width=0.6pt]
    ($(topR.north west)+(0,1.2ex)$) -- ($(botR.south west)+(0,-1.2ex)$);

\draw[gray,decorate,decoration={brace,mirror,amplitude=4pt}]
  ($(topR.south east)+(0.8em,-0.8ex)$) -- ($(topR.north east)+(0.8em,0.8ex)$)
    node[midway,right=0.9em,gray] {$\mathrm{tab}(\lambda_1,\dots,\lambda_n)$};

\draw[gray,decorate,decoration={brace,mirror,amplitude=4pt}]
  ($(botR.south east)+(0.8em,-0.8ex)$) -- ($(botR.north east)+(0.8em,0.8ex)$)
        node[midway,right=0.9em,gray]
    {$\mathrm{tab}(\ell-\mu_n,\mu_1-\mu_n,\ldots,\mu_{n-1}-\mu_n)$};
\end{tikzpicture}
}
\caption{Case 2: computing cocharge}
\label{fig:energy_case2}
\end{figure}
\end{proof}

The proof of Theorem \ref{lem:energy}, which gives an explicit formula for the energy, follows readily from this result.
\begin{proof}[Proof of Theorem \ref{lem:energy}]
We have
$H(\lambda \otimes \mu)=H^{\mathrm{rot}}_{\operatorname{rot}^{-1}(\mu),\lambda}$,
where
$\operatorname{rot}^{-1}(\mu)=(\mu_2+\ell-\mu_1,\ldots,\mu_n+\ell-\mu_1,\ell-\mu_1)$.
Applying Lemma~\ref{lem:energy_rot} with
$\operatorname{rot}^{-1}(\mu)$ in place of $\mu$ gives the desired formula.
\end{proof}

\begin{example}\label{ex:runningexample1_H_formula}
We continue Example~\ref{ex:runningexample1_Hrot}. The entry of $H$ in row $\mu=(2,1)$ and column $\lambda=(1,1)$ is $1$ in~\eqref{eq:H_Hrot_22}. We check the statement of Theorem~\ref{lem:energy}. We have $\mu_2-\lambda_1=1-1=0$ and $\mu_3-\lambda_2=0-1=-1$, so $j=2$. Thus
\begin{align}
H(\lambda\otimes\mu)=\max(\lambda_2-\mu_3,\ell-\mu_1)=\max(1-0,2-2)=1.
\end{align}
\end{example}

\begin{example}\label{ex:runningexample2_H_formula}
We continue Example~\ref{ex:runningexample2_Hrot}. If $\lambda = (i)$ and $\mu = (m)$, we have
$$\max(\lambda_j-\mu_{j+1},\ell - \mu_1)= \max(i, \ell -m)= H((i) \otimes (m)),$$
which is coherent with \eqref{eq:H1l}.
\end{example}

\subsection{Relating distance and energy}

Now we want to relate the energy $H(\lambda \otimes \mu)$ with the directed distance from $\lambda$ to $\mu$ in the crystal graph $\mathcal{B}_{n,\ell}^P$, i.e. the smallest number of edges in paths from $\lambda$ to $\mu$ in the graph. We start by proving Lemma \ref{lem:distance}, which gives an explicit formula for the directed distance in $\mathcal{B}_{n,\ell}^P$.

\begin{proof}[Proof of Lemma \ref{lem:distance}] Let $j\in\{1,\ldots,n\}$ be such that
$\lambda_j-\mu_j \geq \lambda_i-\mu_i$ for all
$i\in\{1,\ldots,n\}$. 
Write $m\coloneq\max\{0,\lambda_j-\mu_j\}$ for short.

A $0$-arrow decreases every coordinate by $1$ and an $i$-arrow increases the $i$-th coordinate by $1$, so a path from $\lambda$ to $\mu$ with $z$ arrows labelled $0$ has $z+\mu_i-\lambda_i\geq0$ arrows labelled $i$ for each $i\in\{1,\ldots,n\}$, giving a total length of $(n+1)z+|\mu|-|\lambda|$. Since we need to have $z+\mu_i-\lambda_i\geq0$ for all $i$, this yields in particular $z\geq m$. This proves that $d(\lambda,\mu)$ is at least the quantity stated in~\eqref{eq:distance}.

Now we show that there exists a path from $\lambda$ to $\mu$ whose length is the quantity stated in~\eqref{eq:distance}. First assume $m=0$. Then $\lambda\leq\mu$ coordinatewise; increase each part $\lambda_i$ of $\lambda$ to its final value $\mu_i$ in the order $i=1,\ldots,n$. 
The length of this path is $|\mu|-|\lambda|$, and its number of $0$-arrows is $z=0$. 
Now assume $m>0$. First increase the parts $\lambda_{j+1},\ldots,\lambda_n$ to $\mu_{j+1}+m,\ldots,\mu_n+m$, respectively (this is always possible, as for all $i \in \{j+1, \dots, n\}$, $\mu_i +m \leq \mu_j +m = \lambda_j \leq \ell$, so all the intermediate vertices lie in $\mathcal{V}_{n,\ell}$).
Then decrease all parts by $m$ using $m$ arrows labelled $0$ (which is also well-defined since the last coordinate is always at least $\mu_n$, and therefore non-negative).
Finally increase the first $j$ parts to $\mu_1,\ldots,\mu_j$ respectively (this is again possible because for all $i \in \{1, \dots, j\}$, $\lambda_i - m \leq \mu_i$):
\begin{align}
\lambda
\longrightarrow
(\lambda_1,\ldots,\lambda_j,\mu_{j+1}+m,\ldots,\mu_n+m)
\longrightarrow
(\lambda_1-m,\ldots,\lambda_{j}-m,\mu_{j+1},\ldots,\mu_n)
\longrightarrow
\mu.
\end{align}
The length of this path is 
\begin{align*}
&\bigl(\mu_{j+1}-\lambda_{j+1} + \cdots + \mu_{n}-\lambda_{n} + (n-j) m \bigr) + m + \bigl(\mu_1 - \lambda_1 + \cdots + \mu_{j}-\lambda_{j} +jm \bigr) \\
&= |\mu|-|\lambda|+(n+1)m,
\end{align*}
 which is the right-hand side of~\eqref{eq:distance}.
\end{proof}

\begin{example}\label{ex:runningexample1_distance}
We consider the perfect crystal $\mathcal{B}_{2,2}^P$. The directed distance from $\lambda=(2,2)$ to $\mu=(1,0)$ in Figure~\ref{fig:graph_B22_partition} is $3$. We check the statement of Lemma~\ref{lem:distance}. We have $\mu_1-\lambda_1=1-2=-1$ and $\mu_2-\lambda_2=0-2=-2$, so $j=2$. Thus
\begin{align}
d(\lambda,\mu)=|\mu|-|\lambda|+(n+1)\max(\lambda_2-\mu_2,0)=1-4+3\max(2-0,0)=3.
\end{align}
\end{example}

\begin{example}\label{ex:runningexample2_distance}
Consider the perfect crystal $\mathcal{B}_{1,\ell}^P$. One can see directly on Figure \ref{fig:graph_B1l_partition} that the distance between $(m)$ and $(i)$ is $|m-i|$.

From Lemma~\ref{lem:distance}, we also get
\begin{align}
d((m),(i))=i-m+2\max(m-i,0)=\max(m-i, i-m) = |m-i|.
\end{align}
\end{example}

We consider the dilation $\widetilde{H}= (\widetilde{H}_{\mu, \lambda})_{\mu, \lambda \in \mathcal{V}_{n,\ell}}$ of the matrix $H$, defined for all $\mu, \lambda \in \mathcal{V}_{n,\ell}$ by
\begin{align}\label{eq:dilated_H}
\widetilde{H}_{\mu,\lambda}\coloneq
(n+1)H(\lambda \otimes \mu)
+|\mu|
-|\lambda|-\ell.
\end{align}
We shall see that this matrix corresponds to the principal specialisation, and will be equal to the $\widetilde{M}$ of Examples \ref{ex:runningexample1_multi-grounded} and \ref{ex:runningexample2_multi-grounded} in the cases of $A_2^{(1)}$ level $2$ and $A_1^{(1)}$ level $\ell$, respectively.

\begin{example}\label{ex:runningexample1_Htilde}
We continue Example~\ref{ex:runningexample1_Hrot}. The matrices $H$ and $\widetilde{H}$ for $\B_{2,2}^P$, where rows are indexed by partitions $\mu$ and columns by $\lambda$, are given by
\begin{align}
H\,=\,\,\scalebox{0.8}{$
\renewcommand{\arraystretch}{1.15}
\setlength{\tabcolsep}{6.5pt}
\begin{array}{@{}c|cccccc@{}}
 & \scalebox{1}{$(0,0)$} & \scalebox{1}{$(1,0)$} & \scalebox{1}{$(1,1)$} & \scalebox{1}{$(2,0)$} & \scalebox{1}{$(2,1)$} & \scalebox{1}{$(2,2)$} \\ \hline
\scalebox{1}{$(0,0)$} & 2 & 2 & 2 & 2 & 2 & 2 \\
\scalebox{1}{$(1,0)$} & 1 & 1 & 1 & 2 & 2 & 2 \\
\scalebox{1}{$(1,1)$} & 1 & 1 & 1 & 1 & 1 & 2 \\
\scalebox{1}{$(2,0)$} & 0 & 1 & 1 & 2 & 2 & 2 \\
\scalebox{1}{$(2,1)$} & 0 & 0 & 1 & 1 & 1 & 2 \\
\scalebox{1}{$(2,2)$} & 0 & 0 & 1 & 0 & 1 & 2 \\
\end{array}
$},\hspace{3em}
\widetilde{H}\,=\,\,\scalebox{0.8}{$
\renewcommand{\arraystretch}{1.15}
\setlength{\tabcolsep}{6.5pt}
\begin{array}{@{}c|cccccc@{}}
 & \scalebox{1}{$(0,0)$} & \scalebox{1}{$(1,0)$} & \scalebox{1}{$(1,1)$} & \scalebox{1}{$(2,0)$} & \scalebox{1}{$(2,1)$} & \scalebox{1}{$(2,2)$} \\ \hline
\scalebox{1}{$(0,0)$} & 4 & 3 & 2 & 2 & 1 & 0 \\
\scalebox{1}{$(1,0)$} & 2 & 1 & 0 & 3 & 2 & 1 \\
\scalebox{1}{$(1,1)$} & 3 & 2 & 1 & 1 & 0 & 2 \\
\scalebox{1}{$(2,0)$} & 0 & 2 & 1 & 4 & 3 & 2 \\
\scalebox{1}{$(2,1)$} & 1 & 0 & 2 & 2 & 1 & 3 \\
\scalebox{1}{$(2,2)$} & 2 & 1 & 3 & 0 & 2 & 4 \\
\end{array}
$}.
\end{align}
Note that $\widetilde{H}$ is the matrix $\widetilde{M}$ of Example~\ref{ex:runningexample1_multi-grounded}.
\end{example}

\begin{example}\label{ex:runningexample2_Htilde}
We continue Example~\ref{ex:runningexample2_Hrot}. For all $m, i \in \{0, \dots, \ell\}$, we have
\begin{align}
\widetilde{H}_{(m),(i)}
&=2H((i) \otimes (m))+m-i-\ell\\
&=2\max(i,\ell-m)+m-i-\ell\\
&=\max(m+i-\ell,-m-i+ \ell)\\
&= |m+i-\ell|.
\end{align}
Note that $\widetilde{H}$ is the matrix $\widetilde{M}$ of Example~\ref{ex:runningexample2_multi-grounded}.
\end{example}

\begin{lemma}\label{lem:Hrot_distance}
For all $\lambda=(\lambda_1,\ldots,\lambda_n)$ and $\mu=(\mu_1,\ldots,\mu_n)$ in $\mathcal{V}_{n,\ell}$, we have
$$\widetilde{H}_{\operatorname{rot}(\mu),\lambda}= d(\lambda,\mu).$$
\end{lemma}
\begin{proof}
By definition,
\begin{align}
\widetilde{H}_{\operatorname{rot}(\mu),\lambda}
&=(n+1)H(\lambda \otimes \operatorname{rot}(\mu))+|\operatorname{rot}(\mu)|-|\lambda|-\ell
\\&=(n+1)H(\lambda \otimes \operatorname{rot}(\mu))+|\mu|-|\lambda| -(n+1) \mu_n.
\end{align}
By Theorem \ref{lem:energy}, 
\begin{align}
\widetilde{H}_{\operatorname{rot}(\mu),\lambda}
&=(n+1) \max(\lambda_j-(\mu_j-\mu_n),\ell - (\ell - \mu_n) ) +|\mu|-|\lambda| -(n+1) \mu_n,
\end{align}
where $j$ is such that $\lambda_j-\mu_j \geq \lambda_i-\mu_{i}$ for all $i \in \{1,\ldots,n\}$.
Thus
\begin{align}
\widetilde{H}_{\operatorname{rot}(\mu),\lambda}
&=(n+1) (\mu_n + \max(\lambda_j-\mu_j,0)) +|\mu|-|\lambda| -(n+1) \mu_n
\\&= d(\lambda, \mu),
\end{align}
by Lemma~\ref{lem:distance}.
\end{proof}

\subsection{Principal specialisation and grounded partitions}

\begin{lemma}\label{lem:grounded-multi-grounded-bijection}
Fix $n,\ell\geq1$ and $\lambda\in\mathcal{V}_{n,\ell}$, and let $t$ be the least positive integer such that $\operatorname{rot}^t(\lambda)=\lambda$. There is a size-preserving bijection between $\mathcal{C}^{\widetilde{H},=}_\lambda$ and
$\mathcal{P}^{\widetilde{H},=}_{(\lambda,\operatorname{rot}^{-1}(\lambda),\ldots,\operatorname{rot}^{-(t-1)}(\lambda))}$.
\end{lemma}
\begin{proof}
By Lemma \ref{lem:Hrot_distance}, $\widetilde{H}_{\nu,\mu}\geq0$ for all $\mu, \nu \in\mathcal{V}_{n,\ell}$, with $\widetilde{H}_{\nu,\mu}=0$ if and only if $\mu=\operatorname{rot}^{-1}(\nu)$.

Thus, for multi-grounded partitions in $\mathcal{P}^{\widetilde{H},=}_{(\lambda,\operatorname{rot}^{-1}(\lambda),\ldots,\operatorname{rot}^{-(t-1)}(\lambda))}$, the ground parts are all $0$.

Let $\Phi: \mathcal{C}^{\widetilde{H},=}_\lambda \longrightarrow \mathcal{P}^{\widetilde{H},=}_{(\lambda,\operatorname{rot}^{-1}(\lambda),\ldots,\operatorname{rot}^{-(t-1)}(\lambda))}$ be defined as follows.
Let $\pi=0_\lambda(k_1)_{\mu^{(1)}}\cdots(k_s)_{\mu^{(s)}} \in \mathcal{C}^{\widetilde{H},=}_\lambda$. Note that by definition of $\mathcal{C}^{\widetilde{H},=}_\lambda$, the integer $k_1$ is strictly positive and $\mu^{(1)} \neq \operatorname{rot}(\lambda)$. Let $r \in \{0, \dots, t-1\}$ be such that $r+s\equiv0\pmod t$, and let
\begin{align}
\Phi(\pi) = 0_{\operatorname{rot}^{-(t-1)}(\lambda)}\cdots0_{\operatorname{rot}^{-1}(\lambda)}0_{\lambda}\,
0_{\operatorname{rot}(\lambda)}\cdots0_{\operatorname{rot}^{r}(\lambda)}\,
(k_1)_{\operatorname{rot}^{r}(\mu^{(1)})}\cdots(k_s)_{\operatorname{rot}^{r}(\mu^{(s)})}.
\end{align}
The partition $\Phi(\pi)$ belongs to $\mathcal{P}^{\widetilde{H},=}_{(\lambda,\operatorname{rot}^{-1}(\lambda),\ldots,\operatorname{rot}^{-(t-1)}(\lambda))}$. Indeed, by definition of coloured partitions, $k_1$ is strictly positive, so the second sequence of $t$ parts cannot be equal to the first sequence of $t$ parts. Moreover, substituting the definition of $\operatorname{rot}$ in Theorem~\ref{lem:energy} gives $H(\operatorname{rot}(\nu) \otimes \operatorname{rot}(\mu))=H(\nu \otimes \mu)+\mu_n-\nu_n$, so by \eqref{eq:dilated_H}, for all $\mu=(\mu_1, \dots, \mu_n),\ \nu=(\nu_1, \dots, \nu_n) \in\mathcal{V}_{n,\ell}$,
\begin{align}\label{eq:rot_preserves_Htilde}
\widetilde{H}_{\operatorname{rot}(\mu),\operatorname{rot}(\nu)}
=(n+1)H(\nu \otimes \mu)+(n+1)(\mu_n-\nu_n)+\sum_{i=1}^{n}\operatorname{rot}(\mu)_i-\sum_{i=1}^{n}\operatorname{rot}(\nu)_i-\ell
=\widetilde{H}_{\mu,\nu}.
\end{align}

Finally, to show that the map $\Phi$ is indeed a bijection, let us describe its inverse $\Phi^{-1}: \mathcal{P}^{\widetilde{H},=}_{(\lambda,\operatorname{rot}^{-1}(\lambda),\ldots,\operatorname{rot}^{-(t-1)}(\lambda))} \longrightarrow \mathcal{C}^{\widetilde{H},=}_\lambda$. Let $\tilde{\pi} \in \mathcal{P}^{\widetilde{H},=}_{(\lambda,\operatorname{rot}^{-1}(\lambda),\ldots,\operatorname{rot}^{-(t-1)}(\lambda))}$. Then $\tilde{\pi}$ is either $0_{\operatorname{rot}^{-(t-1)}(\lambda)}\cdots0_{\operatorname{rot}^{-1}(\lambda)}0_{\lambda}$ or of the form
$$\tilde{\pi} = 0_{\operatorname{rot}^{-(t-1)}(\lambda)}\cdots0_{\operatorname{rot}^{-1}(\lambda)}0_{\lambda}\,
0_{\operatorname{rot}(\lambda)}\cdots0_{\operatorname{rot}^{r}(\lambda)}\,
(k_1)_{\operatorname{rot}^{r}(\mu^{(1)})}\cdots(k_s)_{\operatorname{rot}^{r}(\mu^{(s)})},$$
with $r \in \{0, \dots, t-1\}$ and $k_1 >0$. Indeed, in a multi-grounded partition, the ground parts cannot repeat. Given that $\widetilde{H}_{\nu,\mu}=0$ if and only if $\mu=\operatorname{rot}^{-1}(\nu)$, this fact implies that the first positive part $k_1$ appears among the second sequence of $t$ parts, with a colour $\operatorname{rot}^{r}(\mu^{(1)})$ different from $\operatorname{rot}^{r+1}(\lambda)$, where $\operatorname{rot}^{r}(\lambda)$ is the colour of the last zero part.

Thanks to this observation, it is now easy to check that $\Phi^{-1}$, mapping  $0_{\operatorname{rot}^{-(t-1)}(\lambda)}\cdots0_{\operatorname{rot}^{-1}(\lambda)}0_{\lambda}$ to  $0_{\lambda}$ and any other $\tilde{\pi} \in \mathcal{P}^{\widetilde{H},=}_{(\lambda,\operatorname{rot}^{-1}(\lambda),\ldots,\operatorname{rot}^{-(t-1)}(\lambda))}$ with the notation above to
$$\Phi^{-1}(\tilde{\pi})= 0_\lambda(k_1)_{\mu^{(1)}}\cdots(k_s)_{\mu^{(s)}} \in \mathcal{C}^{\widetilde{H},=}_\lambda$$
is indeed the inverse of $\Phi$.
\end{proof}

We need to express the weight of each vertex in $\mathcal{B}_{n,\ell}^P$ in terms of $\alpha_1, \dots, \alpha_n$, which we do using Lemma \ref{lem:alpha_in_terms_of_lambda}.
\begin{lemma}\label{lem:weights_partition_model}
For all $\nu=(\nu_1,\dots, \nu_n)\in\mathcal{V}_{n,\ell}$, setting $\nu_0=\ell$ and $\nu_{n+1}=0$, we have
$$\overline{\mathrm{wt}}(\nu)=\sum_{i=1}^n\left(\frac{(n+1-i)\ell}{n+1}-\nu_i\right)\alpha_i.$$
Here again, we consider that $\overline{P}$ is embedded in $P$ by taking the coefficient of $\alpha_0$ to be $0$.
\end{lemma}
\begin{proof}
Let $\nu=(\nu_1,\dots, \nu_n)\in\mathcal{V}_{n,\ell}$, and set $\nu_0=\ell$ and $\nu_{n+1}=0$. 
Then
\begin{align}
\overline{\mathrm{wt}}(\nu)
&=\varphi(\nu)-\varepsilon(\nu)
\qquad{\scriptstyle\textcolor{gray!60}{\text{by Corollary~\ref{cor:partition model}(iv)}}}
\\
&=\sum_{i=0}^{n}\varphi_i(\nu)\Lambda_i-\sum_{i=0}^{n}\varepsilon_i(\nu)\Lambda_i
\qquad{\scriptstyle\textcolor{gray!60}{\text{by \eqref{eq:epsilonphi}}}}
\\
&=\bigl(\nu_n-(\nu_0-\nu_1)\bigr)\Lambda_0+\sum_{i=1}^{n}\bigl((\nu_{i-1}-\nu_i)-(\nu_i-\nu_{i+1})\bigr)\Lambda_i
\qquad\textcolor{gray!60}{\begin{subarray}{l}
\text{by \eqref{eq:phi-eps}}
\end{subarray}}
\\
&=\ell(\Lambda_1-\Lambda_0)
-\sum_{i=1}^{n}\nu_i\bigl(2\Lambda_i-\Lambda_{i-1}-\Lambda_{i+1}\bigr)
\\
&=\ell(\Lambda_1-\Lambda_0)-\sum_{i=1}^{n}\nu_i\alpha_i.
\qquad{\scriptstyle\textcolor{gray!60}{\text{by Lemma \ref{lem:alpha_in_terms_of_lambda}}}} \label{eq:wt_Lambda_alpha}
\end{align}

We still need to express $\Lambda_1-\Lambda_0$ in terms of the simple roots. This is done as follows.
\begin{align}
\Lambda_1-\Lambda_0&=\frac{1}{n+1}\sum_{i=0}^{n}\bigl((\Lambda_1-\Lambda_0)-(\Lambda_{i+1}-\Lambda_i)\bigr)
\\
&=\frac{1}{n+1}\sum_{i=0}^{n}\sum_{k=1}^{i}\bigl((\Lambda_k-\Lambda_{k-1})-(\Lambda_{k+1}-\Lambda_k)\bigr)
\\
&=\frac{1}{n+1}\sum_{i=0}^{n}\sum_{k=1}^{i}(2\Lambda_k-\Lambda_{k-1}-\Lambda_{k+1})
\\
&=\frac{1}{n+1}\sum_{i=0}^{n}\sum_{k=1}^{i}\alpha_k
\qquad{\scriptstyle\textcolor{gray!60}{\text{by Lemma \ref{lem:alpha_in_terms_of_lambda}}}}
\\
&=\frac{1}{n+1}\sum_{k=1}^{n}(n+1-k)\alpha_k.
\end{align}

Combining this with \eqref{eq:wt_Lambda_alpha} yields the desired result.
\end{proof}

\begin{lemma}\label{lem:F1}
Fix $n,\ell\geq1$ and $\lambda=(\lambda_1,\dots, \lambda_n)\in\mathcal{V}_{n,\ell}$, and let
$\Lambda=\varphi(\lambda)
=\Lambda_{(\lambda_n,\ell-\lambda_1,\lambda_1-\lambda_2,\ldots,
\lambda_{n-1}-\lambda_n)}$. Then
\begin{align}
\sum_{\pi\in\mathcal{C}^{\widetilde{H},=}_\lambda}q^{|\pi|}
=\mathrm{F}_1\left(e^{-\Lambda}\operatorname{ch}L(\Lambda)\right).
\end{align}
\end{lemma}

\begin{proof}
We want to compute the principal specialisation (which maps $e^{-\alpha_i}$ to $q$ for all $i \in \{0, \dots, n\}$) in Theorem \ref{th:DK_for_An1}.

As $\delta=\alpha_0+\alpha_1+\cdots+\alpha_n$, we have
\begin{align}
\mathrm{F}_1\bigl(e^{-\delta/D}\bigr)=q^{(n+1)/D}.
\label{eq:F1-delta}
\end{align}
Moreover, by Lemma \ref{lem:weights_partition_model}, for all $\nu=(\nu_1,\dots, \nu_n)\in \mathcal{V}_{n,\ell}$,
\begin{align}
\mathrm{F}_1\bigl(e^{\overline{\mathrm{wt}}(\nu)}\bigr)
&=\mathrm{F}_1\Bigl(e^{\sum_{i=1}^{n}((n+1-i)\ell/(n+1)-\nu_i)\alpha_i}\Bigr)
\\
&=\mathrm{F}_1\Bigl(\prod_{i=1}^{n}\bigl(e^{-\alpha_i}\bigr)^{\nu_i-(n+1-i)\ell/(n+1)}\Bigr)
\\
&=\prod_{i=1}^{n}q^{\nu_i-(n+1-i)\ell/(n+1)}
\qquad{\scriptstyle\textcolor{gray!60}{\text{as $\mathrm{F}_1(e^{-\alpha_i})=q$ for all $i\in \{0, \dots, n \}$}}}
\\
&=q^{|\nu|-\ell\sum_{i=1}^{n}(n+1-i)/(n+1)}
\\
&=q^{|\nu|-n\ell/2}
\qquad{\scriptstyle\textcolor{gray!60}{\text{as $\sum_{i=1}^{n}(n+1-i)=\frac{n(n+1)}{2}$}}}.
\label{eq:F1-values}
\end{align}

Thus, in terms of partitions, the principal specialisation maps 
$$\pi=(k_0)_{\nu^{(0)}} \ldots (k_{m-1})_{\nu^{(m-1)}} \in \mathcal{P}^{DH_{\Lambda},=}_{(\lambda,\operatorname{rot}^{-1}(\lambda),\ldots,\operatorname{rot}^{-(t-1)}(\lambda))}$$
to
$$\widetilde{\pi}\coloneq (\widetilde{k}_0)_{\nu^{(0)}} \ldots (\widetilde{k}_{m-1})_{\nu^{(m-1)}},$$
where for all $s \in \{0, \dots, m-1\}$,
$$\widetilde{k}_s =\frac{n+1}{D}k_s+|\nu^{(s)}|-\frac{n\ell}{2}.$$

Note that by definition, the map $\pi \mapsto \widetilde{\pi}$ is injective.

Before dilation, the difference between two consecutive parts $(k_{s-1})_{\nu^{(s-1)}}$ and $(k_{s})_{\nu^{(s)}}$ was 
\begin{align}
\label{eq:diff_before_dil}
k_s-k_{s-1}
&=D H_{\Lambda}(\nu^{(s-1)} \otimes \nu^{(s)}) = D H(\nu^{(s-1)} \otimes \nu^{(s)})-\frac{D}{t}\sum_{k=0}^{t-1}H(g_{k+1}\otimes g_k).
\end{align}
Thus, after dilation it becomes
\begin{align}
\widetilde{k}_s-\widetilde{k}_{s-1}
&= \frac{n+1}{D}k_s +|\nu^{(s)}|-\frac{n\ell}{2} - \big( \frac{n+1}{D}k_{s-1} +|\nu^{(s-1)}|-\frac{n\ell}{2} \big)\\
&= (n+1) H(\nu^{(s-1)} \otimes \nu^{(s)}) -\frac{n+1}{t}\sum_{k=0}^{t-1}H(g_{k+1} \otimes g_k) +|\nu^{(s)}| -|\nu^{(s-1)}| \qquad{\scriptstyle\textcolor{gray!60}{\text{ by \eqref{eq:diff_before_dil} }}}\\
&=\widetilde{H}_{\nu^{(s)},\nu^{(s-1)}}+\ell-\frac1t\sum_{k=0}^{t-1}\bigl(\widetilde{H}_{g_k,g_{k+1}}+\ell\bigr)
\qquad{\scriptstyle\textcolor{gray!60}{\text{by \eqref{eq:dilated_H}}}}
\\
&=\widetilde{H}_{\nu^{(s)},\nu^{(s-1)}}
\qquad{\scriptstyle\textcolor{gray!60}{\text{by Lemma \ref{lem:Hrot_distance}, as }g_k=\operatorname{rot}(g_{k+1}),\text{ we have }\widetilde{H}_{g_k,g_{k+1}}=0\text{ for all }k\in\{0,\ldots,t-1\}}}.
\end{align}

Moreover, we have
\begin{align}
\sum_{s=0}^{t-1}\widetilde{k}_s
=\frac{n+1}{D}\sum_{s=0}^{t-1}k_s+\sum_{s=0}^{t-1}\Bigl(|g_s|-\frac{n\ell}{2}\Bigr)
=0.
\end{align}
Indeed, the first sum is $0$ by Definition~\ref{def:multi-grounded partitions}, and each summand of the second is the exponent of $q$ in $\mathrm{F}_1\bigl(e^{\overline{\mathrm{wt}}(g_s)}\bigr)$ by \eqref{eq:F1-values}, where $\sum_{s=0}^{t-1}\overline{\mathrm{wt}}(g_s)=0$.

Finally, the injectivity of $k_s\mapsto\widetilde{k}_s$ for fixed $\nu^{(s)}$ implies that
\begin{align}
\bigl((\widetilde{k}_t,\nu^{(t)}),\ldots,(\widetilde{k}_{2t-1},\nu^{(2t-1)})\bigr)
&\neq
\bigl((0,\nu^{(0)}),\ldots,(0,\nu^{(t-1)})\bigr).
\end{align}
Hence $\widetilde{\pi}\in \mathcal{P}^{\widetilde{H},=}_{(\lambda,\operatorname{rot}^{-1}(\lambda),\ldots,\operatorname{rot}^{-(t-1)}(\lambda))}$.

Moreover, any $\widetilde{\pi}' \in  \mathcal{P}^{\widetilde{H},=}_{(\lambda,\operatorname{rot}^{-1}(\lambda),\ldots,\operatorname{rot}^{-(t-1)}(\lambda))}$ is the image of a partition $\pi' \in \mathcal{P}^{DH_{\Lambda},=}_{(\lambda,\operatorname{rot}^{-1}(\lambda),\ldots,\operatorname{rot}^{-(t-1)}(\lambda))}$, which has the same colour sequence as $\widetilde{\pi}'$ (in $\mathcal{P}^{DH_{\Lambda},=}_{(\lambda,\operatorname{rot}^{-1}(\lambda),\ldots,\operatorname{rot}^{-(t-1)}(\lambda))}$, multi-grounded partitions are fully determined by their colour sequence).

Thus the map $\pi \mapsto \widetilde{\pi}$ induced by the principal specialisation is a (non size-preserving) bijection between $\mathcal{P}^{DH_{\Lambda},=}_{(\lambda,\operatorname{rot}^{-1}(\lambda),\ldots,\operatorname{rot}^{-(t-1)}(\lambda))}$ and $\mathcal{P}^{\widetilde{H},=}_{(\lambda,\operatorname{rot}^{-1}(\lambda),\ldots,\operatorname{rot}^{-(t-1)}(\lambda))}$.

Therefore, by Theorem \ref{th:DK_for_An1},
\begin{align}\label{eq:F1-start}
\mathrm{F}_1\left(e^{-\Lambda}\operatorname{ch}L(\Lambda)\right)
=\mathrm{F}_1\left(\sum_{\pi \in \mathcal{P}^{DH_{\Lambda},=}_{(\lambda,\operatorname{rot}^{-1}(\lambda),\ldots,\operatorname{rot}^{-(t-1)}(\lambda))}} C(\pi) e^{-\delta|\pi|/D}\right)
=\sum_{\widetilde{\pi} \in \mathcal{P}^{\widetilde{H},=}_{(\lambda,\operatorname{rot}^{-1}(\lambda),\ldots,\operatorname{rot}^{-(t-1)}(\lambda))}}q^{|\widetilde{\pi}|}.
\end{align}
Combining this with Lemma \ref{lem:grounded-multi-grounded-bijection} gives the desired result.
\end{proof}

We are now ready to prove our main character formulas (Theorem~\ref{th:summary_char}).
\begin{proof}[Proof of Theorem~\ref{th:summary_char}]
Let us start with \eqref{eq:char1}. 
By Lemma \ref{lem:Hrot_distance} and \eqref{eq:rot_preserves_Htilde}, for all $\mu, \nu \in\mathcal{V}_{n,\ell}$ and all $j \in \Z$,
\begin{align}
\Delta(\mu,\nu) 
&=\widetilde{H}_{\operatorname{rot}(\mu),\nu}\\
&=\widetilde{H}_{\operatorname{rot}^{j}(\mu),\operatorname{rot}^{j-1}(\nu)}.
\end{align}
Thus the map
\begin{align}
\label{eq:bij_rot}
\begin{array}{rcl}
\mathcal{C}^{\Delta,=}_{\lambda}&\longrightarrow &\mathcal{C}^{\widetilde{H},=}_{\lambda}\\
0_\lambda(k_1)_{c_1}\cdots(k_s)_{c_s}&\longmapsto & 0_{\operatorname{rot}^{-1}(\lambda)}(k_1)_{c_1}(k_2)_{\operatorname{rot}(c_2)}\cdots(k_s)_{\operatorname{rot}^{s-1}(c_s)}
\end{array}
\end{align}
is a weight-preserving bijection.

Lemma~\ref{lem:F1} with $\operatorname{rot}^{-1}(\lambda)$ in place of $\lambda$ yields
\begin{align}
\mathrm{F}_1\left(e^{-\Lambda}\operatorname{ch}L(\Lambda)\right) =\sum_{\pi\in\mathcal{C}^{\widetilde{H},=}_{\operatorname{rot}^{-1}(\lambda)}}q^{|\pi|},
\end{align}
where $\Lambda=\varphi(\operatorname{rot}^{-1}(\lambda))= (\ell - \lambda_1) \Lambda_0 + (\lambda_1-\lambda_2) \Lambda_1 + \cdots + (\lambda_{n-1}-\lambda_n) \Lambda_{n-1}+ \lambda_n \Lambda_n.$

Combining this with the bijection \eqref{eq:bij_rot} gives
\begin{align}
\mathrm{F}_1\left(
e^{-\Lambda_{(\ell-\lambda_1,\lambda_1-\lambda_2,\ldots,
\lambda_{n-1}-\lambda_n,\lambda_n)}}
\operatorname{ch}L\left(
\Lambda_{(\ell-\lambda_1,\lambda_1-\lambda_2,\ldots,
\lambda_{n-1}-\lambda_n,\lambda_n)}
\right)
\right) = \sum_{\pi\in\mathcal{C}^{\Delta,=}_{\lambda}}q^{|\pi|}.
\end{align}

Finally, we are exactly in the case of Remark \ref{rk:grounded_coloured} where grounded and coloured partitions are the same, so 
$$\mathcal{C}^{\Delta,=}_{\lambda} = \mathcal{P}^{\Delta,=}_{(\lambda)}$$
and \eqref{eq:char1} is proved.

\medskip
Now let us deduce \eqref{eq:char2} from \eqref{eq:char1}.
By Lemma \ref{lem:exact-nonexact} with $u=1$, there is a weight-preserving bijection between $\mathcal{P}^{\Delta,\geq}_{(\lambda)}$ and $\mathcal{P}^{\Delta,=}_{(\lambda)} \times \mathcal{P}$, where $\mathcal{P}$ is simply the set of integer partitions. Thus
$$\sum_{\pi\in\mathcal{P}^{\Delta,\geq}_{(\lambda)}}q^{|\pi|}
= \frac{1}{(q;q)_{\infty}} \sum_{\pi\in\mathcal{P}^{\Delta,=}_{(\lambda)}}q^{|\pi|},$$
and the result follows directly from \eqref{eq:char1}.

\medskip
Finally, \eqref{eq:char3} follows from \eqref{eq:char1} in the same way using Lemma \ref{lem:exact-nonexact} with $u=n+1$.
\end{proof}

\section{Connection with Cylindric Partitions}
\label{sec:conn-with-cylindr}
In this section, we construct an explicit size-preserving bijection
between cylindric partitions and the grounded partitions $^{(n+1)}\mathcal{P}^{\Delta,\geq}_{(\lambda)}$. We show that this bijection maps tight cylindric partitions to the grounded partitions with exact differences $\mathcal{P}^{\Delta,=}_{(\lambda)}$.

We recall the definition of cylindric partitions from the introduction and illustrate it on an example.
\begin{definition}\label{def:1}
  Let \( n,\ell \geq 1 \) and let \( \xi = (\xi_0, \dots, \xi_n) \) be
  a weak composition of $\ell$. A \emph{cylindric partition with
    profile \( \xi \)} is an \( (n+1) \)-tuple of partitions
  \( \pi = (\pi^{(1)}, \dots, \pi^{(n+1)}) \) such that
  \begin{itemize}
  \item \( \pi^{(i)}_j \geq \pi^{(i+1)}_{j+\xi_i} \) for
    \( 1 \leq i \leq n \) and \( j \geq 1 \), and
  \item \( \pi^{(n+1)}_j \geq \pi^{(1)}_{j+\xi_0} \) for \( j \geq 1 \).
  \end{itemize}
Figure~\ref{fig:cylindric_ex} illustrates the defining inequalities.  
  
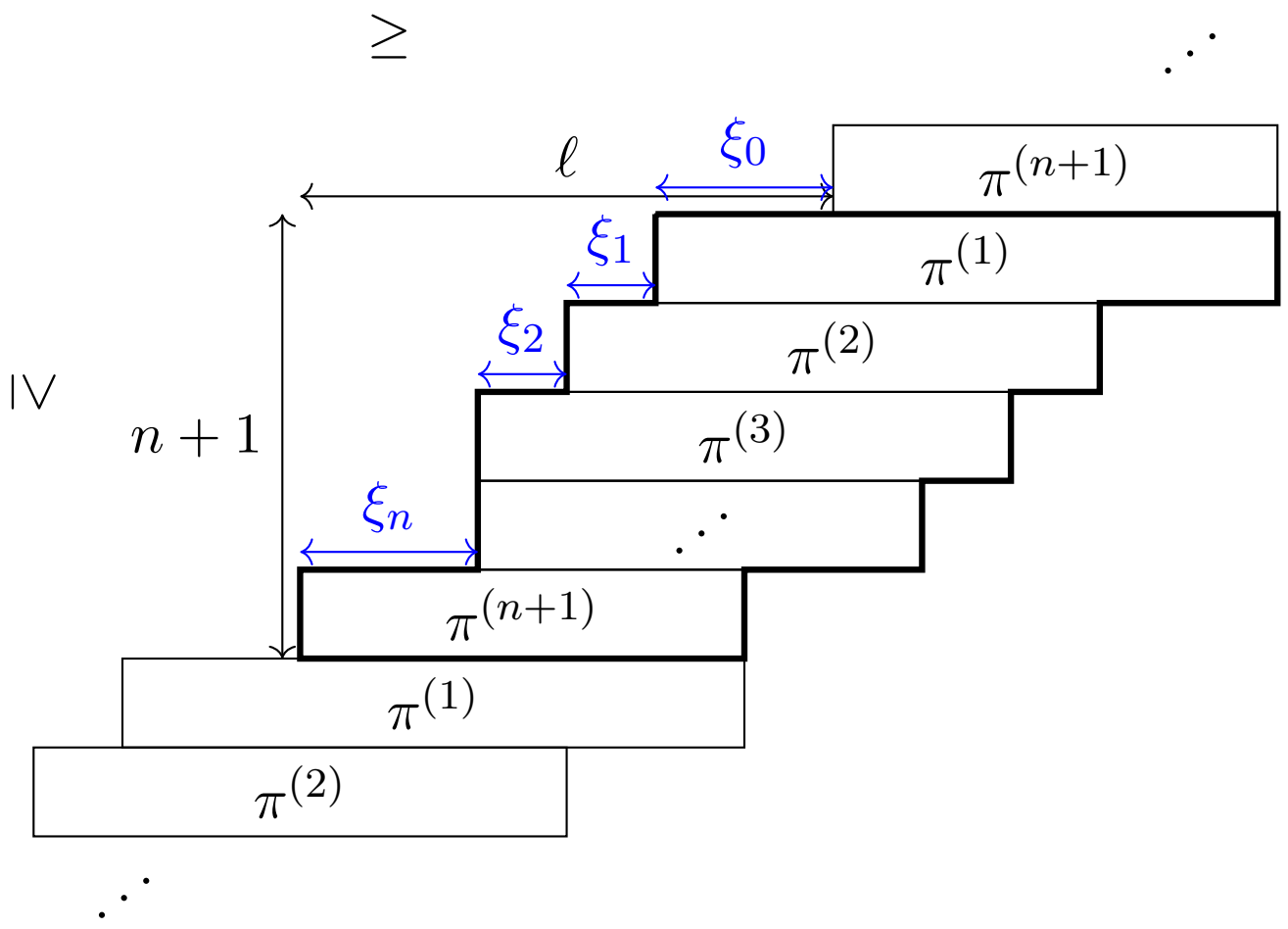
\begin{figure}
  \centering
  \begin{tikzpicture}[scale = .6]
    \node at (6,3) {\( \iddots \)};
    \draw (2,1) rectangle (7,2);
    \node at (4.5,1.5) {$\pi^{(n+1)}$};
    \draw (0,0) rectangle (7,1);
    \node at (3.5,0.5) {$\pi^{(1)}$};
    \draw (-1,-1) rectangle (5,0);
    \node at (2,-0.5) {$\pi^{(2)}$};
    \draw (-2,-2) rectangle (4,-1);
    \node at (1,-1.5) {$\pi^{(3)}$};
    \draw (-2,-3) rectangle (3,-2);
    \node at (0.5,-2.4) {$\iddots$};
    \draw (-4,-4) rectangle (1,-3);
    \node at (-1.5,-3.5) {$\pi^{(n+1)}$};
    \draw[very thick, black] (0,1) -- (7,1) -- +(0,-1) -- (5,0) -- +(0,-1) -- (4,-1) -- +(0,-1) -- (3,-2) -- +(0,-1) -- (1,-3)  -- +(0,-1) -- (-4,-4) -- +(0,1) -- (-2,-3) -- +(0,1) -- (-2,-2) -- +(0,1) -- (-1,-1) -- +(0,1) -- (0,0) -- +(0,1);
    \draw (-6,-5) rectangle (1,-4);
    \node at (-2.5,-4.5) {$\pi^{(1)}$};
    \draw (-7,-6) rectangle (-1,-5);
    \node at (-4,-5.5) {$\pi^{(2)}$};
    \node at (-6,-6.5) {\( \iddots \)};
    \node at (-3,3) {\( \geq \)};
    \node[rotate = -90] at (-7,-1) {\( \geq \)};
    \draw[<->] (-4,1.2) to node[midway,above] {$\ell$} (2,1.2);
    \draw[<->,blue] (0,1.3) to node[midway,above] {$\xi_0$} (2,1.3);
    \draw[<->,blue] (-1,0.2) to node[midway,above] {$\xi_1$} (0,.2);
    \draw[<->,blue] (-2,-1+.2) to node[midway,above] {$\xi_2$} (-1,-1+.2);
    \draw[<->,blue] (-4,-3+.2) to node[midway,above] {$\xi_n$} (-2,-3+.2);
    \draw[<->] (-4.2,-4) to node[midway,left] {$n+1$} (-4.2,1);
  \end{tikzpicture}
  \caption{A cylindric partition of profile \((\xi_0,\dots,\xi_n)\), where \(\ell=\xi_0+\cdots+\xi_n\).}
  \label{fig:cylindric_ex}
\end{figure}  
  
  We write \(\mathcal{CYL}_\xi\) for the set of cylindric partitions
  of profile \(\xi\). For \(\pi\in\mathcal{CYL}_\xi\), its size \(|\pi|\)
  is defined to be the sum \( \sum_{ i=1 }^{n+1} |\pi^{(i)}| \) of its entries. Let
  \(\max(\pi)\) denote its largest entry, with \(\max(\pi)=0\) for the
  empty cylindric partition.
\end{definition}

\begin{example}
\label{exa0}
 Figure~\ref{fig:colored_partition_from_cylindric_partiton} represents the cylindric partition \( \pi = ((4,4,3,2,1,1),(5,4,4,2,2,1,1),(4,4,4,3,2,1)) \) of profile \( (0,1,1) \). Its size and maximal entry are \(|\pi|= 52\) and \( \max(\pi) = 5 \), respectively.

  \begin{figure}
    \centering
    \begin{tikzpicture}[scale = .6]
      \newcommand{\tabrow}[2]{
        \begin{scope}[shift={#1}]
          \foreach \entry [count=\i from 0] in {#2} {
            \draw (\i,0) rectangle ++(1,1);
            \node at ({\i+0.5},0.5) {$\entry$};
          }
        \end{scope}
      }
      \tabrow{(0,1)}{4,4,4,3,2,1}
      \tabrow{(0,0)}{4,4,3,2,1,1}
      \tabrow{(-1,-1)}{5,4,4,2,2,1,1}
      \tabrow{(-2,-2)}{4,4,4,3,2,1}
      \draw[very thick] (0,1) -- (6,1) -- (6,-1) -- (4,-1) -- (4,-2) -- (-2,-2) -- (-2,-1) -- (-1,-1) -- (-1,0) -- (0,0) -- (0,1);
      \tabrow{(-2,-3)}{4,4,3,2,1,1}
      \node at (5,3) {\( \iddots \)};
      \node at (-1,-3.5) {\( \iddots \)};
    \end{tikzpicture}
    \caption{A cylindric partition \( ((4,4,3,2,1,1),(5,4,4,2,2,1,1),(4,4,4,3,2,1)) \) of profile \( (0,1,1) \).}
    \label{fig:colored_partition_from_cylindric_partiton}
  \end{figure}
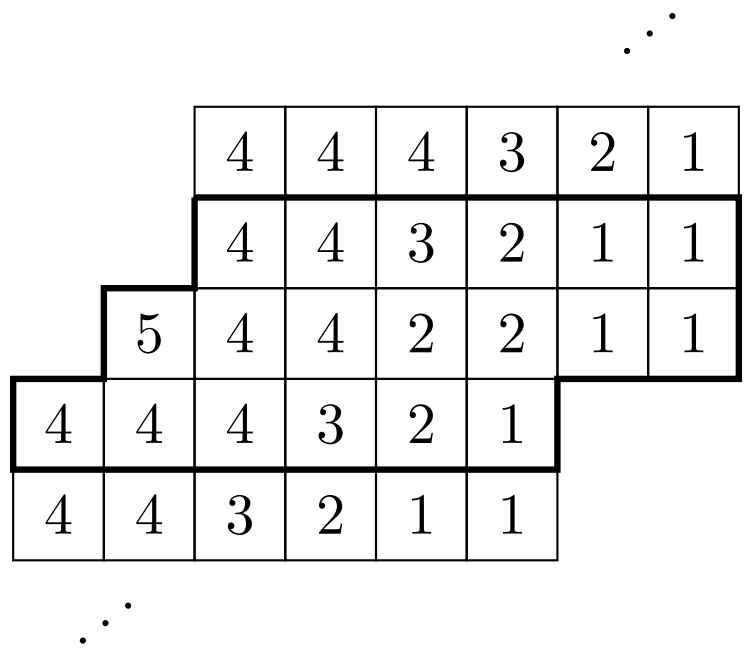
\end{example}

\begin{definition}
Let $\lambda$ and $\mu$ be two partitions such that the Young diagram of $\mu$ is included in the Young diagram of $\lambda$. The \emph{skew diagram} $\lambda/\mu$ is the diagram obtained after removing the boxes of the Young diagram of $\mu$ from the top-left corner of the Young diagram of $\lambda$. The partition $\mu$ is called the \emph{inner shape} and $\lambda$ is called the \emph{outer shape}.
\end{definition}

Let $n, \ell \geq 1$ and let \( \xi = (\ell-\lambda_1,\lambda_1-\lambda_2,\ldots,
\lambda_{n-1}-\lambda_n,\lambda_n) \) be a weak composition of
$\ell \geq 1$, where \(\lambda\in\mathcal{V}_{n,\ell}\). We now define a map \( \Psi \) on $\mathcal{CYL}_\xi$.

 Let $\pi$ be a cylindric partition with profile \( \xi \) such that
  \(\max(\pi)=m\).

For all \( 0 \leq h \leq m \), let \( \rho^{(h)} \) be the skew diagram
with inner shape \( \lambda \) consisting of the cells of \( \pi \)
whose entries are at least \( m+1-h \). More precisely, setting
\(\lambda_{n+1}=0\), define the outer shape
\(\sigma^{(h)}=(\sigma_1^{(h)},\dots,\sigma_{n+1}^{(h)})\) by
\[
  \sigma_r^{(h)} =\lambda_r+|\{j\geq1:\pi_j^{(r)}\geq m+1-h\}| \quad (1 \leq r \leq n+1).
\]
Then \(\rho^{(h)}=\sigma^{(h)}/\lambda\), that is,
\[
  \rho^{(h)} =\{(r,s)\in\Z^2:1\leq r\leq n+1,\ \lambda_r<s\leq\sigma_r^{(h)}\}.
\]
These diagrams are nested:
\[
  \rho^{(0)} \subseteq \rho^{(1)} \subseteq \dots \subseteq \rho^{(m)}.
\]
In particular, \( \rho^{(0)} \) is the empty skew diagram with inner
shape \( \lambda \) and outer shape
\( (\lambda_1, \dots, \lambda_n, 0) \).

From these diagrams, we construct the coloured partition $\Psi(\pi) = (0_\lambda,(k_1)_{\nu^{(1)}}, \dots, (k_m)_{\nu^{(m)}})$
 as follows. For all \( 0 \leq h \leq m \),
\begin{itemize}
\item \( k_h= |\rho^{(h)}| \);
\item \(\nu^{(h)} = (\sigma^{(h)}_1-\sigma^{(h)}_{n+1}, \dots, \sigma^{(h)}_n - \sigma^{(h)}_{n+1}) \).
\end{itemize}
Thus \(k_0=0\) and \(\nu^{(0)}=\lambda\).
If $\pi$ is the empty cylindric partition, then $\Psi(\pi) = (0_\lambda)$.

\begin{example}\label{exa:1}
Let $\pi$ be the cylindric partition from Example \ref{exa0}. It is of profile $\xi=(0,1,1)$, which can be written $\xi=(2-\lambda_1,\lambda_1-\lambda_2,\lambda_2)$ with $\lambda=(2,1)$.

The skew diagrams \( \rho^{(0)}, \dots, \rho^{(5)} \) are given by
  \ytableausetup{boxsize=1em}
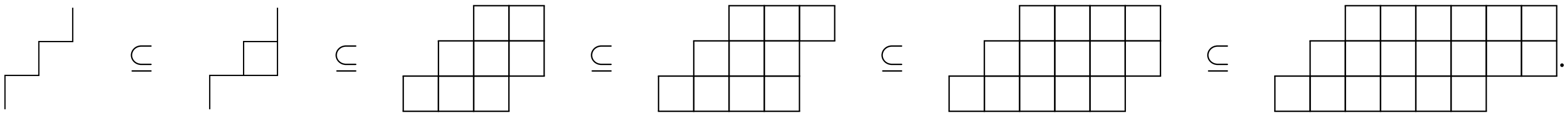
  \[
    \vcenter{\hbox{
        \begin{tikzpicture}[x=1em, y=1em]
          \draw (0,0) -- (0,1) -- (1,1) -- (1,2) -- (2,2) -- (2,3);
        \end{tikzpicture}
      }}
    \quad\subseteq\quad
    \vcenter{\hbox{
        \begin{tikzpicture}[x=1em, y=1em]
          \draw (0,0) -- (0,1) -- (1,1) -- (1,2) -- (2,2) -- (2,3);
          \draw (1,1) -- (2,1) -- (2,2);
        \end{tikzpicture}
      }}
    \quad\subseteq\quad
    \ydiagram{2+2,1+3,0+3} \quad\subseteq\quad
    \ydiagram{2+3,1+3,0+4} \quad\subseteq\quad
    \ydiagram{2+4,1+5,0+5} \quad\subseteq\quad
    \ydiagram{2+6,1+7,0+6}.
  \]
Their outer shapes are
$$\sigma^{(0)}=(2,1,0), \quad \sigma^{(1)}=(2,2,0), \quad \sigma^{(2)}=(4,4,3), \quad \sigma^{(3)}=(5,4,4), \quad \sigma^{(4)}=(6,6,5), \quad \sigma^{(5)}=(8,8,6).$$
Their sizes are
  \[
    |\rho^{(0)}| = 0, \quad |\rho^{(1)}| = 1, \quad |\rho^{(2)}| = 8,
    \quad |\rho^{(3)}| = 10, \quad |\rho^{(4)}| = 14, \quad |\rho^{(5)}| = 19.
  \]

 Computing the $\nu^{(h)}$'s from the outer shape of each \( \rho^{(h)} \) gives
  \[
    \nu^{(0)}=(2,1), \quad \nu^{(1)}=(2,2), \quad \nu^{(2)}=(1,1), \quad \nu^{(3)}=(1,0), \quad \nu^{(4)}=(1,1), \quad \nu^{(5)}=(2,2).
  \]
Hence the image of \( \pi \) is the coloured partition
  \(\Psi(\pi)= (0_{(2,1)}, 1_{(2,2)}, 8_{(1,1)}, 10_{(1,0)}, 14_{(1,1)}, 19_{(2,2)}) \).
\end{example}

In other words and more formally, $\Psi$ is defined as follows.

\begin{definition}\label{def:map_Psi}
  Let \(n,\ell\geq1\), let \( \xi = (\ell-\lambda_1,\lambda_1-\lambda_2,\ldots,
\lambda_{n-1}-\lambda_n,\lambda_n) \) be a weak
  composition of \(\ell\) and let \(\pi\in\mathcal{CYL}_\xi\) with
  \(\max(\pi)=m\). Then the image of $\pi$ by the map \( \Psi \) is
  \[
    \Psi(\pi) = (0_\lambda,(k_1)_{\nu^{(1)}}, \dots, (k_m)_{\nu^{(m)}}),
  \]
  where \(k_0=0\), \(\nu^{(0)}=\lambda\), and for all \( 1 \leq h \leq m \),
  \begin{align*}
    k_h
    &= \sum_{ i=1 }^{ n+1 } |\{j \geq 1 : \pi_j^{(i)} \geq m+1-h \}|, \\
    \nu^{(h)}
    &= (\nu_1^{(h)}, \dots, \nu_n^{(h)}) \quad \text{with} \quad
      \nu_i^{(h)} = \lambda_i + |\{j \geq 1 : \pi_j^{(i)} \geq m+1-h \}| - |\{j \geq 1 : \pi_j^{(n+1)} \geq m+1-h\}|.
  \end{align*}
\end{definition}

Now we show that $\Psi$ is a bijection
from the set \(\mathcal{CYL}_\xi\) of cylindric partitions to the set
\(^{(n+1)}\mathcal{P}^{\Delta,\geq}_{(\lambda)}\) of grounded partitions.

Recall that \(^{(n+1)}\mathcal{P}^{\Delta,\geq}_{(\lambda)}\) is the
set of grounded partitions
\( (0_\lambda,(k_1)_{\nu^{(1)}}, \dots, (k_m)_{\nu^{(m)}}) \)
such that \(\nu^{(h)} \in \mathcal{V}_{n,\ell}\) for all
\( 1 \leq h \leq m \), $(k_1)_{\nu^{(1)}} \neq 0_\lambda$ if $m>0$, and
\begin{equation}\label{eq:cyl-gap}
  k_h - k_{h-1} = d(\nu^{(h-1)}, \nu^{(h)}) + (n+1)e_h, \quad e_h \in \Z_{\geq 0},\quad 1\leq h\leq m,
\end{equation}
with \( k_0 = 0 \) and \( \nu^{(0)} = \lambda \). If \(m>0\), then by
\eqref{eq:cyl-gap}, \(k_1\) could be equal to \(0\) only if
\(\nu^{(1)}\) was equal to \(\lambda\), so the condition
\((k_1)_{\nu^{(1)}} \neq 0_\lambda\) implies \(k_1 \geq 1\). For
\(m=0\), the only partition is \((0_\lambda)\).

We are now able to state this more explicit version of Theorem \ref{th:bij}.
\begin{theorem}\label{thm:bijection_cPar_gPar}
  Let \( n,\ell \geq 1 \) and  \( \lambda = (\lambda_1, \dots, \lambda_n) \in \mathcal{V}_{n,\ell} \).  Let \( \xi = (\ell-\lambda_1,\lambda_1-\lambda_2,\ldots,
\lambda_{n-1}-\lambda_n,\lambda_n)\). Then the map \( \Psi \) of
  Definition~\ref{def:map_Psi} gives a size-preserving bijection
  \[
    \Psi : \mathcal{CYL}_\xi \to ^{(n+1)}\mathcal{P}^{\Delta,\geq}_{(\lambda)}.
  \]
  Moreover, for every \(\pi\in\mathcal{CYL}_\xi\), the number of
  non-zero parts of \(\Psi(\pi)\) is equal to \(\max(\pi)\).
\end{theorem}
\begin{proof}
  Let \(\pi\in\mathcal{CYL}_\xi\) with \(\max(\pi)=m\), and set
  \(\lambda_{n+1}=0\). Let \(\rho^{(0)},\dots,\rho^{(m)}\) be the
  skew diagrams with outer shapes \(\sigma^{(0)},\dots,\sigma^{(m)}\) defined as above.
  
  The cylindric inequalities give
  \(\sigma_1^{(h)}\geq\cdots\geq\sigma_{n+1}^{(h)}\) and
  \(\sigma_1^{(h)}-\sigma_{n+1}^{(h)}\leq \ell\). Hence for all \( 1 \leq h \leq m \),
  \(\nu^{(h)} \in \mathcal{V}_{n,\ell}\).

  Since \( k_h=|\nu^{(h)}|+(n+1)\sigma_{n+1}^{(h)}-|\lambda| \),
  \begin{align*}
    k_h - k_{h-1}
    &= |\nu^{(h)}| - |\nu^{(h-1)}| + (n+1)(\sigma_{n+1}^{(h)} - \sigma_{n+1}^{(h-1)}) \\
    &= d(\nu^{(h-1)}, \nu^{(h)}) + (n+1)\left(\sigma_{n+1}^{(h)} - \sigma_{n+1}^{(h-1)} - \max_{1 \leq j \leq n}(\nu_j^{(h-1)} - \nu_j^{(h)},0)\right).
  \end{align*}
Still using the fact that
  \( \sigma_i^{(h)} \geq \sigma_i^{(h-1)} \), we have for all \(1 \leq i \leq n \),
\begin{equation}
\label{eq:nu_alpha}
    \sigma_{n+1}^{(h)}-\sigma_{n+1}^{(h-1)}
    \geq  \sigma_{n+1}^{(h)}-\sigma_{n+1}^{(h-1)} +\sigma_i^{(h-1)} - \sigma_i^{(h)}
    = 
    \nu_i^{(h-1)}-\nu_i^{(h)}.
\end{equation}

  Thus,
  \begin{equation}\label{eq:e_h}
    e_h := \sigma_{n+1}^{(h)} - \sigma_{n+1}^{(h-1)} - \max_{1 \leq j \leq
      n}(\nu_j^{(h-1)} - \nu_j^{(h)},0) \in \Z_{\geq 0},
  \end{equation}
  and hence \(k_h - k_{h-1}\) satisfies the condition of
  \eqref{eq:cyl-gap}. Moreover, if \(m>0\), then by definition \(k_1\)
  is strictly positive. Thus,
  \(\Psi(\pi) \in ^{(n+1)}\mathcal{P}^{\Delta,\geq}_{(\lambda)}\).
  \smallskip

  Let us now describe the inverse map. Let
  \((0_\lambda,(k_1)_{\nu^{(1)}}, \dots, (k_m)_{\nu^{(m)}}) \in\
  ^{(n+1)}\mathcal{P}^{\Delta,\geq}_{(\lambda)}\). Extend each
  partition \(\nu^{(h)}\) by setting \(\nu_{n+1}^{(h)}=0\), and define
  \(\sigma^{(h)}\) by
  \begin{equation}\label{eq:cyl-inverse}
    \sigma_i^{(h)}=\nu_i^{(h)}
    +\frac{k_h-|\nu^{(h)}|+|\lambda|}{n+1}
    \quad(1\leq i\leq n+1,\ 0\leq h\leq m).
  \end{equation}
  In particular, \(\sigma^{(0)}=(\lambda_1,\dots,\lambda_n,0)\).
Let the $e_h$'s be given by Equation~\eqref{eq:cyl-gap}. We have
  \begin{equation}\label{eq:diff_la}
    \sigma_i^{(h)}-\sigma_i^{(h-1)}
    =\nu_i^{(h)}-\nu_i^{(h-1)}
    +\max_{1\leq j\leq n+1}(\nu_j^{(h-1)}-\nu_j^{(h)})+e_h\geq0.
  \end{equation}
  Starting from \(\sigma^{(0)}=(\lambda_1,\dots,\lambda_n,0)\), we
  deduce by induction from~\eqref{eq:diff_la} that every
  \(\sigma_i^{(h)}\) is an integer and
  \(\sigma_i^{(h)}\geq\sigma_i^{(h-1)}\geq\lambda_i\) for
  \(1\leq h\leq m\). Thus the Young diagrams
  \((\sigma^{(h)})_{0 \leq h \leq m}\) are nested and contain the
  inner shape \(\lambda\).

  Since the colours lie in \(\mathcal{V}_{n,\ell}\), by
  \eqref{eq:cyl-inverse},
  \(\sigma_1^{(h)}\geq\cdots\geq\sigma_{n+1}^{(h)}\), and
  \(\sigma_1^{(h)}-\sigma_{n+1}^{(h)} = \nu_1^{(h)} \leq \ell\). Hence
  we obtain a cylindric partition \(\pi\) of profile \(\xi\) by
  setting
  \[
    \pi^{(i)}_j=|\{1\leq h\leq m:\sigma_i^{(h)}-\lambda_i\geq j\}|
    \quad(1\leq i\leq n+1,\ j\geq1),
  \]
 and this construction defines the inverse of \(\Psi\).
 
 Finally, since
  \(k_h\) counts the entries of \(\pi\) that are at least \(m+1-h\), we
  have \(|\Psi(\pi)|=\sum_{h=1}^m k_h=|\pi|\), so \( \Psi \) is
  size-preserving. Moreover, since \( k_h > 0 \) for all
  \(1\leq h\leq m=\max(\pi)\), the sequence \(\Psi(\pi)\) has exactly
  \(\max(\pi)\) non-zero parts.
\end{proof}

We now study the restriction of the bijection $\Psi$ to tight cylindric partitions and prove Theorem \ref{th:bij2}.
\begin{proof}[Proof of Theorem \ref{th:bij2}]
Let \( n,\ell \geq 1 \), \( \lambda = (\lambda_1, \dots, \lambda_n) \in \mathcal{V}_{n,\ell} \) and \( \xi = (\ell-\lambda_1,\lambda_1-\lambda_2,\ldots,
\lambda_{n-1}-\lambda_n,\lambda_n)\).
  Using the notation from the proof of Theorem~\ref{thm:bijection_cPar_gPar},
  let \(\pi\in\mathcal{CYL}_\xi\) and \(m=\max(\pi)\). Since
  \[
    \sigma_i^{(h)}-\sigma_i^{(h-1)}
    =|\{j\geq1:\pi_j^{(i)}=m+1-h\}|,
  \]
  the partition \(\pi\) is tight if and only if, for every
  \(1\leq h\leq m\), there exists \(i\in\{1,\dots,n+1\}\) such that
  \(\sigma_i^{(h)}=\sigma_i^{(h-1)}\), meaning that $m+1-h$ is not a part of $\pi^{(i)}$.

  Let \(\pi \in \mathcal{T}_\xi\). For each \(1\leq h\leq m\), choose
  \(i\) such that \(\sigma_i^{(h)}=\sigma_i^{(h-1)}\). Hence from a similar
  reasoning to \eqref{eq:nu_alpha},
  \[
    \sigma_{n+1}^{(h)} - \sigma_{n+1}^{(h-1)}
    = \sigma_{n+1}^{(h)}-\sigma_{n+1}^{(h-1)} +\sigma_i^{(h-1)} - \sigma_i^{(h)}
    = \nu_i^{(h-1)} - \nu_i^{(h)}.
  \]
It follows from~\eqref{eq:e_h} that \( e_h = 0 \) for every
  \( h \), so \(\Psi(\pi)\in\mathcal{P}^{\Delta,=}_{(\lambda)}\).
  Conversely, let \(\rho\in\mathcal{P}^{\Delta,=}_{(\lambda)}\) and let
  \(\pi=\Psi^{-1}(\rho)\). Then \(e_h=0\) for every \(h\). For each
  \(h\), choose an index $i$ attaining the maximum in~\eqref{eq:diff_la};
  this gives \(\sigma_i^{(h)}=\sigma_i^{(h-1)}\), so \(\pi\) is tight.
\end{proof}

\begin{example}\label{ex:runningexample1_cylindric}
  For \(A_2^{(1)}\) at level \(2\), take \(\xi=(0,1,1)\), so that
  \(\lambda=(2,1)\). In this case, Theorem~\ref{thm:bijection_cPar_gPar}
  specialises to a size-preserving bijection between
  \(\mathcal{CYL}_{(0,1,1)}\) and
  \( ^{(3)}\mathcal{P}^{\Delta,\geq}_{(2,1)} \). The cylindric
  partition \(\pi\) in Example~\ref{exa:1} has image
  \[
    \Psi(\pi)
    =(0_{(2,1)},1_{(2,2)},8_{(1,1)},10_{(1,0)},14_{(1,1)},19_{(2,2)})
    \in {}^{(3)}\mathcal{P}^{\Delta,\geq}_{(2,1)}.
  \]
  Indeed, the values of \((e_1,\ldots,e_5)\) in~\eqref{eq:cyl-gap}
  are \((0,2,0,1,1)\).
\end{example}

\begin{example}\label{ex:runningexample2_cylindric}
  Let \(\ell\geq1\), \(0\leq j\leq\ell\), and let
  \(\pi=(\pi^{(1)},\pi^{(2)})\) be a tight cylindric partition of
  profile \((\ell-j,j)\). Set \(m=\max(\pi)\) and
  \[
    r_h^{(i)}=|\{t\geq1:\pi_t^{(i)}\geq m+1-h\}|
    \qquad(i \in \{1,2\},\ 0\leq h\leq m).
  \]
  For \(A_1^{(1)}\) at level \(\ell\), the map \(\Psi\) becomes
  \[
    \Psi(\pi)=(0_{(j)},(k_1)_{(c_1)},\ldots,(k_m)_{(c_m)}),
    \qquad
    k_h=r_h^{(1)}+r_h^{(2)},\quad
    c_h=j+r_h^{(1)}-r_h^{(2)}.
  \qquad(0\leq h\leq m). \]
  The cylindric inequalities give \(0\leq c_h\leq\ell\), and
  \(k_0=0\), \(c_0=j\).
  Tightness means that, for each \(1\leq h\leq m\), at least one
  of \(r_h^{(1)}-r_{h-1}^{(1)}\) and
  \(r_h^{(2)}-r_{h-1}^{(2)}\) is zero. Hence
  \[
    k_h-k_{h-1}=|c_h-c_{h-1}|
    \qquad(1\leq h\leq m).
  \]
  Thus the image consists precisely of the grounded partitions
  \(\mathcal{P}^{=}_{(j)}\) described in Theorem~\ref{th:DHK}.

  This is the bijection of Kanade--Russell~\cite[Section~6.3]{KR26}.
  In their two-string abacus model, the $h$-th yoke has
  \(r_h^{(i)}\) vacancies to its left on string \(i\), so the total
  number of these vacancies is \(k_h\). Its shape, the horizontal
  displacement of its top bead relative to its bottom bead, is
  \(c_h\). Recording these numbers and shapes in yoke order, preceded by
  the ground part $0_{(j)}$, gives exactly \(\Psi(\pi)\).
\end{example}

\section*{Declaration of AI use}
All observations, proofs and writing are fully human-made. After the results were proved, Claude Opus 5.5 was used to check them and generate some examples and figures.

\section*{Acknowledgements}
All three authors are supported by the SNSF Eccellenza grant PCEFP2 202784.

\let\clearpage\oldclearpage

\printbibliography


\end{document}